\documentclass[a4paper,oneside,11pt]{amsart}

\usepackage[textwidth=15.5cm, textheight=24cm]{geometry}

\usepackage[hidelinks]{hyperref}

\usepackage[
	scr=boondox,
]{mathalpha}

\usepackage[shortlabels]{enumitem}
\setlist{itemsep=0pt}

\usepackage{amsmath, amssymb, amsthm, slashed}
\usepackage{tabularray}

\numberwithin{equation}{section}

\newtheorem{theorem}{Theorem}[section]
\newtheorem{proposition}[theorem]{Proposition}
\newtheorem{lemma}[theorem]{Lemma}

\newtheorem{corollary}[theorem]{Corollary}

\newtheorem{theorem*}{Theorem}

\theoremstyle{definition}

\newtheorem{example}[theorem]{Example}

\theoremstyle{remark}
\newtheorem{remark}[theorem]{Remark}

\newcommand{\bbT}{\mathbb{T}}

\DeclareMathOperator{\dom}{dom}

\makeatletter
\renewcommand{\l@subsection}{\@tocline{2}{0pt}{1pc}{5pc}{\Small}}
\makeatother

\title[Quantum metrics on Cuntz--Krieger algebras]{Quantum metrics on Cuntz--Krieger algebras from fractional Laplacians}
\author{Magnus Goffeng and Ada Masters}
\address{Magnus Goffeng and Ada Masters\newline
\indent Centre for Mathematical Sciences\newline 
\indent Lund University\newline 
\indent Box 118, 221 00 Lund\newline 
\indent Sweden\newline}

\email{magnus.goffeng@math.lth.se, ada.masters@math.lth.se}
\date{\today}

\begin{document}

\begin{abstract}
We show that Cuntz--Krieger algebras are compact quantum metric spaces 
in Rieffel's sense. Our starting point is the spectral triple constructed by
the first-named author in work with Gerontogiannis and Mesland.
Modifying the construction and using fractional Laplacians, we see that 
commutators with polynomial elements become bounded, after multiplying on both
sides by a weighting determined by the groupoid's integer cocycle.
We prove that the resulting seminorm is a Lip-norm on the
self-adjoint part of the polynomial algebra. The associated
metric on the state space of the Cuntz--Krieger algebra induces the weak* topology. 
We also prove continuity in the fractional parameter for Rieffel's quantum
Gromov--Hausdorff distance and show that the quantum isometry group acts
by contractions of the seminorms.
\end{abstract}

\maketitle
\tableofcontents

\section{Introduction}

In this article, we construct a compact quantum metric space structure on simple
Cuntz--Krieger algebras. To our knowledge, this is the first compact 
quantum metric structure on a Kirchberg algebra arising directly from an intrinsic spectral or groupoid-geometric construction. The Lip-norm
arises from weighted commutators with fractional Laplacians on the
associated groupoid. Together with earlier work, this gives what one
might call the `full package' of Connes's spectral noncommutative
geometry \cite{bigredbook} for Cuntz--Krieger algebras: a noncommutative geometry defined from 
a coherent family of spectral and metric constructions encoding index theory and noncommutative topology
\cite{GoffengMesland}, symmetry \cite{GGMHeat}, measure and equilibrium
through KMS-states \cite{GG26,GoffengRennieUsachev}, spectral geometry
\cite{GG26}, and, in the present paper, quantum metric structure.

The geometry and topology of manifolds can be encoded spectrally by
distinguished unbounded operators such as Dirac and Laplace operators.
Such operators interact with topology through index theory, with metric
geometry through commutator bounds, with measure theory and differential geometry 
through spectral asymptotics, and with symmetry through their isometry groups. Connes's
programme for spectral noncommutative geometry \cite{bigredbook} seeks
analogues of these structures for noncommutative spaces. Spectral
triples are by now available in many examples, including noncommutative
tori and foliation algebras \cite{bigredbook}, quantum groups and
quantum homogeneous spaces
\cite{ChakrabortyPalSUq2,DabrowskiEtAlSUq2}, AF algebras and Cantor
sets \cite{ChristensenIvan,PearsonBellissard}, symbolic dynamical
systems \cite{JulienPutnam}, and graph and Cuntz--Krieger algebras
\cite{GoffengMesland}. It remains less common to have genuinely
noncommutative examples where several of these structures can be
computed explicitly and compared.

Cuntz--Krieger algebras form a particularly rich testing ground in this
respect. They arise from finite symbolic dynamical systems but are
typically simple and purely infinite, and hence far from the geometry
of finite-dimensional manifolds. At the same time, their structure is
accessible: the one-sided shift gives a compact dynamical system, the
Deaconu--Renault groupoid gives a geometric model for the algebra, the
gauge action provides a natural dynamics, and Perron--Frobenius theory
produces canonical equilibrium measures and KMS-states. Their
\(K\)-theory and \(K\)-homology are explicitly computable and satisfy
\(KK\)-duality \cite{KaminkerPutnam}. They therefore provide a setting
where symbolic dynamics, operator algebras, statistical mechanics, and
noncommutative geometry can be studied simultaneously.

The first issue is topological. Pure infiniteness obstructs the usual
finite-dimensional summability picture: finitely summable spectral
triples induce traces \cite{connesobstr,GoffengRennieUsachev}, whereas simple purely infinite
\(C^*\)-algebras admit none. Nevertheless, in
\cite{GoffengMesland} the first-named author and Mesland constructed
finitely summable bounded Fredholm modules and \(\theta\)-summable
spectral triples on Cuntz--Krieger algebras representing every odd
\(K\)-homology class. Thus their index-theoretic information admits
explicit analytic representatives despite the necessarily
infinite-dimensional spectral geometry.

A more geometric construction was obtained in \cite{GGMHeat}.
Gerontogiannis, the first-named author and Mesland equipped the
Deaconu--Renault groupoid with a metric-measure structure inherited
from the shift space and constructed spectral triples from logarithmic
Dirichlet Laplacians. These again exhaust odd \(K\)-homology but also
make geometric and spectral questions accessible. 
For instance, their isometry groups are described in terms of symmetries of the defining
graph, viz. $\mathbb T^N\rtimes\operatorname{Aut}(A)$ for a Cuntz--Krieger algebra 
defined from a \(0\)--\(1\) matrix $A$ of size $N\times N$. Moreover, for Cuntz algebras, their heat
operators can be computed explicitly.

Measure-theoretic and spectral aspects were developed further in
\cite{GoffengRennieUsachev,GG26}. The general construction of
\cite{GoffengRennieUsachev} extracts KMS-states from
infinite-dimensional spectral triples and, for Cuntz--Pimsner
algebras, recovers equilibrium states associated with the gauge
dynamics; see also \cite{LacaNesh}. For the logarithmic
Cuntz--Krieger geometry, \cite{GG26} recovers the canonical KMS-state
from local heat traces, Dixmier traces and residues, and, under
additional regularity assumptions, from a local Weyl law. The same
work establishes statistical eigenvalue asymptotics, local heat trace
asymptotics, an analogue of Connes's trace theorem, and an averaged form
of quantum ergodicity. Thus both the equilibrium measure and
dynamical information reappear intrinsically in the spectral data.

The remaining basic aspect is metric geometry. The purpose of the
present paper is to construct compact quantum metric space structures
on Cuntz--Krieger algebras from the same groupoid and metric-measure geometry as in \cite{GGMHeat,GG26}.
For a spectral triple $(\mathcal{A},H,D)$ on a $C^*$-algebra $A$, metric information on the state space 
$S(A)$ is naturally associated with the commutator seminorm
\begin{equation}
\label{lddef}
\mathsf L_D:\mathcal{A}\to [0,\infty), \qquad a\mapsto \|[D,a]\|,
\end{equation}
via the Connes--Monge--Kantorovich extended metric
$$d_{\mathsf L_D}(\varphi,\psi):=\sup\bigl\{|\varphi(a)-\psi(a)|:
    a=a^*\in \mathcal{A},\ \mathsf L_D(a)\leq1\bigr\}.$$
For a canonical Dirac-type spectral triple of a compact Riemannian manifold, 
$\mathsf L_D$ is the Lipschitz seminorm and hence,
through Connes's distance formula \cite{connesobstr}, $d_{\mathsf L_D}$ is the geodesic distance on pure states.
For a general unital \(C^*\)-algebra, not all spectral triples define a metric $d_{\mathsf L_D}$ that metrises 
the weak* topology on $S(A)$. But the literature contains several constructions 
beyond \eqref{lddef} that associate to a spectral noncommutative geometry seminorms 
whose corresponding Monge--Kantorovich metrics do metrise the weak* topology 
\cite{BhowmickVoigtZacharias,GMFractional,KaadCircleBundles,KaadKyedDynamics,KaadKyedSU2}. 
Rieffel \cite{RieffelStateSpaces} developed a framework 
for compact quantum metric spaces that characterises the seminorms $\mathsf L$ 
giving rise to an associated Monge--Kantorovich metric 
that induces the weak* topology on the state space, as those in which the
Lipschitz unit ball modulo scalars is totally bounded in operator norm. 
\emph{In this case, we say that $\mathsf L$ is a Lip-norm.}
The spectral noncommutative geometry 
of \cite{GGMHeat,GG26} was not designed for
this stronger property and two obstructions arise.

The first obstruction comes from the groupoid partition used in
\cite{GGMHeat,GG26}. Each component fixes the first letter of the
tail coordinate. The corresponding first-letter cylinder projections
therefore act as scalars on every component and commute with the
logarithmic Laplacian. The resulting commutator seminorm vanishes on
non-scalar elements and cannot be a Lip-norm. We remove this
degeneracy by replacing that partition with the reduced-word partition
introduced in Section \ref{sec:setup}. We call this the
\(\natural\)-partition. A detailed comparison with the partitions of
\cite{GGMHeat,GG26,GMSpectral} is given in
Appendix~\ref{app:partitions}.

The second obstruction is logarithmic regularity itself. As shown in
Proposition~\ref{prop:log-obstruction}, nested cylinder projections have
uniformly bounded logarithmic commutators while remaining uniformly
separated modulo the scalars. Hence the logarithmic commutator
seminorm still fails Rieffel's compactness criterion. This motivates
the use of fractional Laplacians. Gerontogiannis and Mesland
\cite{GMFractional} showed that fractional Dirichlet Laplacians on
Ahlfors regular metric-measure spaces produce natural
Monge--Kantorovich metrics through commutator estimates. At the
groupoid level a new difficulty appears: convolution moves between
infinitely many components and the fractional commutators grow
exponentially in the negative direction of the integer cocycle. We
compensate for this growth by a cocycle weighting.\par\medskip

Let us state the main result. We follow the notation of
\cite{GGMHeat,GG26}. Fix an irreducible non-permutation
\(0\)--\(1\) matrix \(A\) and the associated
one-sided shift \(\Sigma_A\). For a scale \(\lambda>1\), we equip \(\Sigma_A\) with the ultrametric
\[
 d(x,y)=\lambda^{-|x\wedge y|},\qquad x\neq y,
\]
where \(|x\wedge y|\) is the length of the longest common prefix, and
put \(d(x,x)=0\).  Write \(\mu\) for the Parry measure or the
conformal measure on \(\Sigma_A\) and
\begin{equation}
\label{deltadef}
 \delta=\log_\lambda\rho(A)
\end{equation}
for the Ahlfors dimension of $\mu$ with respect to $d$. On the Deaconu--Renault groupoid
\(G_A\rightrightarrows\Sigma_A\), let
\[
 c(x,n,y)=n,
 \qquad
 (M_c\xi)(x,n,y)=n\xi(x,n,y).
\]
We represent \(O_A=C_r^*(G_A)\) by left convolution on
\(L^2(G_A,\mu_{G_A})\), where \(\mu_{G_A}\) is the source-counting
measure defined in Section \ref{sec:setup}.

We use the partition into clopen bisections
\begin{equation}
\label{natpara}
 G_A=\bigsqcup_{\alpha,\beta:\,J(\alpha,\beta)\neq\emptyset}
 X_{\alpha,\beta},
\end{equation}
introduced in \eqref{eq:parts}. Note that the partition \eqref{natpara} induces an orthogonal decomposition
$L^2(G_A,\mu_{G_A})=\bigoplus _{\alpha,\beta:\,J(\alpha,\beta)\neq\emptyset}
L^2( X_{\alpha,\beta})$. We call \eqref{natpara} the
\(\natural\)-partition and the clopen bisection \(X_{\alpha,\beta}\) a
\(\natural\)-part. The partition into clopen bisections used in
\cite{GGMHeat,GG26} will be called the \(\sharp\)-partition; the two
are compared in Appendix~\ref{app:partitions}.

For \(s>0\), let \(\Delta_{\natural,s}\) be the densely defined self-adjoint operator on 
$L^2(G_A,\mu_{G_A})$ given as the direct sum of the
$\natural$-part fractional Laplacians on the source sets of the
\(\natural\)-parts; see Equation \eqref{deltanatural}. On
\(Y=\mathsf{s}(X_{\alpha,\beta})\) the corresponding operator acts by
\begin{equation}\label{eq:regional}
 (\Delta_{Y,s}f)(x)
 =\int_Y\frac{f(x)-f(y)}{d(x,y)^{\delta+2s}}\,d\mu(y).
\end{equation}
This follows the convention of Gerontogiannis and Mesland
\cite[Equations~(2.1)--(2.2) and Definition~2.3]{GMFractional}.

\begin{theorem*}
\label{thm:main}
Let \(A\) be an irreducible non-permutation matrix with coefficients from $\{0,1\}$.
Let \(\lambda>1\). For \(s>0\), set \(q_0=\lambda^{-2s}\). The
seminorm
\begin{equation}\label{eq:main-seminorm}
 \mathsf L_s(a)
 :=\bigl\|\lambda^{sM_c}[\Delta_{\natural,s},a]
         \lambda^{sM_c}\bigr\|
 =\bigl\|q_0^{-M_c/2}[\Delta_{\natural,s},a]
         q_0^{-M_c/2}\bigr\|
\end{equation}
is finite on \(C_c^\infty(G_A)\). Its restriction to the
self-adjoint part is a Lip-norm, so the metric
\[
 d_s(\varphi,\psi)
 =\sup\bigl\{|\varphi(a)-\psi(a)|:
    a=a^*\in C_c^\infty(G_A),\ \mathsf L_s(a)\leq1\bigr\}
\]
is finite and induces the weak* topology on \(S(O_A)\). 
Moreover, the compact quantum metric spaces $(S(O_A),d_s)$ 
depend continuously on $s>0$ in the quantum Gromov--Hausdorff sense 
and every automorphism \(S_i\mapsto z_iS_{\sigma(i)}\) of \(O_A\), with
\(z\in\mathbb T^N\) and \(\sigma\) a permutation such that
\(A_{\sigma(i)\sigma(j)}=A_{ij}\), induces an isometry of
\((S(O_A),d_s)\).
\end{theorem*}

The proof of Theorem \ref{thm:main} is found throughout the paper in the following places.
We prove that $ \mathsf L_s$ is a Lip-norm in Corollary \ref{cor:all-t} below. 
Continuity in $s>0$ is studied in Section \ref{sec:qgh-continuity}, culminating in 
Corollary \ref{qgh:metrics} proving quantum Gromov--Hausdorff continuity. 
That these automorphisms act isometrically on $(S(O_A),d_s)$
is proven in Corollary \ref{qi:classical}.\par\medskip

Our construction is partly inspired by Kaad and Kyed's use of twisted
derivations to construct quantum metrics on crossed products
\cite[Section 4 and Theorem~5.2]{KaadKyedDynamics} and on \(SU_q(2)\)
\cite[Section 4.3 and Theorem~5.6.1]{KaadKyedSU2}. In their
crossed-product construction an ordinary vertical derivation is
combined with a twisted horizontal one, while on \(SU_q(2)\) the two
terms may involve different parameters from the same automorphism
family. Rather surprisingly, the Lip-norm $\mathsf{L}_s$ we consider on $O_A$ does not use the horizontal 
geometry defined by the integer cocycle $c$ through a derivation but through the weighting $\lambda^{sM_c}$.

Our construction also relates to twisted spectral triples in the
sense of Connes and Moscovici
\cite[Definition~3.1]{ConnesMoscovici}. Indeed, the weighted
commutator is the symmetric form of a twisted commutator for 
$D=\lambda^{2sM_c}\Delta_{\natural,s}$,
with twist \(S_i\mapsto\lambda^{2s}S_i\); see
Remark~\ref{rem:twisted-commutators}. However, \(D=\lambda^{2sM_c}\Delta_{\natural,s}\) annihilates the
constants on every \(\natural\)-part, so its kernel is
infinite-dimensional and its resolvent is not compact. The operator $D=\lambda^{2sM_c}\Delta_{\natural,s}$ therefore
does not define a twisted spectral triple. Hawkins constructed
twisted spectral triples on simple Cuntz--Krieger algebras
\cite[Theorem~6.4.2]{Hawkins} using the same twist but a different
representation; see Remark~\ref{rem:twisted-commutators}.

Twisted spectral triples also have a somewhat tenuous relation to index
theory. Bounded twisted commutators alone do not imply that the
ordinary bounded transform defines a \(K\)-homology class. A
sufficient additional condition is Lipschitz regularity,
\[
 |D|a-\sigma(a)|D|\in\mathbb B(H);
\]
see \cite[Proposition~3.2]{ConnesMoscovici}. The proof uses only
these boundedness conditions and compact resolvent; the assignment
\(a\mapsto\sigma(a)\) need not itself play an algebraic role, cf.
\cite[Proposition~3.2]{ConnesMoscovici} and
\cite[Proposition~1.14]{GoffengMeslandRennie}. When Lipschitz
regularity holds, logarithmic dampening replaces \(D\) by
\[
 \operatorname{sgn}(D)\log(1+|D|)
\]
and gives an ordinary spectral triple with the same \(K\)-homology
class \cite[Theorem~1]{GoffengMeslandRennie}. 

The framework of conformally generated cycles, introduced by the
second-named author with Rennie, approaches \(KK\)-theory directly
through operator bounds on \(D\), its conformal rescalings, and the
conformal factors \cite[Definition~5.1 and
Theorem~5.4]{MastersRennie}. The associated bounded transforms give
Kasparov modules and, for conformal group actions, recover the
\(KK\)-classes obtained by descent and the dual Green--Julg map
\cite[Section 5.1]{MastersRennie}. Logarithmic dampening again
produces an ordinary unbounded Kasparov module in the same class
\cite[Proposition~5.8 and Theorem~5.9]{MastersRennie}.

For our fractional Laplacians, logarithmic dampening leads to operator
inequalities rather than, in general, equality modulo bounded
operators. After we rescale the fractional operator on
\(X_{\alpha,\beta}\) by \(\lambda^{-2s|\beta|}\), its logarithmic
dampening is bounded above and below by positive multiples of the
logarithmic Laplacian, uniformly over all parts. The precise statement
is Proposition~\ref{prop:logarithmic-dampening}; see also
Remark~\ref{rem:logarithmic-dampening}.\par\medskip

We end the introduction by indicating the proof of Theorem~\ref{thm:main}.
The key tool in the proof that $\mathsf L_s$ is a Lip-norm is 
Kaad's approximation theorem \cite[Theorem~3.1]{KaadExternal}.
Section \ref{sec:bounded} proves boundedness of the weighted
commutators, while Section \ref{sec:coefficients} controls the
coefficient functions in the reduced-word expansion of a polynomial.
Compression between suitable parts produces a matrix multiplication
operator together with a finite-rank commutator. Essential norm
estimates control the coefficient matrices, and further compressions
control their variation. The resulting bounds decay geometrically
in the two word lengths and yield finite-rank approximations, uniform
on the seminorm unit ball. The proof that $\mathsf L_s$ is a Lip-norm is completed in
Section \ref{sec:approximation}, where we apply Kaad's approximation
theorem using the results of Section \ref{sec:coefficients}. Section~\ref{sec:qgh-continuity}
identifies the closure of the seminorm $\mathsf L_s$ and proves quantum Gromov--Hausdorff
continuity in \(s\), including a description of the small-\(s\) behaviour. Section~\ref{sec:isometries}
shows that slices of the quantum isometry group contract the seminorms
and that the isometry group $\mathbb T^N\rtimes\operatorname{Aut}(A)$ of $O_A$ 
acts isometrically on the state space.

\medskip\smallskip\noindent\textsc{Acknowledgements.} 
The authors wish to thank Dimitris Gerontogiannis for discussions, in particular 
for questions leading to Sections \ref{sec:qgh-continuity} and \ref{sec:isometries}. 
The work in this paper was supported by the Knut and Alice Wallenberg 
Foundation through the grant KAW2024.0293. The first-named author was supported 
by the Swedish Research Council Grant VR 2025-03923.

\medskip\smallskip\noindent\textsc{Use of AI.}
The aim of this paper and the idea of the construction predate our use of AI.
GPT-5.6--6.2 and Claude 5.5 were used for investigating mathematical ideas as well as for editorial purposes.
All mathematical statements and proofs were checked and are the responsibility of the authors.

\section{Preliminaries}
\label{sec:setup}

We start by fixing notation and introducing a number of relevant notions.
We let $A$ denote an irreducible \(N\)-by-\(N\) matrix with entries $0$ or $1$. We tacitly assume that $A$ is not a permutation matrix.
(In that case, the Cuntz–Krieger algebra \( O_A \) would be isomorphic to the tensor product of \( C(\bbT) \) with a finite-dimensional \(C^*\)-algebra.)

The graph of \(A\) is the directed graph with vertices
\(1,\ldots,N\) and an edge from \(i\) to \(j\) whenever \(A_{ij}=1\),
so that \(A\) is its adjacency matrix. Irreducibility of \(A\) means
that this graph is strongly connected, and the assumption that \(A\)
is not a permutation matrix means that the graph is not a single
directed cycle. We call \(A\) primitive if, in addition, the lengths
of the directed cycles in the graph have greatest common divisor one,
or equivalently if some power of \(A\) has only positive entries. The
letters below are the vertices of the graph, the nonempty admissible
words are the vertex sequences of its finite paths, and \(\Sigma_A\) is its
space of infinite paths. In the language of graph \(C^*\)-algebras,
the groupoid \(G_A\) below is the path groupoid of the graph and
\(O_A\) is its graph \(C^*\)-algebra \cite{KumjianPaskRaeburnRenault}.

The shift space \(\Sigma_A\)
consists of the sequences \(x=x_1x_2\cdots\) in the alphabet
\(\{1,\ldots,N\}\) satisfying \(A_{x_k,x_{k+1}}=1\) for every
\(k\geq1\). It holds that $\Sigma_A$ is a compact topological space when viewed as a closed 
subset of $\{1,\ldots,N\}^{\mathbb{N}_+}$. The shift \(\sigma_A:\Sigma_A\to \Sigma_A\) is the local homeomorphism that removes the first letter.
Let \(V_A\) denote the discrete set of finite admissible words $\eta=\eta_1\eta_2\ldots \eta_n$ with \(A_{\eta_k,\eta_{k+1}}=1\) for every $k=1,\ldots, n-1$. We include
the empty word \(\varnothing\) as an admissible word. 
We write $|\eta_1\eta_2\ldots \eta_n|:=n$ and \(|\varnothing|:=0\). 
For $\eta\in V_A$, let \(K(\eta)\) denote the cylinder set with prefix
\(\eta\), i.e.
$$K(\eta):=\{x=x_1x_2\cdots\in \Sigma_A: \ x_1x_2\cdots x_{|\eta|}=\eta\}.$$
We use the convention \(K(\varnothing)=\Sigma_A\).

The Deaconu--Renault groupoid is defined as
\[
 G_A=\{(x,n,y):x,y\in\Sigma_A,\ n\in\mathbb Z,
  \ \sigma_A^{n+k}(x)=\sigma_A^k(y)
  \text{ for some }k\geq\max(0,-n)\}.
\]
Its range and source maps are \(\mathsf r(x,n,y)=x\) and
\(\mathsf s(x,n,y)=y\); the product is
\((x,n,y)(y,m,z)=(x,n+m,z)\). 
Since \(\sigma_A:\Sigma_A\to \Sigma_A\) is a local homeomorphism,
\(G_A\) is an étale groupoid for the topology generated by the sets
\(\{(x,p-q,y):x\in U,\ y\in V,\ \sigma_A^p(x)=\sigma_A^q(y)\}\), where
\(U,V\subseteq\Sigma_A\) are open sets on which \(\sigma_A^p\) and
\(\sigma_A^q\) are injective and \(\sigma_A^p(U)=\sigma_A^q(V)\).
For an arrow \((x,n,y)\in G_A\), let \(k\) be the least integer such
that \(k\geq\max(0,-n)\) and \(\sigma_A^{n+k}(x)=\sigma_A^k(y)\).
Put \(\alpha=x_1\cdots x_{n+k}\), \(\beta=y_1\cdots y_k\), and
\(z=\sigma_A^k(y)\). We obtain the reduced expression
\begin{equation}
\label{eq:reduced}
 (x,n,y)=(\alpha z,|\alpha|-|\beta|,\beta z),
\end{equation}
where \(\alpha,\beta\in V_A\) and both concatenations are admissible.
If \(\alpha\) and \(\beta\) are both nonempty, their last letters
differ, since otherwise \(k-1\) would also have the two properties
of \(k\). Conversely, suppose that
\((x,n,y)=(\alpha z,|\alpha|-|\beta|,\beta z)\) for admissible words
\(\alpha\) and \(\beta\), one of which is empty or whose last letters
differ. If an integer \(k<|\beta|\) had the two properties then so
would \(|\beta|-1\), as we see by applying \(\sigma_A\) to both sides; then
\(\alpha\) and \(\beta\) would both be nonempty with the same last
letter. So \(|\beta|\) is the least such integer. Hence the
reduced expression is unique. We write 
$$\kappa(x,n,y):=\min\{k\geq \max(0,-n): \ \sigma_A^{n+k}(x)=\sigma_A^k(y)\}$$ 
for this $k$.

We define
\begin{equation}
\label{eq:parts}
 \begin{aligned}
 J(\alpha,\beta)&=\begin{cases}
 \{j:\alpha j,\beta j\in V_A\},&\alpha_{|\alpha|}\neq \beta_{|\beta|},\\
 \emptyset,&\alpha_{|\alpha|}= \beta_{|\beta|},\end{cases} \\
 X_{\alpha,\beta}
 &=\{(\alpha z,|\alpha|-|\beta|,\beta z):
        z_1\in J(\alpha,\beta)\}.
 \end{aligned}
\end{equation}
We interpret $\alpha_{|\alpha|}\neq \beta_{|\beta|}$ as the empty condition if $\alpha$ or $\beta$ is the empty word. \emph{If $J(\alpha,\beta)\neq \emptyset$, we say that $(\alpha,\beta)$ is a reduced pair.} Henceforth, we discard empty sets. Throughout the main text,
\(X_{\alpha,\beta}\) will be called a \(\natural\)-part; a superscript $\natural$
will be introduced into the notation \(X_{\alpha,\beta}^\natural\) in the appendix when other partitions are present.
The source map restricts to a homeomorphism from \(X_{\alpha,\beta}\) onto the clopen set
\begin{equation}\label{eq:source-set}
 \mathsf s(X_{\alpha,\beta})
 =\bigsqcup_{j\in J(\alpha,\beta)}K(\beta j).
\end{equation}
The subsets $X_{\alpha,\beta}$ are compact open bisections that partition \(G_A\). 

Since \(A\) is irreducible, we can choose positive right and left Perron--Frobenius eigenvectors \(u,v\), normalised by
\(\sum_i u_iv_i=1\). Since \(A\) is irreducible and non-permutation, \(\rho(A)>1\).
Throughout, \(\mu\) is either the Parry measure or the conformal
measure on \(\Sigma_A\) (the measures used in \cite{GGMHeat} and
\cite{GG26}, respectively). For a nonempty word \(\eta\),
\begin{equation}\label{eq:measure}
 \mu(K(\eta))
 =\chi_{\eta_1}u_{\eta_{|\eta|}}\rho(A)^{-(|\eta|-1)},
\end{equation}
where \(\chi=v\) for the Parry measure and \(\chi_i=(\sum_ku_k)^{-1}\)
for every \(i\) for the conformal measure.
Since the coordinates of \(u\) and \(\chi\) are positive, there are
constants \(c,C>0\) such that
\begin{equation}\label{eq:cylinders}
 c\rho(A)^{-|\eta|}\leq\mu(K(\eta))
 \leq C\rho(A)^{-|\eta|}
\end{equation}
for every \(\eta\in V_A\).
In particular, \(\mu\) has full support and no atoms, \(\Sigma_A\) has no isolated points, and the shift
space is Ahlfors \(\delta\)-regular, for $\delta$ as in Equation \eqref{deltadef}. Further, if \(\theta\) and
\(\eta\) are nonempty words such that \(\theta\eta\) is admissible
then, by \eqref{eq:measure}, we have
\begin{equation}\label{eq:prefix-measure}
 \frac{\mu(K(\theta\eta))}{\mu(K(\eta))}
 =\rho(A)^{-|\theta|}\frac{\chi_{\theta_1}}{\chi_{\eta_1}}.
\end{equation}
In other words, if \(j\) is a letter such that \(\theta j\) is
admissible then
\(\mu(\theta E)=\rho(A)^{-|\theta|}\chi_{\theta_1}\chi_j^{-1}\mu(E)\) for
every Borel set \(E\subseteq K(j)\), where
\(\theta E=\{\theta z:z\in E\}\).

\begin{remark}\label{rem:measures}
In most of the paper we use only the bounds \eqref{eq:cylinders}: the
results of Sections~\ref{sec:bounded}--\ref{sec:approximation},
Proposition~\ref{qgh:laurent}, Theorem~\ref{qgh:small-s}, and the
appendices hold, with the same proofs, for every Borel probability measure on \(\Sigma_A\)
satisfying \eqref{eq:cylinders}. In the proof of
Theorem~\ref{qgh:closure}, on which Theorem~\ref{qgh:continuity} and
Corollary~\ref{qgh:metrics} rest, we also use \eqref{eq:prefix-measure}.
It holds whenever \(\mu\) is given by \eqref{eq:measure} for a positive
vector \(\chi\) with \(\sum_i\chi_iu_i=1\), that is, for the Markov
measures with the transition probabilities of the Parry measure and any
initial distribution. In Section~\ref{sec:isometries} we need, in
addition, that \(p\chi=\chi1=q\chi\) for the magic unitaries \(p\) and
\(q\) defined there.
\end{remark}

Following the constructions in \cite{GGMHeat,GG26}, we give each
part the metric pulled back from its source set and put infinite
distance between points of different parts. Let \(\mu_{G_A}\) be
the measure on \(G_A\) given by
\[
 \mu_{G_A}(E)=\int_{\Sigma_A}\#(E\cap\mathsf s^{-1}(y))\,d\mu(y)
\]
for Borel sets \(E\subseteq G_A\). Since each $\natural$-part is a bisection,
the source map carries the restriction of \(\mu_{G_A}\) to
\(X_{\alpha,\beta}\) to the restriction of \(\mu\) to
\(\mathsf s(X_{\alpha,\beta})\). Identifying functions on each part
with functions on its source set, we obtain the orthogonal
decomposition
\begin{equation}\label{eq:hilbert-decomposition}
 L^2(G_A,\mu_{G_A})
 =\bigoplus_{(\alpha,\beta)\text{ reduced}}
  L^2(\mathsf s(X_{\alpha,\beta}),\mu).
\end{equation}
Let \(S_i\) be the usual Cuntz--Krieger generators of $O_A$; see
\cite{CuntzKrieger}. In the left-convolution representation of
\(O_A\), we have
\[
 (S_i\xi)(x,n,y)=
 \begin{cases}
 \xi(\sigma_A(x),n-1,y),&x_1=i,\\
 0,&\text{otherwise}.
 \end{cases}
\]
In other words, \(S_i\) prefixes the letter \(i\) to the range
coordinate: it moves the value of \(\xi\) at an arrow \((x,n,y)\) to
the arrow \((ix,n+1,y)\) if \(ix\) is admissible and discards it
otherwise.
For a finite word $\eta=\eta_1\cdots \eta_n$, we write \(S_\eta=S_{\eta_1}\cdots S_{\eta_n}\) for the word product and set
\(S_\varnothing=1\). A diagonal element \(f\in C(\Sigma_A)\)
acts as multiplication by \(f\circ\mathsf r\) and is denoted
\(M_f\).

For each source set \(Y=\mathsf s(X_{\alpha,\beta})\), let
\(\Delta_{Y,s}\) be the positive self-adjoint operator on
\(L^2(Y,\mu)\) associated with the closure of the quadratic form
\[
 f\mapsto\frac12\iint_{Y\times Y}
 \frac{|f(x)-f(y)|^2}{d(x,y)^{\delta+2s}}\,d\mu(x)\,d\mu(y)
\]
on the locally constant functions on \(Y\).
The action of \(\Delta_{Y,s}\) on its core of locally constant functions is given by \eqref{eq:regional}.
Identifying functions on \(X_{\alpha,\beta}\) with functions on \(Y=\mathsf s(X_{\alpha,\beta})\) as in
\eqref{eq:hilbert-decomposition}, we obtain from \(\Delta_{Y,s}\) an operator
\(\Delta_{X_{\alpha,\beta},s}\) on \(L^2(X_{\alpha,\beta},\mu_{G_A})\), which we call a \(\natural\)-part Laplacian.
The direct sum of the $\natural$-part Laplacians is 
\begin{equation}
\label{deltanatural}
\Delta_{\natural,s}:=\bigoplus_{\alpha,\beta: \ J(\alpha,\beta)\neq \emptyset} \Delta_{X_{\alpha,\beta},s},
\end{equation}
densely defined on $L^2(G_A,\mu_{G_A})$.
Each \(\Delta_{Y,s}\) maps locally constant functions to locally
constant functions and the space of locally
constant functions is spanned by eigenvectors of \(\Delta_{Y,s}\).
Indeed, let \(Y\) be a union of cylinders of length \(\ell\). A function
supported in a cylinder \(V\subseteq Y\) of length at least \(\ell\),
constant on the cylinders in \(V\) that are one letter longer, and with
integral zero is an eigenvector by \eqref{eq:regional}, since
\(d(x,y)\) is constant for \(x\) and \(y\) in distinct such cylinders
and, for \(x\in V\) and \(y\in Y\setminus V\), depends only on \(y\).
These functions span the locally constant functions together with the
functions constant on the cylinders of length \(\ell\), a
finite-dimensional space that \(\Delta_{Y,s}\) preserves and on which
it is symmetric.

In the sequel, we shall denote by \(C_c^\infty(G_A)\) the space of compactly supported
locally constant functions on \(G_A\), which is dense in \(O_A\). It is the algebraic direct
sum, over the reduced pairs, of the spaces of locally constant
functions on the parts. It is also the linear span of the products
\(S_\gamma S_\eta^*\) with \(\gamma,\eta\in V_A\), that is, the
\(*\)-algebra generated by \(S_1,\ldots,S_N\). We shall therefore also refer to its
elements as the polynomial elements of \(O_A\). The previous
paragraph shows that \(C_c^\infty(G_A)\) is preserved by
\(\Delta_{\natural,s}\). It is also preserved by multiplication by
functions of the cocycle \(c\) and by
convolution with polynomials. So products of these operators and
polynomials, such as the commutators in Theorem~\ref{thm:main},
are defined on \(C_c^\infty(G_A)\). By the norm of such a product
\(T\), we mean the supremum of \(\|T\xi\|\) over the unit vectors
\(\xi\in C_c^\infty(G_A)\). When it is finite, we identify \(T\)
with its bounded extension to \(L^2(G_A,\mu_{G_A})\).

\section{Bounded weighted commutators}\label{sec:bounded}

In this section we will study the seminorm $\mathsf L_s$ defined in Theorem \ref{thm:main} and show it is finite 
on $C^\infty_c(G_A)$.
The integer coordinate $c(x,n,y):=n$ is constant on every $\natural$-part $X_{\alpha,\beta}$ since $c|_{X_{\alpha,\beta}}=|\alpha|-|\beta|$.
Therefore the multiplication operator \(M_c\) commutes with
\(\Delta_{\natural,s}\) and the operators \( (\lambda^{uM_c})_{u\in\mathbb R} \) preserve \(C_c^\infty(G_A)\).
The gauge action of \(\mathbb T\) on \(O_A\) is given by
\(\gamma_z(S_i)=zS_i\) for \(z\in\mathbb T\). We say that a
polynomial \(a\) is homogeneous of gauge degree \(d\in\mathbb Z\) if
\(\gamma_z(a)=z^da\) for every \(z\in\mathbb T\); equivalently,
\(a\) is supported in \(c^{-1}(d)\). For \(a\in O_A\) and
\(d\in\mathbb Z\), we call
\[
 a_d=\int_{\mathbb T}\bar z^d\gamma_z(a)\,dz
\]
the gauge component of \(a\) of degree \(d\). For \(a\in C_c^\infty(G_A)\),
the gauge component \(a_d\) is the restriction of \(a\) to
\(c^{-1}(d)\) and \(a=\sum_da_d\) is a finite sum. Since \(c\) is a
cocycle, \(\lambda^{uM_c}a\lambda^{-uM_c}\) is left convolution with
the function \(g\mapsto\lambda^{uc(g)}a(g)\). Hence we have
\begin{equation}\label{eq:homogeneous-conjugation}
 \lambda^{uM_c}a_d\lambda^{-uM_c}=\lambda^{ud}a_d
 \qquad(u\in\mathbb R,\ d\in\mathbb Z).
\end{equation}

For \(0\leq t\leq1\), define
\begin{equation}\label{eq:distributed-seminorm}
 \mathsf L_{s,t}(a)
 =\max_{\theta\in\{t,1-t\}}
 \bigl\|\lambda^{2s\theta M_c}[\Delta_{\natural,s},a]
       \lambda^{2s(1-\theta)M_c}\bigr\|.
\end{equation}
In particular, $\mathsf L_s$ defined in Theorem \ref{thm:main} is given by \(\mathsf L_s=\mathsf L_{s,1/2}\). The operator
\(\lambda^{2sM_c}\) acts by \(q_0^{-n}=\lambda^{2sn}\) on the
subspace $\oplus_{\alpha,\beta: \ |\alpha|-|\beta|=n} L^2(X_{\alpha,\beta})$ with integer coordinate \(n\) and is not bounded on $L^2(G_A,\mu_{G_A})$.
We write \(\mathfrak U=\lambda^{2sM_c}\) and, for a polynomial \(a\)
and \(0\leq\theta\leq1\),
\[
 T_\theta(a)=\mathfrak U^\theta[\Delta_{\natural,s},a]\mathfrak U^{1-\theta},
\]
an operator on \(C_c^\infty(G_A)\). Then
\(\mathsf L_{s,t}(a)=\max\{\|T_t(a)\|,\|T_{1-t}(a)\|\}\).

Let \((\alpha,\beta)\) be a reduced pair
and put \(n=|\alpha|-|\beta|\), the value of \(c\) on
\(X_{\alpha,\beta}\). For distinct arrows \(\gamma=(\alpha z,n,\beta z)\) and
\(\gamma'=(\alpha z',n,\beta z')\) in \(X_{\alpha,\beta}\), we have
\begin{equation}\label{eq:range-source}
 d(\mathsf r(\gamma),\mathsf r(\gamma'))=\lambda^{-|\alpha|}d(z,z')
 =\lambda^{-n}d(\mathsf s(\gamma),\mathsf s(\gamma')).
\end{equation}
In other words, on \(X_{\alpha,\beta}\) the weighting \(\mathfrak U\) is
the constant \(\bigl(d(\mathsf s(\gamma),\mathsf s(\gamma'))/
d(\mathsf r(\gamma),\mathsf r(\gamma'))\bigr)^{2s}\). The operator
\(\Delta_{\natural,s}\) is built from the distances between sources and
\(\mathsf L_s\) puts the factor \(\mathfrak U^{1/2}\) on both sides of
its commutator. In Theorem~\ref{prop:coefficients}, we shall see that
\(\mathsf L_s(a)\) thereby bounds the H\"older constants of a
polynomial \(a\) for the geometric mean of the distances between
sources and between ranges.

For a nonempty clopen set \(U\subseteq\Sigma_A\), we define
\(\Delta_{U,s}\) on \(L^2(U,\mu)\) by the quadratic form before
\eqref{deltanatural}, with \(U\) in place of \(Y\). The operators \(\Delta_{U,s}\) of nested sets are
related as follows.

\begin{lemma}\label{lem:nested}
Let \(Z\subseteq Y\) be nonempty clopen subsets of \(\Sigma_A\) and
define the function \(b\) on \(Z\) by
\[
 b(x)=\int_{Y\setminus Z}\frac{d\mu(y)}{d(x,y)^{\delta+2s}}.
\]
Then \(b\) is bounded and locally constant. For every locally constant
function \(f\) on \(Y\) and every \(x\in Z\),
\begin{equation}\label{eq:nested}
 \Delta_{Z,s}(f|_Z)(x)-(\Delta_{Y,s}f)(x)
 =\int_{Y\setminus Z}\frac{f(y)}{d(x,y)^{\delta+2s}}\,d\mu(y)-b(x)f(x).
\end{equation}
In particular, if \(E:L^2(Z,\mu)\to L^2(Y,\mu)\) denotes extension by
zero then \(E^*\Delta_{Y,s}E=\Delta_{Z,s}+M_b\) on the locally
constant functions on \(Z\). If, further, \(|x\wedge y|=m\) for all
\(x\in Z\) and \(y\in Y\setminus Z\) then the operator \(R\) from
\(L^2(Y,\mu)\) to \(L^2(Z,\mu)\) that takes
\[f \mapsto \Delta_{Z,s}(f|_Z)-(\Delta_{Y,s}f)|_Z \]
has norm at most \(2C\lambda^{2sm}\), with \(C\) as
in \eqref{eq:cylinders}.
\end{lemma}

In other words, on functions supported in \(Z\), the operator \(\Delta_{Y,s}\)
followed by restriction to \(Z\) is equal to \(\Delta_{Z,s}\) plus the
potential \(b\).

\begin{proof}
Since \(Z\) and \(Y\setminus Z\) are disjoint compact sets, there is an
integer \(\ell\) with \(|x\wedge y|<\ell\) for all \(x\in Z\) and
\(y\in Y\setminus Z\). Hence \(b\) is at most
\(\lambda^{\ell(\delta+2s)}\). It is constant on the cylinders of
length \(\ell\) in \(Z\), since \(|x\wedge y|\) depends only on the
first \(\ell\) letters of \(x\) when \(y\in Y\setminus Z\).
Splitting the integral in \eqref{eq:regional} over \(Z\) and
\(Y\setminus Z\), we obtain \eqref{eq:nested}. If \(f\) vanishes on
\(Y\setminus Z\), the integral on the right of \eqref{eq:nested}
vanishes and we obtain the identity for \(E^*\Delta_{Y,s}E\). If
\(|x\wedge y|=m\) for all \(x\in Z\) and \(y\in Y\setminus Z\) then the kernel \(d(x,y)^{-\delta-2s}\) takes the
constant value \(\lambda^{m(\delta+2s)}=\rho(A)^m\lambda^{2sm}\) for
\(x\in Z\) and \(y\in Y\setminus Z\), since \(\lambda^\delta=\rho(A)\).
So \(R\) is \(\rho(A)^m\lambda^{2sm}\) times the difference of the
rank-one operator \(f\mapsto(\int_{Y\setminus Z}f\,d\mu)\mathbf 1_Z\)
and the operator \(f\mapsto\mu(Y\setminus Z)f|_Z\). The norms of these
two operators are \((\mu(Z)\mu(Y\setminus Z))^{1/2}\) and
\(\mu(Y\setminus Z)\). Both vanish if \(Z=Y\). Otherwise all points
of \(Y\) share their first \(m\) letters, so that both norms are at
most \(\mu(Y)\leq C\rho(A)^{-m}\) by \eqref{eq:cylinders}. Hence \(\|R\|\leq2C\lambda^{2sm}\), as
required.
\end{proof}

\begin{proposition}\label{prop:domain}
For every \(a\in C_c^\infty(G_A)\) and every \(t\in[0,1]\),
$$\mathsf L_{s,t}(a)<\infty.$$
The seminorm $\mathsf L_{s,t}$ is \(*\)-invariant and vanishes
on scalar multiples of the identity.
\end{proposition}

The proof is similar to that of \cite[Proposition~4.11]{GGMHeat} but somewhat simpler because we use the $\natural$-partition. 

\begin{proof}
Let us first describe the blocks of \(S_i\) with respect to the
decomposition \eqref{eq:hilbert-decomposition}. Let
\((\alpha,\beta)\) be a reduced pair. If \(\alpha\neq\varnothing\)
then \(S_i\) vanishes on \(L^2(X_{\alpha,\beta})\) unless \(i\alpha\)
is admissible. In that case, \((i\alpha,\beta)\) is a reduced pair
with \(J(i\alpha,\beta)=J(\alpha,\beta)\) and \(S_i\) maps
\(X_{\alpha,\beta}\) onto \(X_{i\alpha,\beta}\) without changing the
source. So, on the source sets, this block of \(S_i\) is the identity
of \(L^2(\mathsf s(X_{\alpha,\beta}))\) and it commutes with
\(\Delta_{\natural,s}\).

Now let \(\alpha=\varnothing\) and \(m=|\beta|\), so that
\(X_{\varnothing,\beta}\) consists of the arrows \((z,-m,\beta z)\) and
its source set is \(K(\beta)\). The pair of words in the reduced
expression of \((iz,1-m,\beta z)\) is \((i,\beta)\), unless
\(\beta=\eta i\) for a word \(\eta\), in which case it is
\((\varnothing,\eta)\). Hence there are two cases. If
\(\beta=\eta i\) then \(S_i\) maps \(X_{\varnothing,\eta i}\) into
\(X_{\varnothing,\eta}\) without changing the source; on the source
sets, this block is the extension by zero from \(K(\eta i)\) to
\(K(\eta)\). Otherwise, \(S_i\) maps the arrows in
\(X_{\varnothing,\beta}\) with source in \(\mathsf s(X_{i,\beta})\)
onto \(X_{i,\beta}\) without changing the source and it discards the
values at the other arrows. On the source sets, this block is the
restriction from \(K(\beta)\) to \(\mathsf s(X_{i,\beta})\), which is
a union of cylinders \(K(\beta j)\).

By Lemma~\ref{lem:nested}, the restriction block of
\([\Delta_{\natural,s},S_i]\) from \(L^2(X_{\varnothing,\beta})\) to
\(L^2(X_{i,\beta})\) is the operator \(R\) of that lemma for
\(Y=K(\beta)\) and \(Z=\mathsf s(X_{i,\beta})\). If \(\beta=\eta i\),
the extension block from \(L^2(X_{\varnothing,\eta i})\) to
\(L^2(X_{\varnothing,\eta})\) is \(-R^*\), where \(R\) is the operator
for \(Y=K(\eta)\) and \(Z=K(\eta i)\). In the first case \(Z\) is a
union of cylinders \(K(\beta j)\) and in the second \(Z=K(\eta i)\). So
\(|x\wedge y|\) equals \(|\beta|\) and \(|\eta|\), respectively, for all
\(x\in Z\) and \(y\in Y\setminus Z\). Hence, by Lemma~\ref{lem:nested},
the restriction block has norm at most \(2C\lambda^{2s|\beta|}\) and the
extension block has norm at most \(2C\lambda^{2s|\eta|}\).

For a fixed letter \(i\), the nonzero blocks of
\([\Delta_{\natural,s},S_i]\) map \(L^2(X_{\varnothing,\beta})\) to
\(L^2(X_{i,\beta})\) or, if \(\beta=\eta i\), to
\(L^2(X_{\varnothing,\eta})\). Since different words \(\beta\)
label different parts, these blocks have mutually orthogonal domains
and ranges. Since \(\mathfrak U\) is a scalar on each part, this also
holds for the blocks of \(T_\theta(S_i)\). So the norm of
\(T_\theta(S_i)\) is the largest of the norms of its blocks. On a restriction block, \(\mathfrak U\) acts on the
domain by \(\lambda^{-2sm}\) and on the range by
\(\lambda^{2s(1-m)}\). Hence the norm of the block of \(T_\theta(S_i)\)
is at most \(\lambda^{2s(\theta-m)}\cdot2C\lambda^{2sm}=2C\lambda^{2s\theta}\).
On an extension block with \(|\eta|=m\), \(\mathfrak U\) acts on the
domain by \(\lambda^{-2s(m+1)}\) and on the range by
\(\lambda^{-2sm}\). Hence the norm of the block is at most
\(2C\lambda^{-2s(1-\theta)}\). So
\(\|T_\theta(S_i)\|\leq 2C\lambda^{2s}\) for \(0\leq\theta\leq1\).

For a polynomial \(a\), we have
\(\langle T_\theta(a)\xi,\zeta\rangle=-\langle\xi,T_{1-\theta}(a^*)\zeta\rangle\)
for \(\xi,\zeta\in C_c^\infty(G_A)\), since \(\Delta_{\natural,s}\)
and \(\mathfrak U\) are symmetric on \(C_c^\infty(G_A)\). In
particular, \(\|T_\theta(S_i^*)\|=\|T_{1-\theta}(S_i)\|\leq
2C\lambda^{2s}\). Further, for polynomials \(a\) and \(b\), we
have, on \(C_c^\infty(G_A)\),
\begin{equation}\label{eq:product}
 T_\theta(ab)
 =T_\theta(a)(\mathfrak{U}^{\theta-1}b\mathfrak{U}^{1-\theta})
 +(\mathfrak{U}^\theta a\mathfrak{U}^{-\theta})T_\theta(b).
\end{equation}
By \eqref{eq:homogeneous-conjugation}, the conjugates of \(a\) and
\(b\) in \eqref{eq:product} are again polynomials and so they
are bounded. By induction on the length of the products
\(S_\gamma S_\eta^*\) and by linearity, we obtain
\(\|T_\theta(a)\|<\infty\) for every polynomial \(a\), that is,
\(\mathsf L_{s,t}(a)<\infty\). By the identity for adjoints, we
have \(\mathsf L_{s,t}(a^*)=\mathsf L_{s,t}(a)\). Finally,
\(T_\theta\) vanishes on the scalars, as required.
\end{proof}

\begin{remark}\label{rem:twisted-commutators}
The weighted commutators in \eqref{eq:distributed-seminorm} can be
written as twisted commutators. Let
\(D=\mathfrak{U}\Delta_{\natural,s}\) and, for \(u\in\mathbb R\) and
a polynomial \(a\), let \(\sigma_u(a)=\mathfrak{U}^ua\mathfrak{U}^{-u}\).
Since \(\Delta_{\natural,s}\) commutes with \(\mathfrak U\), we have,
on \(C_c^\infty(G_A)\),
\[
 \mathfrak{U}^t[\Delta_{\natural,s},a]\mathfrak{U}^{1-t}
 =D\sigma_{t-1}(a)-\sigma_t(a)D.
\]
At \(t= \frac{1}{2}\) this has the symmetric form used by Kaad and Kyed
\cite[Equation~(4.5) and Definition~4.6]{KaadKyedDynamics};
see also \cite[Section 4.2]{KaadCircleBundles}. The seminorm
\(\mathsf L_{s,t}\) satisfies the twisted product rule
\eqref{eq:product} but it is neither Leibniz nor quasi-Leibniz in the
sense of \cite[Definition~2.5]{LatremoliereCompactness}.

By \eqref{eq:range-source} and \eqref{eq:prefix-measure}, on a part
\(X_{\alpha,\beta}\) with \(\alpha\) and \(\beta\) nonempty, \(D\) is
\(\chi_{\beta_1}/\chi_{\alpha_1}\) times the fractional Laplacian obtained by
transporting the metric and the measure of the range set
\(\mathsf r(X_{\alpha,\beta})\) to \(X_{\alpha,\beta}\) through the
range map.

The automorphism \(\sigma_1\) fixes the diagonal algebra and sends
\(S_i\) to \(\lambda^{2s}S_i\). Hawkins's twisted spectral triples
use this same automorphism, with the exponential parameter in
\cite[Equation~(6.4.2) and Theorem~6.4.2]{Hawkins} set to
\(\lambda^{2s}\). For the full shift, the Dirac operator of
\cite[Proposition~6.3.1]{Hawkins} is a bounded perturbation of a
multiple of the fractional Laplacian \(\Delta_{\Sigma_A,s}\) on the
unit space; see Remark~\ref{rem:logarithmic-dampening}. Unlike the Dirac operators of
Hawkins's triples, \(D=\mathfrak{U}\Delta_{\natural,s}\) vanishes on
the functions that are constant on each part. So its kernel is
infinite-dimensional and its resolvent is not compact.
\end{remark}

\begin{proposition}
\label{prop:interpolation}
For every \(a\in C_c^\infty(G_A)\),
\[
 \mathsf L_s(a)\leq\mathsf L_{s,t}(a)
 \qquad(0\leq t\leq1).
\]
More generally, \(\mathsf L_{s,t}(a)\leq\mathsf L_{s,u}(a)\)
whenever \(|t - \frac{1}{2}|\leq|u - \frac{1}{2} | \).
\end{proposition}

\begin{proof}
Let \(a\in C_c^\infty(G_A)\) and write \(a=\sum_da_d\) as the sum of its
gauge components. Since \(\Delta_{\natural,s}\)
commutes with \(\mathfrak U\), we obtain from
\eqref{eq:homogeneous-conjugation}
\begin{equation}\label{eq:degree-weights}
 T_\theta(a_d)=\lambda^{2s(\theta-1/2)d}\,T_{1/2}(a_d)
 \qquad(\theta\in[0,1]).
\end{equation}
Each \(T_{1/2}(a_d)\) is bounded by Proposition~\ref{prop:domain}.
Hence
\[
 F(z)=\sum_d\lambda^{2s(z-1/2)d}\,T_{1/2}(a_d)
\]
is an analytic function with values in the bounded operators, bounded
on the strip \(0\leq\operatorname{Re}z\leq1\), with
\(F(\theta)=T_\theta(a)\) for \(\theta\in[0,1]\). For real \(\theta\)
and \(y\), we also obtain
\(F(\theta+iy)=\mathfrak U^{iy}F(\theta)\mathfrak U^{-iy}\) from
\eqref{eq:homogeneous-conjugation}. Since \(\mathfrak U^{iy}\) is
unitary, \(\|F(\theta+iy)\|=\|T_\theta(a)\|\). By Hadamard's
three-lines theorem, applied to the functions
\(z\mapsto\langle F(z)\xi,\zeta\rangle\) on the strips
\(\theta_0\leq\operatorname{Re}z\leq\theta_1\), the
function \(g(\theta)=\|T_\theta(a)\|\) is logarithmically convex on
\([0,1]\).

By definition, \(\mathsf L_{s,t}(a)=\max\{g(t),g(1-t)\}\). Let
\(|t-\frac{1}{2} |\leq|u-\frac{1}{2}|\). Then \(t\) and \(1-t\) lie between \(u\) and
\(1-u\), so, by the logarithmic convexity of \(g\), both \(g(t)\) and
\(g(1-t)\) are at most \(\max\{g(u),g(1-u)\}\). Hence
\(\mathsf L_{s,t}(a)\leq\mathsf L_{s,u}(a)\). With \(t= \frac{1}{2}\), we
obtain \(\mathsf L_s(a)\leq\mathsf L_{s,u}(a)\) for every
\(u\in[0,1]\), as required.
\end{proof}

\begin{remark}\label{rem:expectations}
Changing the parameter \(t\) in the seminorm \(\mathsf L_{s,t}\) does
not change the distances between gauge-invariant states in the metric
defined by \(\mathsf L_{s,t}\). These states include the states
\(\omega_x\colon a\mapsto E_{\Sigma_A}(a)(x)\) for \(x\in\Sigma_A\). Indeed, as in
\eqref{eq:homogeneous-conjugation}, we have
\(z^{M_c}az^{-M_c}=\gamma_z(a)\) for \(z\in\mathbb T\) and
\(a\in C_c^\infty(G_A)\). So the gauge action is implemented by the unitaries
\(z^{M_c}\), which commute with \(\Delta_{\natural,s}\) and
\(\mathfrak U\). For \(a\in C_c^\infty(G_A)\) with gauge components \(a_d\), we obtain
\(T_\theta(a_d)=\int_{\mathbb T}\bar z^dz^{M_c}T_\theta(a)z^{-M_c}\,dz\)
and so
\[
 \mathsf L_{s,t}(a_d)\leq\mathsf L_{s,t}(a).
\]
If \(\psi\) and \(\psi'\) are gauge invariant then \(\psi(a)=\psi(a_0)\)
and \(\psi'(a)=\psi'(a_0)\), so we may replace \(a\) by \(a_0\) in the
supremum defining their distance. On elements of \(C_c^\infty(G_A)\) of gauge degree zero,
we have \(\mathsf L_{s,t}=\mathsf L_s\) by \eqref{eq:degree-weights}.
\end{remark}

\section{H\"older estimates}\label{sec:coefficients}

We now turn to the most technical aspect of this paper: organising polynomial elements of \(O_A\)
into appropriate sums that can be estimated against the seminorm $\mathsf L_s$.
Our goal is Theorem~\ref{prop:coefficients}, which gives H\"older estimates on the
coefficients of a polynomial \(a\) in its reduced-word expansion.
The estimates are in terms of \(\mathsf L_s(a)\) 
and a factor decaying geometrically in the word lengths. In Section \ref{sec:approximation},
these bounds allow us to apply Kaad's approximation theorem to show that $\mathsf{L}_s$ is a Lip-norm. 
In Section \ref{sec:approximation} we will employ only Lemma~\ref{lem:layer-norm}
and Theorem~\ref{prop:coefficients}.

To prove the H\"older estimates, we compress the weighted commutator
\(\lambda^{sM_c}[\Delta_{\natural,s},a]\lambda^{sM_c}\) between two
families of $\natural$-parts, chosen so that only one block of coefficients
contributes and the source set of the output parts is strictly
contained in that of the input parts. By Lemma~\ref{lem:nested}, the
compression is the commutator of a $\natural$-part Laplacian with
multiplication by the block, minus multiplication by the block times a
positive potential (Lemma~\ref{lem:compression}). Two facts about the
unit space then finish the proof. Commutators with locally constant
functions have finite rank but multiplication operators are not
compact. Hence the essential norm detects the potential term and with
it the size of the block (Lemma~\ref{lem:essential-norm}). Further,
commutators with $\natural$-part Laplacians control H\"older continuity of
order \(2s\) (Lemma~\ref{lem:local-variation}). The choice of the parts
in Lemma~\ref{lem:suffix} and the division of pairs into classes after
it are bookkeeping that the reader may forget, apart from two facts:
pairs of given lengths lie in at most \(N^{N+4}\) classes and the potential
is bounded below independently of the class. Throughout the section, \(C\)
and \(c\) denote positive constants that depend only on \(A\),
\(\lambda\), and a compact interval in $(0,\infty)$ containing
\(s\); their values may change from line to line.

For a reduced pair \((\alpha,\beta)\), let
\(Z_{\alpha,\beta}=\bigsqcup_{j\in J(\alpha,\beta)}K(j)\subseteq \Sigma_A\) be the set of
tails that are admissible after both \(\alpha\) and \(\beta\). Every
\(a\in C_c^\infty(G_A)\) has a unique finite expansion
\begin{equation}
\label{eq:expansion}
 a=M_{f_{\varnothing,\varnothing}}
 +\sum_{(\alpha,\beta)\ne(\varnothing,\varnothing)}
    S_\alpha M_{f_{\alpha,\beta}}S_\beta^*,
\end{equation}
where the sum ranges over reduced pairs and each coefficient
\(f_{\alpha,\beta}\) is a locally constant function on \(\Sigma_A\)
supported in \(Z_{\alpha,\beta}\). Indeed, if \(f\) is supported in
\(Z_{\alpha,\beta}\) then \(S_\alpha M_fS_\beta^*\) is convolution by
the function on \(G_A\) that is supported in \(X_{\alpha,\beta}\) and
takes the value \(f(z)\) at the arrow
\((\alpha z,|\alpha|-|\beta|,\beta z)\). In other words,
\(f_{\alpha,\beta}(z)=a(\alpha z,|\alpha|-|\beta|,\beta z)\) for $z\in Z_{\alpha,\beta}$ and
\eqref{eq:expansion} is the decomposition of the function \(a\) over
the $\natural$-parts \(X_{\alpha,\beta}\). For \(p,r\geq0\), we call the sum
\(a_{p,r}\) of the terms in \eqref{eq:expansion} with \(|\alpha|=p\)
and \(|\beta|=r\) the \((p,r)\)-layer of \(a\); in particular,
\(a_{0,0}=M_{f_{\varnothing,\varnothing}}\). The gauge component
\(a_d\) is the sum of the layers \(a_{p,r}\) with \(p-r=d\).

For fixed \(p\) and \(r\), we arrange the coefficients of \(a_{p,r}\)
in the matrix-valued function \(z\mapsto[f_{\alpha,\beta}(z)]_{|\alpha|=p,|\beta|=r}\)
on \(\Sigma_A\), with rows indexed by the admissible words \(\alpha\) of
length \(p\), columns indexed by the admissible words \(\beta\) of
length \(r\), and entry zero when \((\alpha,\beta)\) is not a reduced
pair. We call the matrix-valued function \([f_{\alpha,\beta}]_{|\alpha|=p,|\beta|=r}\) the coefficient matrix of \(a_{p,r}\).
The norm of \(a_{p,r}\) can be read off from its coefficient matrix.

\begin{lemma}\label{lem:layer-norm}
Let \(p,r\geq0\). For all admissible words \(\alpha\) and \(\beta\) of
lengths \(p\) and \(r\), let \(g_{\alpha,\beta}\in C(\Sigma_A)\) be
supported in the set of tails admissible after both \(\alpha\) and
\(\beta\). Then
\[
 \Bigl\|\sum_{|\alpha|=p,|\beta|=r}S_\alpha M_{g_{\alpha,\beta}}S_\beta^*\Bigr\|
 =\sup_{z\in\Sigma_A}\bigl\|[g_{\alpha,\beta}(z)]_{|\alpha|=p,|\beta|=r}\bigr\|,
\]
where the norm on the right is the operator norm of a matrix. In
particular, \(\|a_{p,r}\|\) is the supremum of the norms of the values
of its coefficient matrix.
\end{lemma}

\begin{proof}
For an admissible word \(\alpha\) of
length \(p\), by the Cuntz--Krieger relations, \(S_\alpha^*S_\alpha\)
is multiplication by the indicator function of the set of tails
admissible after \(\alpha\) and \(S_\alpha^*S_{\alpha'}=0\) for
distinct words \(\alpha\) and \(\alpha'\) of length \(p\). Define
\(V_p:\bigoplus_{|\alpha|=p}L^2(G_A,\mu_{G_A})\to L^2(G_A,\mu_{G_A})\) by
\(V_p((\xi_\alpha)_\alpha)=\sum_\alpha S_\alpha\xi_\alpha\). Then
\(V_p^*V_p\) is the diagonal operator with entries
\(S_\alpha^*S_\alpha\) and so \(V_p\) is a partial isometry. Define
\(V_r\) in the same way and let \(M_g\) be the operator matrix
\([M_{g_{\alpha,\beta}}]\) from \(\bigoplus_{|\beta|=r}L^2(G_A,\mu_{G_A})\) to
\(\bigoplus_{|\alpha|=p}L^2(G_A,\mu_{G_A})\). The sum in the lemma equals
\(V_pM_gV_r^*\). Since \(S_\alpha^*S_\alpha\) and
\(S_\beta^*S_\beta\) act as the identity on the support of
\(g_{\alpha,\beta}\), we have
\(M_g=V_p^*V_pM_gV_r^*V_r\). Hence
\[
 \|V_pM_gV_r^*\|\leq\|M_g\|
 =\|V_p^*(V_pM_gV_r^*)V_r\|\leq\|V_pM_gV_r^*\|.
\]
Finally, \(f\mapsto M_f\) is an injective \(*\)-homomorphism from
\(C(\Sigma_A)\) to \(\mathbb B(L^2(G_A,\mu_{G_A}))\): on the summand
\(L^2(X_{\varnothing,\varnothing})=L^2(\Sigma_A,\mu)\) it acts by
multiplication and \(\mu\) has full support. 
Therefore \(\|M_g\|=\sup_z\|[g_{\alpha,\beta}(z)]_{|\alpha|=p,|\beta|=r}\|\), as required.
\end{proof}

\begin{theorem}
\label{prop:coefficients}
There is a constant \(C\), depending only on \(A\), \(\lambda\), and 
a compact interval in $(0,\infty)$ containing \(s\), such that the following holds for every
\(a\in C_c^\infty(G_A)\) and all \(p,r\geq0\). The coefficient matrix
 \([f_{\alpha,\beta}]_{|\alpha|=p,|\beta|=r}\) of \(a_{p,r}\) constructed from 
 the decomposition \eqref{eq:expansion} satisfies
\begin{equation}\label{eq:coefficient-holder}
 \bigl\|[f_{\alpha,\beta}(z)-f_{\alpha,\beta}(z')]_{\alpha,\beta}\bigr\|
 \leq C\lambda^{-s(p+r)}d(z,z')^{2s}\,\mathsf L_s(a)
 \qquad(z,z'\in\Sigma_A).
\end{equation}
If \((p,r)\neq(0,0)\) then also
\begin{equation}\label{eq:layer-size}
 \|a_{p,r}\|\leq C\lambda^{-s(p+r)}\mathsf L_s(a).
\end{equation}
\end{theorem}

The proof of Theorem~\ref{prop:coefficients} can be found at the end of this section, on page \pageref{proof:coefficients}.
We first prove a series of lemmas.
Let us read \eqref{eq:coefficient-holder} entry by entry. For arrows
\(\gamma=(\alpha z,p-r,\beta z)\) and \(\gamma'=(\alpha z',p-r,\beta z')\)
in a part \(X_{\alpha,\beta}\) with \(|\alpha|=p\) and \(|\beta|=r\),
the distances between ranges and between sources are
\(\lambda^{-p}d(z,z')\) and \(\lambda^{-r}d(z,z')\), by
\eqref{eq:range-source}. Since \(a(\gamma)=f_{\alpha,\beta}(z)\), we
obtain
\[
 |a(\gamma)-a(\gamma')|
 \leq C\bigl(d(\mathsf r(\gamma),\mathsf r(\gamma'))\,
      d(\mathsf s(\gamma),\mathsf s(\gamma'))\bigr)^{s}
   \mathsf L_s(a).
\]
So, on each part, \(a\) is H\"older continuous of order \(2s\) for the
geometric mean of the two distances. By \eqref{eq:layer-size}, away
from the unit space \(a\) is also bounded by a multiple of
\(\lambda^{-s(p+r)}\mathsf L_s(a)\). Applying the theorem to the
gauge component \(a_{p-r}\), which has the same \((p,r)\)-layer as
\(a\), we obtain \eqref{eq:coefficient-holder} and
\eqref{eq:layer-size} with
\(\lambda^{-2s|t-1/2||p-r|}\mathsf L_{s,t}(a)\) in place of
\(\mathsf L_s(a)\), for every \(t\in[0,1]\), by
\eqref{eq:degree-weights} and Remark~\ref{rem:expectations}.

The next two lemmas concern the unit space alone. Let
\(U\subseteq\Sigma_A\) be a nonempty clopen set and let \(F\) be a
locally constant function on \(U\) whose values are complex matrices
with rows indexed by a finite set \(I\) and columns indexed by a finite
set \(I'\). We write \(M_F\) for multiplication by \(F\), from
\(L^2(U,\mu)\otimes\mathbb C^{I'}\) to \(L^2(U,\mu)\otimes\mathbb C^I\),
and let \(\Delta_{U,s}\) act on each component. By
\eqref{eq:regional}, the commutator
\([\Delta_{U,s},M_F]=\Delta_{U,s}M_F-M_F\Delta_{U,s}\) is the integral
operator
\begin{equation}\label{eq:commutator-kernel}
 ([\Delta_{U,s},M_F]\xi)(x)
 =\int_U\frac{F(x)-F(y)}{d(x,y)^{\delta+2s}}\,\xi(y)\,d\mu(y).
\end{equation}
For a set \(V\subseteq U\) of positive measure, we write
$$\langle F\rangle_V=\mu(V)^{-1}\int_VF\,d\mu$$ 
for the average of
\(F\) over \(V\).

\begin{lemma}\label{lem:essential-norm}
Let \(U\) and \(F\) be as above and let \(b\) be a locally
constant function on \(U\). Then \([\Delta_{U,s},M_F]\) has finite
rank and
\begin{equation}\label{eq:matrix-essential}
 \sup_{x\in U}\|b(x)F(x)\|
 \leq\bigl\|[\Delta_{U,s},M_F]-M_{bF}\bigr\|.
\end{equation}
In particular,
\(\|[\Delta_{U,s},M_F]\|\leq2\,\|[\Delta_{U,s},M_F]-M_{bF}\|\).
\end{lemma}

\begin{proof}
Choose \(\ell\) such that \(U\) is a union of cylinders of length
\(\ell\) on each of which \(F\) and \(b\) are constant. The integral kernel in
\eqref{eq:commutator-kernel} vanishes when \(x\) and \(y\) lie in the
same such cylinder. Otherwise both \(F(x)-F(y)\) and \(d(x,y)\) depend
only on the two cylinders containing \(x\) and \(y\). So the kernel is
a finite sum of constant matrices multiplied by functions
\(\mathbf1_V(x)\mathbf1_{V'}(y)\) and the commutator has finite rank.
Write \(T=-[\Delta_{U,s},M_F]\), so that
\([\Delta_{U,s},M_F]-M_{bF}=-(M_{bF}+T)\) with \(T\) compact. Let \(V\subseteq U\) be a cylinder of length \(\ell\)
on which \(\|b(x)F(x)\|\) takes its largest value, let \(F_0\) be the
value of \(bF\) on \(V\), and let \(v\in\mathbb C^{I'}\) be a unit
vector with \(\|F_0v\|=\|F_0\|\). Since \(\mu\) has no atoms,
\(L^2(V)\) contains an infinite orthonormal sequence \((e_n)_{n\in \mathbb{N}}\). The vectors
\(e_n\otimes v\) tend weakly to zero, so that
\(T(e_n\otimes v)\to0\), and \(\|M_{bF}(e_n\otimes v)\|=\|F_0\|\) for
every \(n\). Hence
\(\|M_{bF}+T\|\geq\|F_0\|=\sup_x\|b(x)F(x)\|=\|M_{bF}\|\). By \eqref{eq:matrix-essential} and the triangle inequality,
\(\|[\Delta_{U,s},M_F]\|\leq\|[\Delta_{U,s},M_F]-M_{bF}\|+\|M_{bF}\|
\leq2\,\|[\Delta_{U,s},M_F]-M_{bF}\|\).
\end{proof}

For a point \(x\in\Sigma_A\) and \(n\geq0\), we write \(x|_n\in V_A\) for the
finite admissible word formed by the first \(n\) letters of \(x\).
For a continuous function \(F\) on \(U\) whose values are complex
matrices, we read \(\|[\Delta_{U,s},M_F]\|\) as the norm, possibly
infinite, of the form
\((\xi,\zeta)\mapsto\langle M_F\xi,\Delta_{U,s}\zeta\rangle
-\langle M_F\Delta_{U,s}\xi,\zeta\rangle\) on locally constant vectors.
For locally constant \(F\), it is the norm of the operator
\eqref{eq:commutator-kernel}.

\begin{lemma}\label{lem:local-variation}
Let \(U\subseteq\Sigma_A\) be a nonempty clopen set and let \(F\) be a
continuous function on \(U\) whose values are complex matrices. If
\(x,y\in U\) are distinct and \(K(x\wedge y)\subseteq U\) then
\begin{equation}\label{eq:local-variation}
 \|F(x)-F(y)\|\leq C\,d(x,y)^{2s}\,\bigl\|[\Delta_{U,s},M_F]\bigr\|.
\end{equation}
\end{lemma}

\begin{proof}
Let \(\eta\) be an admissible word
of length \(h\) with \(K(\eta)\subseteq U\) and let \(j\ne l\)
be two letters that can follow \(\eta\). We first compare the averages of
\(F\) over \(K(\eta j)\) and \(K(\eta l)\). Let \(e_j\) and \(e_l\) be
the normalised indicator functions of these two cylinders. For
\(x\in K(\eta j)\) and \(y\in K(\eta l)\) we have \(|x\wedge y|=h\), that is, \(d(x,y)=\lambda^{-h}\),
and so the kernel \(d(x,y)^{-\delta-2s}\) has the constant value
\(\lambda^{h(\delta+2s)}\) there. Let us consider the compression of
\([\Delta_{U,s},M_F]\) from the functions \(e_l\otimes u\) with
\(u\in\mathbb C^{I'}\) to the functions \(e_j\otimes v\) with
\(v\in\mathbb C^I\), which by \eqref{eq:regional}, since \(e_j\) and
\(e_l\) have disjoint supports, is given by the matrix
\begin{multline*}
 \iint\frac{e_j(x)\bigl(F(x)-F(y)\bigr)e_l(y)}{d(x,y)^{\delta+2s}}
 \,d\mu(y)\,d\mu(x)\\
 =\lambda^{h(\delta+2s)}
 \sqrt{\mu(K(\eta j))\,\mu(K(\eta l))}\,
 \bigl(\langle F\rangle_{K(\eta j)}-\langle F\rangle_{K(\eta l)}\bigr),
\end{multline*}
and whose norm is at most \(\|[\Delta_{U,s},M_F]\|\). By \eqref{eq:cylinders}, both measures
are at least \(c\rho(A)^{-(h+1)}\). Since \(\lambda^{h\delta}=\rho(A)^h\),
the scalar factor is at least \(c\lambda^{2sh}\) and we obtain
\begin{equation}\label{eq:sibling-averages}
 \bigl\|\langle F\rangle_{K(\eta j)}-\langle F\rangle_{K(\eta l)}\bigr\|
 \leq C\lambda^{-2sh}\bigl\|[\Delta_{U,s},M_F]\bigr\|.
\end{equation}

We now telescope. Let \(x\ne y\) be as in the lemma and put
\(h=|x\wedge y|\), so that \(d(x,y)=\lambda^{-h}\). For \(n\geq h\),
the cylinder \(K(x|_n)\) is contained in \(K(x\wedge y)\subseteq U\)
and we have
\[
 \langle F\rangle_{K(x|_{n+1})}-\langle F\rangle_{K(x|_n)}
 =\sum_l\frac{\mu(K(x|_nl))}{\mu(K(x|_n))}
  \bigl(\langle F\rangle_{K(x|_{n+1})}-\langle F\rangle_{K(x|_nl)}\bigr),
\]
where \(l\) runs over the letters that can follow \(x|_n\). This is a
convex combination of the differences estimated in
\eqref{eq:sibling-averages}, with \(n\) in place of \(h\). Since \(F\)
is continuous, \(\langle F\rangle_{K(x|_n)}\to F(x)\) as
\(n\to\infty\). Summing over \(n\geq h+1\), we obtain
\[
 \bigl\|F(x)-\langle F\rangle_{K(x|_{h+1})}\bigr\|
 \leq C(1-\lambda^{-2s})^{-1}\lambda^{-2s(h+1)}\bigl\|[\Delta_{U,s},M_F]\bigr\|,
\]
and likewise for \(y\). Since \(x\) and \(y\) agree in their first
\(h\) letters and differ in the next one, the cylinders
\(K(x|_{h+1})\) and \(K(y|_{h+1})\) are of the form \(K(\eta j)\) and
\(K(\eta l)\) with \(\eta=x|_h\). By \eqref{eq:sibling-averages} and the
triangle inequality, we obtain \eqref{eq:local-variation} with the
constant \(C(1+2\lambda^{-2s}(1-\lambda^{-2s})^{-1})\), as required.
\end{proof}

We now return to the groupoid and construct the source sets
\(Y'\subsetneq Y\) of the output and input parts of the compression.

\begin{lemma}\label{lem:suffix}
There is a constant \(b_0>0\), depending only on \(A\), with the
following property. Let
\((\alpha,\beta)\) be a reduced pair with \(r=|\beta|\geq1\) and write
\(\beta=\beta'\theta\), where \(|\theta|=k=\min(r,N+2)\). Then
\((\alpha,\theta)\) is a reduced pair with
\(J(\alpha,\theta)=J(\alpha,\beta)\),
\[
 Y'=\mathsf s(X_{\alpha,\theta})
 \subsetneq Y=\mathsf s(X_{\beta',\varnothing}),
\]
and the function \(b\) of Lemma~\ref{lem:nested} for \(Y'\subseteq Y\)
satisfies \(b\geq b_0\). Hence, if \(E:L^2(Y')\to L^2(Y)\)
denotes extension by zero then
\begin{equation}\label{eq:compressed-laplacian}
 E^*\Delta_{Y,s}E=\Delta_{Y',s}+M_b
\end{equation}
on the locally constant functions on \(Y'\).
\end{lemma}

\begin{proof}
Call a letter \(i\) a branching vertex if \(A_{ij}=1\) for at least two
letters \(j\). Let us first show that every admissible word of length
\(N+2\) has a branching vertex among its first \(N+1\) letters.
Suppose that \(w_1\cdots w_{N+1}\) is an admissible word in which no
letter is a branching vertex. Then each letter \(w_i\) has a single
successor, which for \(i\leq N\) is \(w_{i+1}\). Some letter occurs
twice, say \(w_m=w_n\) with \(m<n\). Hence \(w_m\cdots w_n\) is a
directed cycle in the graph of \(A\) and no edge leaves any vertex of
this cycle. Since \(A\) is irreducible, every vertex can be reached
from \(w_m\). Every vertex therefore lies on the cycle and has a single
successor. In other words, \(A\) is the permutation matrix of the
cycle, contrary to our standing assumption. 

The pair \((\alpha,\theta)\) is reduced. If \(\alpha\ne\varnothing\),
its last letter differs from the last letter of \(\beta\), which is the
last letter of \(\theta\). Further, a letter can follow \(\theta\) if
and only if it can follow \(\beta\). Hence
\(J(\alpha,\theta)=J(\alpha,\beta)\ne\varnothing\).

By \eqref{eq:source-set}, we have
\(Y'=\bigsqcup_{j\in J(\alpha,\theta)}K(\theta j)\). On the other
hand, \(Y\) consists of the points \(y\in\Sigma_A\) for which
\(\beta'y\) is admissible. Since \(\beta'\theta=\beta\) is admissible,
we have \(Y'\subseteq K(\theta)\subseteq Y\). We now find a cylinder
of length at most \(N+2\) in \(Y\setminus K(\theta)\). If
\(\beta'=\varnothing\) then \(Y=\Sigma_A\), which contains the
nonempty cylinders \(K(j)\) for the letters \(j\ne\theta_1\); there are
such letters because \(N\geq2\), a \(1\times1\) irreducible matrix
being a permutation matrix. If \(\beta'\ne\varnothing\) then \(r>N+2\)
and \(|\theta|=N+2\). By the first paragraph, some letter \(\theta_i\)
with \(i\leq N+1\) is then a branching vertex. Choose a successor
\(j'\ne\theta_{i+1}\) of \(\theta_i\). The cylinder
\(K(\theta_1\cdots\theta_ij')\) is nonempty, lies in \(Y\) because
\(\theta_1\) can follow \(\beta'\), and is disjoint from \(K(\theta)\).
In particular, \(Y'\neq Y\).

Now let \(x\in Y'\). Since \(d\leq1\), we have
\(b(x)\geq\mu(Y\setminus Y')\). By the previous paragraph and
\eqref{eq:cylinders}, the right-hand side is at least
\(b_0=c\rho(A)^{-N-2}\).
We obtain \eqref{eq:compressed-laplacian} from Lemma~\ref{lem:nested},
as required.
\end{proof}

For each reduced pair \((\alpha,\beta)\) with \(r=|\beta|\geq1\), put
\(k=\min(r,N+2)\) and write \(\beta=\beta'\theta\) with \(|\theta|=k\),
as in Lemma~\ref{lem:suffix}. Let us divide these pairs into classes,
two pairs belonging to one class when they agree in \(\theta\), in the
last letter of \(\alpha\), and in the last letter of \(\beta'\), where
the empty word counts as having a last letter of its own. The pairs
with \(|\alpha|=p\) and \(|\beta|=r\) lie in at most \(N^{N+4}\)
classes. The set
\(Y\) of Lemma~\ref{lem:suffix} depends only on the last letter of
\(\beta'\). The set \(Y'\) depends only
on \(\theta\) and \(J(\alpha,\theta)\), hence only on \(\theta\) and
the last letter of \(\alpha\). So
\(Y\), \(Y'\), \(J(\alpha,\theta)=J(\alpha,\beta)\), and the function
\(b\) depend only on the class.

Let \(a\in C_c^\infty(G_A)\). Fix a class, a finite set \(R\) of
words that occur as \(\alpha\) in its pairs, and a finite set \(R'\) of
words that occur as \(\beta'\). For \(\alpha\in R\) and
\(\beta'\in R'\), the word \(\beta'\theta\) is admissible and
\(J(\alpha,\beta'\theta)=J(\alpha,\theta)\), so that
\((\alpha,\beta'\theta)\) is a reduced pair in the class. We consider
the function \(G(z)=[f_{\alpha,\beta'\theta}(z)]_{\alpha\in R,\beta'\in R'}\),
with rows indexed by \(R\) and columns indexed by \(R'\). Its entries
vanish unless \(z_1\in J(\alpha,\theta)\), that is, unless
\(\theta z\in Y'\). We transform $G$ into a matrix-valued function $F$
on \(Y'\) by putting
\begin{equation}\label{eq:block}
 F(\theta z)_{\alpha,\beta'}=\lambda^{s(|\alpha|+|\beta'|-k)}\,
 G(z)_{\alpha,\beta'}
 \qquad(\theta z\in Y').
\end{equation}
When \(R\) and \(R'\) consist of the words of lengths \(p\) and
\(r-k\) that occur in the class, we call \(G\) the block of the
coefficient matrix of \(a_{p,r}\) belonging to the class. The
coefficient matrix of \(a_{p,r}\) is the sum of its blocks, each
padded with zeros.

\begin{lemma}\label{lem:compression}
Let \(a\in C_c^\infty(G_A)\) and let \(Y'\subsetneq Y\), \(b\), and
\(F\) belong to a class and to sets \(R\) and \(R'\) as in the
preceding paragraph. Then
\begin{equation}\label{eq:matrix-compression}
 \bigl\|[\Delta_{Y',s},M_F]-M_{bF}\bigr\|\leq\mathsf L_s(a).
\end{equation}
Furthermore,
\(\|[\Delta_{\Sigma_A,s},M_{f_{\varnothing,\varnothing}}]\|
\leq\mathsf L_s(a)\).
\end{lemma}

\begin{proof}
Let \(Q_{\mathrm{in}}\) be the orthogonal projection onto
\(\bigoplus_{\beta'\in R'}L^2(X_{\beta',\varnothing})\) and
\(Q_{\mathrm{out}}\) the orthogonal projection onto
\(\bigoplus_{\alpha\in R}L^2(X_{\alpha,\theta})\). We identify each summand with \(L^2(Y)\) or
with \(L^2(Y')\) through the source map, as in
\eqref{eq:hilbert-decomposition}. Since \(\Delta_{\natural,s}\) and
\(M_c\) are diagonal with respect to the parts, \(\Delta_{\natural,s}\)
then acts as \(\Delta_{Y,s}\) on each input summand and as
\(\Delta_{Y',s}\) on each output summand. Further, the weighting
\(\lambda^{sM_c}\) acts as the scalar \(\lambda^{s|\beta'|}\) on the
input summand of \(\beta'\) and as the scalar \(\lambda^{s(|\alpha|-k)}\)
on the output summand of \(\alpha\), because the cocycle equals
\(|\beta'|\) on \(X_{\beta',\varnothing}\) and \(|\alpha|-|\theta|=|\alpha|-k\)
on \(X_{\alpha,\theta}\).

Let us compute
\(Q_{\mathrm{out}}\lambda^{sM_c}a\lambda^{sM_c}Q_{\mathrm{in}}\). Recall that left
convolution acts separately on each source fibre:
\((a\xi)(\zeta)=\sum_{\zeta'}a(\zeta\zeta'^{-1})\xi(\zeta')\), where
\(\zeta'\) runs over the arrows with
\(\mathsf s(\zeta')=\mathsf s(\zeta)\). Take an output arrow
\(\zeta=(\alpha z,|\alpha|-k,\theta z)\in X_{\alpha,\theta}\). The
arrows in the input parts with source \(\theta z\) are the arrows
\(\zeta'=(\beta'\theta z,|\beta'|,\theta z)\in X_{\beta',\varnothing}\),
one for each \(\beta'\in R'\). For each of them,
\begin{equation}\label{eq:quotient-arrow}
 (\alpha z,|\alpha|-k,\theta z)
 (\beta'\theta z,|\beta'|,\theta z)^{-1}
 =(\alpha z,|\alpha|-|\beta'\theta|,\beta'\theta z)
 \in X_{\alpha,\beta'\theta}
\end{equation}
and at this arrow \(a\) takes the value
\(f_{\alpha,\beta'\theta}(z)=G(z)_{\alpha,\beta'}\). Hence, by
\eqref{eq:block},
\[
 (Q_{\mathrm{out}}\lambda^{sM_c}a\lambda^{sM_c}Q_{\mathrm{in}}\xi)_\alpha(\theta z)
 =\sum_{\beta'}F(\theta z)_{\alpha,\beta'}\,\xi_{\beta'}(\theta z).
\]
In other words,
\(Q_{\mathrm{out}}\lambda^{sM_c}a\lambda^{sM_c}Q_{\mathrm{in}}=M_FE^*\),
where \(E\) is extension by zero from \(Y'\) to \(Y\) in each input
component and \(E^*\) is restriction from \(Y\) to \(Y'\). Note that
only the coefficients \(f_{\alpha,\beta'\theta}\) with \(\alpha\in R\)
and \(\beta'\in R'\) enter.

Since \(E^*E=1\) and \(\Delta_{\natural,s}\) commutes with
\(\lambda^{sM_c}\), \(Q_{\mathrm{in}}\), and \(Q_{\mathrm{out}}\), we
obtain from Lemma~\ref{lem:suffix}, on locally constant functions,
\[
 Q_{\mathrm{out}}\lambda^{sM_c}[\Delta_{\natural,s},a]\lambda^{sM_c}
 Q_{\mathrm{in}}E
 =\Delta_{Y',s}M_FE^*E-M_FE^*\Delta_{Y,s}E
 =[\Delta_{Y',s},M_F]-M_{bF}.
\]
Since \(E\) is isometric, the left-hand side has norm at most
\(\mathsf L_s(a)\) and we obtain \eqref{eq:matrix-compression}.

To bound \(\|[\Delta_{\Sigma_A,s},M_{f_{\varnothing,\varnothing}}]\|\),
let \(Q_0\) be the orthogonal projection onto
\(L^2(X_{\varnothing,\varnothing})\), whose source set is
\(\Sigma_A\). It commutes with \(\Delta_{\natural,s}\) and with the
weighting, which is the identity on its range because \(c=0\) on
\(X_{\varnothing,\varnothing}\). Since two arrows in the unit space
with the same source coincide, we have
\(Q_0aQ_0=M_{f_{\varnothing,\varnothing}}\) by the convolution formula
above. Hence
\[
 \bigl\|[\Delta_{\Sigma_A,s},M_{f_{\varnothing,\varnothing}}]\bigr\|
 =\bigl\|Q_0\lambda^{sM_c}[\Delta_{\natural,s},a]\lambda^{sM_c}Q_0\bigr\|
 \leq\mathsf L_s(a),
\]
as required.
\end{proof}

In the proof, the output arrow \(\zeta=(\alpha z,|\alpha|-k,\theta z)\)
and the input arrow \(\zeta'=(\beta'\theta z,|\beta'|,\theta z)\) have
the common source \(\theta z\). Their ranges are the range and the
source of \(\zeta\zeta'^{-1}\in X_{\alpha,\beta'\theta}\). By
\eqref{eq:range-source}, the factors \(\lambda^{s(|\alpha|-k)}\) and
\(\lambda^{s|\beta'|}\) from the weighting turn
\(d(\theta z,\theta z')^{2s}\) into the \(2s\)-th power of the geometric
mean of \(d(\alpha z,\alpha z')\) and \(d(\beta'\theta z,\beta'\theta z')\). In the compression for the unit space, the
input and output parts coincide and no potential appears.

\begin{example}\label{example:full-shift-potential}
Let \(A\) be the matrix of the full \(2\)-shift, all of whose entries
are \(1\), and let \(a=S_2M_fS_1^*\). When we compress from the
functions on the unit space supported in \(K(1)\) to the part
\(X_{2,1}\), whose source set is \(K(1)\), we obtain
\([\Delta_{K(1),s},M_F]-\frac12M_F\) with \(F(1z)=f(z)\), where
\(\frac12=\mu(K(2))\) comes from the points of \(K(2)\), all at
distance \(1\) from \(K(1)\). So even a constant coefficient \(f\),
whose commutator vanishes, satisfies \(\|f\|_\infty\leq2\mathsf L_s(a)\)
by Lemma~\ref{lem:essential-norm}.
\end{example}

\begin{proof}[Proof of Theorem~\ref{prop:coefficients}]
\label{proof:coefficients}
Let us first take \((p,r)\neq(0,0)\). The layers of \(a^*\) are
\((a^*)_{r,p}=(a_{p,r})^*\). Hence the coefficient matrix of
\((a^*)_{r,p}\) is the pointwise adjoint of that of \(a_{p,r}\).
Further, \(\mathsf L_s(a^*)=\mathsf L_s(a)\) by
Proposition~\ref{prop:domain}. If \(r=0\) then \(p\geq1\) and the
bounds for \(a_{p,0}\) follow from those for \((a^*)_{0,p}\). We may
therefore assume that \(r\geq1\). Fix a class, with \(Y'\subsetneq Y\)
and \(b\) as above, let \(G\) be the block of the coefficient matrix of
\(a_{p,r}\) belonging to it, and let \(F\) be as in \eqref{eq:block}, so
that \(F(\theta z)=\lambda^{s(p+r-2k)}G(z)\). By
Lemma~\ref{lem:compression}, by Lemma~\ref{lem:essential-norm} with
\(U=Y'\), and by the bound \(b\geq b_0\) of Lemma~\ref{lem:suffix}, we
have
\[
 b_0\sup_{x\in Y'}\|F(x)\|\leq\mathsf L_s(a),
 \qquad
 \bigl\|[\Delta_{Y',s},M_F]\bigr\|\leq2\,\mathsf L_s(a).
\]
Since \(k\leq N+2\), every value of the block \(G\) has norm at most
\(b_0^{-1}\lambda^{2s(N+2)}\lambda^{-s(p+r)}\mathsf L_s(a)\).

Now let \(z,z'\in\Sigma_A\). If \(z_1=z'_1\) lies in
\(J(\alpha,\theta)\) then \(\theta z\) and \(\theta z'\) lie in the
cylinder \(K(\theta z_1)\) of length \(k+1\), which is contained in
\(Y'\) by \eqref{eq:source-set}. Since
\(d(\theta z,\theta z')=\lambda^{-k}d(z,z')\), we obtain from
Lemma~\ref{lem:local-variation} with \(U=Y'\)
\begin{multline*}
 \|G(z)-G(z')\|=\lambda^{-s(p+r-2k)}\|F(\theta z)-F(\theta z')\|\\
 \leq C\lambda^{-s(p+r)}d(z,z')^{2s}\,\bigl\|[\Delta_{Y',s},M_F]\bigr\|
 \leq C\lambda^{-s(p+r)}d(z,z')^{2s}\mathsf L_s(a).
\end{multline*}
If \(z_1=z'_1\) does not lie in \(J(\alpha,\theta)\) then
\(G(z)=G(z')=0\). If \(z_1\neq z'_1\) then \(d(z,z')=1\) and
\(\|G(z)-G(z')\|\) is at most twice the bound on the values of \(G\)
obtained above. In all cases, \(\|G(z)-G(z')\|\leq
C\lambda^{-s(p+r)}d(z,z')^{2s}\mathsf L_s(a)\). Since the coefficient
matrix of \(a_{p,r}\) is the sum of at most \(N^{N+4}\) blocks, each
padded with zeros, we obtain \eqref{eq:coefficient-holder} and, by
Lemma~\ref{lem:layer-norm}, \eqref{eq:layer-size}.

For \((p,r)=(0,0)\), the commutator of \(\Delta_{\Sigma_A,s}\) with
\(M_{f_{\varnothing,\varnothing}}\) has norm at most \(\mathsf L_s(a)\)
by Lemma~\ref{lem:compression}. Applying
Lemma~\ref{lem:local-variation} with \(U=\Sigma_A\), we
obtain \eqref{eq:coefficient-holder}, as required.
\end{proof}

\section{Finite-rank approximation}\label{sec:approximation}

The coefficient estimates of the preceding section will now be used in combination with Kaad's approximation theorem 
to show that $\mathsf L_s$ is a Lip-norm. 
We first recall a partial version of Kaad's approximation theorem
\cite[Theorem~3.1 and Definition~3.3]{KaadExternal}. Let
\(\mathcal X\) be a dense unital \(*\)-subspace of a unital
\(C^*\)-algebra and let \(\mathsf L\) be a \(*\)-invariant seminorm on
\(\mathcal X\) vanishing on the scalars. Suppose that
\begin{enumerate}
\item there is a constant \(C>0\) such that
\(\|[a]\|_{\mathcal X/\mathbb C1}\leq C\mathsf L(a)\) for all
\(a\in\mathcal X\), where \([a]\) is the class of \(a\) modulo
scalars; and
\item for every \(\varepsilon>0\) there is a unital bounded
finite-rank linear map \(\Phi_\varepsilon:\mathcal X\to\mathcal X\)
such that \(\|a-\Phi_\varepsilon(a)\|\leq\varepsilon\mathsf L(a)\)
for every \(a\in\mathcal X\).
\end{enumerate}
Then the restriction of \(\mathsf L\) to \(\mathcal X^{\mathrm{sa}}\) is a
Lip-norm. We note that finite-dimensional approximation has a long history 
of being used on an ad hoc basis in the study of compact quantum metric spaces. 
For instance, it underlies the AF-algebra construction of
Christensen and Ivan \cite[Theorem~2.1 and its proof]{ChristensenIvan}.

These conditions play the r\^oles of boundedness and total boundedness
in the Arzel\`a--Ascoli theorem, whose proof approximates a bounded
equicontinuous family of functions uniformly by functions that are
constant on the pieces of a fine finite partition. We follow this
route. By Theorem~\ref{prop:coefficients}, the coefficients of the
polynomial elements \(a\) of \(O_A\) with \(\mathsf L_s(a)\leq1\) are equicontinuous and,
away from the unit space, bounded, with bounds that decay in the word
lengths. The maps \(\Phi_{m,h}\) below discard the layers with long
words and average the other coefficients over cylinders.

Let \(E_{\Sigma_A}:O_A\to C(\Sigma_A)\) be the diagonal conditional
expectation; on polynomials, it is restriction to the unit space.
Let \((\alpha,\beta)\) be a reduced pair and let \(a\) be a
polynomial. Evaluating the convolution product at a unit
\((z,0,z)\), we find that \(E_{\Sigma_A}(S_\alpha^*aS_\beta)(z)\) is
the value of \(a\) at the arrow \((\alpha z,|\alpha|-|\beta|,\beta z)\)
if \(\alpha z\) and \(\beta z\) are admissible, and zero otherwise.
Hence the coefficient \(f_{\alpha,\beta}\) in \eqref{eq:expansion}
is
\begin{equation}\label{eq:coefficient-extraction}
 f_{\alpha,\beta}
 =E_{\Sigma_A}(S_\alpha^*aS_\beta).
\end{equation}
We use \eqref{eq:coefficient-extraction} to define the coefficients
\(f_{\alpha,\beta}\), and hence the layers \(a_{p,r}\), for every
\(a\in O_A\). Each
coefficient map \(a\mapsto f_{\alpha,\beta}\) is contractive from
\(O_A\) to \(C(\Sigma_A)\).

For \(h\geq0\), write \(\mathbb E_h\) for the conditional expectation
with respect to \(\mu\) onto the functions that are constant on every
cylinder of length \(h\); in particular,
\(\mathbb E_0f=(\int f\,d\mu)1\). We apply \(\mathbb E_h\) to
matrix-valued functions entry by entry. For \(a\in O_A\),
\((p,r)\ne(0,0)\), and \(h\geq1\), we write \(\mathbb E_ha_{p,r}\) for the element obtained by
applying \(\mathbb E_h\) to every coefficient in \(a_{p,r}\). Since
\(Z_{\alpha,\beta}\) is a union of cylinders of length one,
\(\mathbb E_hf_{\alpha,\beta}\) is again supported in
\(Z_{\alpha,\beta}\) and \(\mathbb E_ha_{p,r}\) is a sum of the same
form. The ranges of \(\mathbb E_h\) are finite-dimensional subalgebras
of \(C(\Sigma_A)\). 

Let us turn the H\"older estimates of Theorem~\ref{prop:coefficients} into approximation by \(\mathbb E_h\).
Let \(L\geq0\) and let \(g\) be a function on \(\Sigma_A\) whose values
are matrices, with \(\|g(z)-g(z')\|\leq L\,d(z,z')^{2s}\) for all
\(z,z'\in\Sigma_A\). For \(z\) in a cylinder \(V\) of length \(h\),
the value \((\mathbb E_hg)(z)\) is the average of \(g\) over \(V\) and
\(d(z,z')\leq\lambda^{-h}\) for every \(z'\in V\). Hence
\begin{equation}\label{eq:averaging}
 \sup_{z\in\Sigma_A}\|g(z)-(\mathbb E_hg)(z)\|\leq L\lambda^{-2sh}
 \qquad(h\geq0).
\end{equation}
For \(m\geq0\) and \(h\geq1\), set
\begin{equation}\label{eq:finite-rank-map}
 \Phi_{m,h}(a)
 =M_{\mathbb E_hf_{\varnothing,\varnothing}}
 +\sum_{\substack{0\leq p,r\leq m\\(p,r)\ne(0,0)}}
    \mathbb E_h a_{p,r},
 \qquad
 \phi(a)=\int E_{\Sigma_A}(a)\,d\mu.
\end{equation}
For the conformal measure, \(\phi\) is the KMS state of the gauge
action on \(O_A\).
Since the coefficient maps are bounded, the sum in
\eqref{eq:finite-rank-map} is finite, and \(\mathbb E_h\) has
finite-dimensional range, \(\Phi_{m,h}\) is a bounded linear map of
finite rank on \(O_A\). It is unital, maps polynomials to
polynomials, and commutes with taking adjoints.

Since \(\gamma_z(S_\alpha M_fS_\beta^*)=z^{|\alpha|-|\beta|}S_\alpha
M_fS_\beta^*\), the elements \(a_{p,r}\) and \(\mathbb E_ha_{p,r}\)
lie in the spectral subspace of the gauge action for the degree
\(p-r\). So the range of \(\Phi_{m,h}\) is contained in the sum of
the spectral subspaces for the degrees \(-m,\ldots,m\).
Approximation by finitely many spectral subspaces is used in Li's
work on compact-group actions
\cite[Theorem~4.1 and Lemma~4.4]{LiTheta}. For circle actions,
Kaad \cite[Theorems~3.6 and~5.1]{KaadCircleBundles} combines this
approach with estimates on the fixed-point algebra and the derivative
of the action. In our case, we obtain the following corollary of
Theorem~\ref{prop:coefficients}.

\begin{corollary}\label{prop:approximation}
There is a constant \(C\), depending only on \(A\), \(\lambda\), and
a compact interval in $(0,\infty)$ containing \(s\), 
such that every \(a\in C_c^\infty(G_A)\) satisfies
\begin{align}
 \|a-\phi(a)1\|&\leq C\mathsf L_s(a),\label{eq:diameter}\\
 \|a-\Phi_{m,h}(a)\|
 &\leq C\bigl(\lambda^{-sm}+\lambda^{-2sh}\bigr)\mathsf L_s(a)
    \qquad(m\geq0,\ h\geq1).\label{eq:approximation}
\end{align}
\end{corollary}

\begin{proof}
Let \(C\) be at least the constant of
Theorem~\ref{prop:coefficients}. Let \((p,r)\neq(0,0)\) and
\(h\geq1\). The coefficient matrix of \(a_{p,r}-\mathbb E_ha_{p,r}\) is
the difference of that of \(a_{p,r}\) and its image under
\(\mathbb E_h\). By \eqref{eq:coefficient-holder},
\eqref{eq:averaging}, and Lemma~\ref{lem:layer-norm}, we have
\begin{equation}\label{eq:layer-variation}
 \|a_{p,r}-\mathbb E_ha_{p,r}\|\leq C\lambda^{-s(p+r)-2sh}\mathsf L_s(a).
\end{equation}
In the same way, from \eqref{eq:coefficient-holder} for
\((p,r)=(0,0)\) and \eqref{eq:averaging}, we obtain
\begin{equation}\label{eq:unit-variation}
 \|f_{\varnothing,\varnothing}-\mathbb E_hf_{\varnothing,\varnothing}\|_\infty
 \leq C\lambda^{-2sh}\mathsf L_s(a)
 \qquad(h\geq0).
\end{equation}
Since \(\phi(a)=\int f_{\varnothing,\varnothing}\,d\mu\), we have
\[
 a-\phi(a)1
 =M_{f_{\varnothing,\varnothing}-\mathbb E_0f_{\varnothing,\varnothing}}
 +\sum_{(p,r)\neq(0,0)}a_{p,r},
\]
where only finitely many terms are nonzero. By
\eqref{eq:unit-variation} with \(h=0\) and by \eqref{eq:layer-size},
we have
\[
 \|a-\phi(a)1\|
 \leq C\Bigl(1+\sum_{p,r\geq0}\lambda^{-s(p+r)}\Bigr)\mathsf L_s(a)
 =C\bigl(1+(1-\lambda^{-s})^{-2}\bigr)\mathsf L_s(a).
\]
Similarly, we have
\[
 a-\Phi_{m,h}(a)
 =M_{f_{\varnothing,\varnothing}-\mathbb E_hf_{\varnothing,\varnothing}}
 +\sum_{\substack{0\leq p,r\leq m\\(p,r)\ne(0,0)}}
    (a_{p,r}-\mathbb E_ha_{p,r})
 +\sum_{\max(p,r)>m}a_{p,r}.
\]
By \eqref{eq:unit-variation} and \eqref{eq:layer-variation}, the
first two terms have norm at most
\(C(1+(1-\lambda^{-s})^{-2})\lambda^{-2sh}\mathsf L_s(a)\). By
\eqref{eq:layer-size}, the last term has norm at most
\[
 C\sum_{\max(p,r)>m}\lambda^{-s(p+r)}\mathsf L_s(a)
 \leq2C(1-\lambda^{-s})^{-2}\lambda^{-s(m+1)}\mathsf L_s(a).
\]
Since \(\lambda^{-s(m+1)}\leq\lambda^{-sm}\), we thereby obtain
\eqref{eq:diameter} and \eqref{eq:approximation} with the constant
\(2C(1+(1-\lambda^{-s})^{-2})\), as required.
\end{proof}

\begin{proof}[Proof of Theorem~\ref{thm:main}]\label{proof:main}
We apply Kaad's approximation theorem with \(\mathcal X=C_c^\infty(G_A)\), a dense
unital \(*\)-subalgebra of \(O_A\), and \(\mathsf L=\mathsf L_s\). By
Proposition~\ref{prop:domain}, \(\mathsf L_s\) is a finite
\(*\)-invariant seminorm on \(\mathcal X\) vanishing on the scalars.
Since \(\|[a]\|_{\mathcal X/\mathbb C1}\leq\|a-\phi(a)1\|\), the
first condition follows from Corollary~\ref{prop:approximation}. In particular,
\(\mathsf L_s(a)=0\) if and only if \(a\) is a scalar. Given
\(\varepsilon>0\), choose \(m\) and \(h\) such that
\(C(\lambda^{-sm}+\lambda^{-2sh})\leq\varepsilon\). By
Corollary~\ref{prop:approximation}, the restriction of \(\Phi_{m,h}\) to
\(\mathcal X\) satisfies the second condition. By Kaad's approximation theorem,
the restriction of \(\mathsf L_s\) to \(C_c^\infty(G_A)^{\mathrm{sa}}\)
is a Lip-norm. We obtain the quantum Gromov--Hausdorff continuity in
\(s\) from Corollary~\ref{qgh:metrics} with \(t=\frac12\), and the
isometries of \((S(O_A),d_s)\) induced by the automorphisms
\(S_i\mapsto z_iS_{\sigma(i)}\) from Corollary~\ref{qi:classical} with
\(t=\frac12\), as required.
\end{proof}

\begin{corollary}\label{cor:all-t}
For every \(s>0\) and every \(t\in[0,1]\),
\(\mathsf L_{s,t}\) is a Lip-norm on
\(C_c^\infty(G_A)^{\mathrm{sa}}\).
\end{corollary}

\begin{proof}
By Proposition~\ref{prop:interpolation}, we have
\(\mathsf L_s\leq\mathsf L_{s,t}\) on \(C_c^\infty(G_A)\). Hence
Corollary~\ref{prop:approximation} holds with
\(\mathsf L_{s,t}\) in place of \(\mathsf L_s\). By
Proposition~\ref{prop:domain}, \(\mathsf L_{s,t}\) is a finite
\(*\)-invariant seminorm on \(C_c^\infty(G_A)\) vanishing on the
scalars. So, by Kaad's approximation theorem as in the proof of
Theorem~\ref{thm:main}, the restriction of \(\mathsf L_{s,t}\) to
\(C_c^\infty(G_A)^{\mathrm{sa}}\) is a Lip-norm, as required.
\end{proof}

\section{Quantum Gromov--Hausdorff continuity}
\label{sec:qgh-continuity}

In this section, we shall see that the compact quantum metric spaces defined by the seminorms
\(\mathsf L_{s,t}\) vary continuously with \(s\) and \(t\). We first identify the
closure of the seminorm \(\mathsf L_{s,t}\). The approximation used to identify the closure of 
\(\mathsf L_{s,t}\) is constructed
by averaging the approximations \(\Phi_{m,h}\) of \eqref{eq:finite-rank-map}. 
The averaging is what makes the approximations contract the commutator seminorm.

Fix $s>0$ and $t\in [0,1]$. For \(a\in O_A\) and \(\theta\in[0,1]\), we define the sesquilinear form $\tau_\theta(a)$ on vectors
\(\xi,\zeta\in C_c^\infty(G_A)\) by
\begin{equation}\label{eq:qgh-tau}
 \tau_\theta(a)(\xi,\zeta)
 =\langle a\mathfrak U^{1-\theta}\xi,
       \Delta_{\natural,s}\mathfrak U^\theta\zeta\rangle
  -\langle a\Delta_{\natural,s}\mathfrak U^{1-\theta}\xi,
       \mathfrak U^\theta\zeta\rangle .
\end{equation}
Let \(\|\tau_\theta(a)\|\) be the norm of $\tau_\theta(a)$, i.e. the 
supremum of the absolute value on $L^2$-unit
vectors in \(C_c^\infty(G_A)\). We set
\[
 \mathsf L_{s,t}^{\max}(a)
 =\max\{\|\tau_t(a)\|,\|\tau_{1-t}(a)\|\}.
\]
The closure \(\overline{\mathsf L}_{s,t}\) is the lower semicontinuous
seminorm on \(O_A^{\mathrm{sa}}\) whose unit ball is the norm closure of
the self-adjoint polynomial elements \(a\) of \(O_A\) with \(\mathsf L_{s,t}(a)\leq1\),
as in \cite[Definition~4.5]{RieffelStateSpaces}.

\begin{theorem}\label{qgh:closure}
For every \(s>0\) and \(t\in[0,1]\), we have 
\( \overline{\mathsf L}_{s,t}=\mathsf L_{s,t}^{\max} \) on \( O_A^{\mathrm{sa}} \).
More precisely, there are finite-rank unital completely positive maps
\(\Psi_n:O_A\to C_c^\infty(G_A)\) such that
\[
 \Psi_n(a)\longrightarrow a,\qquad
 \mathsf L_{s,t}(\Psi_n(a))\leq\mathsf L_{s,t}^{\max}(a)
 \quad(a\in O_A).
\]
The maps $\Psi_n$ are independent of \(s\) and \(t\).
\end{theorem}

\begin{proof}
For fixed $\xi,\zeta\in C^\infty_c(G_A)$, the linear functional 
$a\mapsto \tau_\theta(a)(\xi,\zeta)$ in \eqref{eq:qgh-tau} is norm-continuous in $a$.
Therefore \(\mathsf L_{s,t}^{\max}\), a supremum of absolute values of
norm-continuous linear functionals in \(a\), is lower
semicontinuous. On polynomials \(\mathsf L_{s,t}^{\max}\) agrees with \(\mathsf L_{s,t}\) and
the adjoint identity
\(\overline{\tau_\theta(a)(\xi,\zeta)}
=-\tau_{1-\theta}(a^*)(\zeta,\xi)\)
shows that \(\mathsf L_{s,t}^{\max}\) is a *-invariant seminorm. Thus
\(\mathsf L_{s,t}^{\max}\leq\overline{\mathsf L}_{s,t}\).

Here is the approximation giving the reverse inequality. For a letter \(j\),
write \(P_j=S_jS_j^*\) and let \(\phi_j\) be the normalised restriction
of \(\phi\) to \(P_jO_AP_j\). Let \(V_A^p(j)\) be the admissible words
\(\gamma\) of length \(p\) for which \(\gamma j\) is admissible. Define
\begin{align*}
 \phi_{p,q}(a)
 &=\sum_j\sum_{\gamma\in V_A^p(j)}\sum_{\eta\in V_A^q(j)}
   \phi_j(P_jS_\gamma^*aS_\eta P_j)\,S_\gamma P_jS_\eta^*,\\
 \Psi_n(a)&=\frac1{n+1}\sum_{p,q=n}^{2n}\phi_{p,q}(a).
\end{align*}
Each \(\phi_{p,q}\) has finite rank and takes values in
\(C_c^\infty(G_A)\). In the coefficient expansion \eqref{eq:expansion},
the action of $\Psi_n$ is particularly simple. If \((\alpha,\beta)\) is reduced and
\(f=f_{\alpha,\beta}\) then
\begin{equation}
\label{eq:rthe5ye5635ej65j}
 \Psi_n(S_\alpha M_fS_\beta^*)
 =\frac1{n+1}\sum_{k\in \mathfrak{k}_n(\alpha,\beta)}
       S_\alpha M_{\mathbb E_{k+1}f}S_\beta^*,
\end{equation}
where the summation is over $\mathfrak{k}_n(\alpha,\beta):=\{k\geq0:n\leq|\alpha|+k\leq2n,\ n\leq|\beta|+k\leq2n\}$.
For a linear combination \(a\) of products \(S_\gamma S_\eta^*\) with
\(|\gamma|,|\eta|\leq n\),
\begin{equation}
\label{fejereada}
 \Psi_n(a)=\sum_{|d|\leq n}
       \left(1-\frac{|d|}{n+1}\right)a_d,
\end{equation}
where \(a=\sum_da_d\) is the sum of the gauge components of \(a\).

We now show that $\Psi_n$ is unital and completely positive 
and set up the proof that $\Psi_n$ is contractive in the seminorms. 
Put \(\mathcal{I}=\{n,\ldots,2n\}\) and factor
\(\Psi_n=\mathcal C_\mathcal{I}\mathcal E_\mathcal{I}\Gamma_\mathcal{I}\), where
\begin{align*}
\Gamma_\mathcal{I}:O_A & \to M_\mathcal{I}(O_A),
&\Gamma_\mathcal{I}(a) & := [a_{p-q}]_{p,q\in \mathcal{I}},\\
\mathcal E_\mathcal{I}:M_\mathcal{I}(O_A) & \to M_\mathcal{I}(O_A),
&\mathcal E_\mathcal{I}([x_{pq}]) & =[\phi_{p,q}(x_{pq})],\\
\mathcal C_\mathcal{I}:M_\mathcal{I}(O_A) & \to O_A,
&\mathcal C_\mathcal{I}([x_{pq}]) & =\frac1{n+1}\sum_{p,q\in \mathcal{I}}x_{pq}.
\end{align*}
The first and third maps are compressions of the gauge representation and
of the diagonal isometry, respectively. Let us prove complete positivity of the
second map explicitly. We write 
$$H:=L^2(G_A,\mu_{G_A})$$
and let \(\mathcal{I}_j=\{(p,\gamma):p\in \mathcal{I},
\gamma\in V_A^p(j)\}\). We define 
\[W_j:H^{\mathcal{I}_j}\to H^\mathcal{I}, \qquad (W_j\xi)_p=\sum_{\gamma\in V_A^p(j)}S_\gamma P_j
\xi_{(p,\gamma)}.\] 
Applying \(\phi_j\) entrywise to
\(W_j^*XW_j\), we obtain a scalar matrix \(\omega_j(X)\). Then
\[
 \mathcal E_\mathcal{I}(X)=\sum_jW_j(\omega_j(X)\otimes P_j)W_j^*.
\]
Thus \(\mathcal E_\mathcal{I}\) is completely positive and the
Cuntz--Krieger relations give \(\mathcal E_\mathcal{I}(1)=1\). Hence all three
maps, and therefore \(\Psi_n\), are unital and completely positive.

For \(X=[x_{pq}]_{p,q\in \mathcal{I}}\in M_\mathcal{I}(O_A)\), we define the sesquilinear form 
$\tau_\theta(X)$ on \(C_c^\infty(G_A)^\mathcal{I}\) by
\[\tau_\theta(X)(\xi,\zeta)=\sum_{p,q}\tau_\theta(x_{pq})(\xi_q,\zeta_p), \qquad \xi=(\xi_p)_{p\in \mathcal{I}}, \zeta=(\zeta_p)_{p\in \mathcal{I}}\in C_c^\infty(G_A)^\mathcal{I}. \]
By Lemma~\ref{qgh:compression} below,
\(\|\tau_\theta(\mathcal E_\mathcal I(X))\|\leq\|\tau_\theta(X)\|\)
whenever each \(x_{pq}\) has gauge degree \(p-q\), as the entries of
\(\Gamma_\mathcal I(a)\) do.

The gauge compression \(\Gamma_\mathcal{I}\) is contractive for \(\tau_\theta\)
by the unitary implementing the gauge action and \(\mathcal C_\mathcal{I}\) is
contractive by its isometric diagonal compression. Thus
\(\mathsf L_{s,t}(\Psi_n(a))\leq\mathsf L_{s,t}^{\max}(a)\).
Equation \eqref{fejereada} shows norm convergence $\Psi_n(a)\to a$ for all polynomials $a$. Since
\(\Psi_n\) is unital and completely positive, $\Psi_n$ is contractive. 
Density of polynomials in $O_A$ gives convergence $\Psi_n(a)\to a$ for all \(a\in O_A\). Applying
\(\Psi_n\) to a self-adjoint element of the \(\mathsf L_{s,t}^{\max}\)
unit ball proves the reverse inequality \(\mathsf L_{s,t}^{\max}\geq\overline{\mathsf L}_{s,t}\).
\end{proof}

\begin{remark}\label{rem:psi-phi}
The maps \(\Psi_n\) average coefficients over cylinders as the maps
\(\Phi_{m,h}\) of \eqref{eq:finite-rank-map} do, but the length of the
cylinders depends on the word lengths. Let \(a\in C_c^\infty(G_A)\) and put
\(\mathbb E_ha_{0,0}=M_{\mathbb E_hf_{\varnothing,\varnothing}}\). The
map \(\Phi_{m,h}\) averages the coefficients of all the layers
\(a_{p,r}\) with \(p,r\leq m\) over cylinders of the same length \(h\):
\[
 \Phi_{m,h}(a)=\sum_{p,r=0}^{m}\mathbb E_ha_{p,r}.
\]
By the definition of \(\phi_{p,q}\), we have instead
\[
 \phi_{p,q}(a)=\sum_{k=0}^{\min\{p,q\}}\mathbb E_{k+1}a_{p-k,q-k},
\]
so \(\phi_{p,q}\) averages the coefficients of each layer
\(a_{p',r'}\) with \(p-p'=q-r'\geq0\) over cylinders of length
\(p-p'+1\) and removes the other layers. Summing over \(p,q\in\{n,\ldots,2n\}\) and dividing by \(n+1\)
gives \eqref{eq:rthe5ye5635ej65j}.
\end{remark}

\begin{lemma}\label{qgh:pointwise}
Let \(V\subseteq\Sigma_A\) be a cylinder, \(F\) a finite set, and
\(A:V\to M_F(\mathbb C)\) a continuous function. Let \(B\) and \(U\) be
diagonal \(F\times F\) matrices with real and positive diagonal
entries, respectively. For \(\theta\in[0,1]\), let \(\sigma\) be the
sesquilinear form given by \eqref{eq:qgh-tau} with \(M_A\),
\(\Delta_{V,s}\otimes1+1\otimes B\), and \(1\otimes U\) in place of
\(a\), \(\Delta_{\natural,s}\), and \(\mathfrak U\), on the locally
constant functions in \(L^2_0(V,\mu)\otimes\mathbb C^F\), where
\(L^2_0(V,\mu)\) consists of the functions on \(V\) with integral zero.
Then
\[
 \bigl\|U^\theta[B,A(y)]U^{1-\theta}\bigr\|\leq\|\sigma\|
 \qquad(y\in V).
\]
\end{lemma}

\begin{proof}
Let \(y\in V\). Since \(\Sigma_A\) has no isolated points, \(y\) has
arbitrarily long prefixes \(\eta\) with \(K(\eta)\subseteq V\) that can
be followed by two distinct letters \(i\) and \(i'\). For each such
\(\eta\), let \(e\in L^2_0(V,\mu)\) be a unit vector in the span of
\(\mathbf 1_{K(\eta i)}\) and \(\mathbf 1_{K(\eta i')}\). As we saw
after \eqref{deltanatural}, \(e\) is an eigenvector of
\(\Delta_{V,s}\). Put \(A_e=\int_V|e|^2A\,d\mu\). The terms containing
the eigenvalue cancel in \(\sigma(e\otimes u,e\otimes v)\), and we
obtain
\[
 \sigma(e\otimes u,e\otimes v)
 =\bigl\langle U^\theta[B,A_e]U^{1-\theta}u,v\bigr\rangle
 \qquad(u,v\in\mathbb C^F).
\]
Hence \(\|U^\theta[B,A_e]U^{1-\theta}\|\leq\|\sigma\|\). Since
\(|e|^2\mu\) is a probability measure on \(K(\eta)\) and \(A\) is
continuous, \(A_e\) tends to \(A(y)\) as \(\eta\) grows, and the bound
passes to the limit.
\end{proof}

\begin{lemma}\label{qgh:compression}
Let \(\mathcal I\), \(\mathcal I_j\), \(\mathcal E_\mathcal I\), and
\(\tau_\theta\) be as in the proof of Theorem~\ref{qgh:closure}. If
\(X=[x_{pq}]_{p,q\in \mathcal{I}}\in M_\mathcal{I}(O_A)\) is such that
each \(x_{pq}\) has gauge degree \(p-q\) then
\begin{equation}
\label{eicont}
 \|\tau_\theta(\mathcal E_\mathcal{I}(X))\|
 \leq\|\tau_\theta(X)\|.
\end{equation}
\end{lemma}

\begin{proof}
For \(p\in\mathcal I\), we call \(|\alpha|-|\beta|-p\) the offset of a
part \(X_{\alpha,\beta}\) in the \(p\)th copy of \(H\) in
\(H^\mathcal I\). Since \(c\) is a cocycle, an element of gauge degree
\(p-q\), such as \(x_{pq}\) or \(\phi_{p,q}(x_{pq})\), maps functions on
the parts of offset \(k\) in the \(q\)th copy to functions on the parts
of offset \(k\) in the \(p\)th copy. The operators
\(\Delta_{\natural,s}\) and \(\mathfrak U\) preserve every part. So
both forms in \eqref{eicont} vanish between different offsets, and we
fix an offset \(k\).

The entries of \(\mathcal E_\mathcal I(X)\) are linear combinations of
products \(S_\gamma P_jS_\eta^*\) with \(\gamma\in V_A^p(j)\) and
\(\eta\in V_A^q(j)\). Let \(X_{\alpha,\beta}\) be a part in the \(q\)th
copy with \(|\alpha|>q\). Either \(S_\gamma P_jS_\eta^*\) vanishes on
\(L^2(X_{\alpha,\beta})\), or \(\alpha=\eta\alpha'\) with \(\alpha'\)
beginning with \(j\). In the second case, \(S_\gamma P_jS_\eta^*\) carries functions on
\(X_{\alpha,\beta}\) to functions on \(X_{\gamma\alpha',\beta}\), moving
the arrows by
\[
 (\eta\alpha'z,\,|\alpha|-|\beta|,\,\beta z)\longmapsto
 (\gamma\alpha'z,\,|\gamma\alpha'|-|\beta|,\,\beta z).
\]
The two parts have the same source set and the product acts as the
identity on it, so that it commutes with \(\Delta_{\natural,s}\) there, while
\(\mathfrak U\) is a scalar on each part. The same holds for the
adjoints, with \(p\) and \(q\) exchanged. So
\(\tau_\theta(\mathcal E_\mathcal I(X))(\xi,\zeta)\) depends only on the
restrictions of \(\xi\) and \(\zeta\) to the parts \(X_{\alpha,\beta}\)
with \(|\alpha|\leq p\) in the \(p\)th copy, which we call retained.

A retained part of offset \(k\) in the \(p\)th copy has \(|\alpha|\leq
p\) and \(|\alpha|-|\beta|=p+k\), so that \(|\beta|\leq-k\). There are
none for \(k>0\), and \(\tau_\theta(\mathcal E_\mathcal I(X))\)
vanishes at positive offsets. For \(k\leq0\), the source sets of the
retained parts of offset \(k\) are unions of cylinders of length
\(1-k\), by \eqref{eq:source-set}. Let \(k\leq0\) and fix such a
cylinder \(V=K(\omega j)\) with \(|\omega|=-k\). The arrows of the
retained parts of offset \(k\) with source in \(V\) are
\[
 (\gamma z,\,p+k,\,\omega z),\qquad
 p\in\mathcal I,\ \gamma\in V_A^p(j),\ z\in K(j),
\]
each in the part obtained by cancelling the longest common suffix of
\(\gamma\) and \(\omega\). We identify the functions on these arrows
with \(L^2(V,\mu)\otimes\mathbb C^{\mathcal I_j}\). Since
\[
 (\gamma z,p+k,\omega z)(\eta z,q+k,\omega z)^{-1}
 =(\gamma z,p-q,\eta z),
\]
we find from the convolution formula in the proof of
Lemma~\ref{lem:compression}, first for polynomial entries and then by
continuity, that the compression of \(X\) to this space is
multiplication by the continuous function
\(A_V:V\to M_{\mathcal I_j}(\mathbb C)\) given by
\[
 A_V(\omega z)_{(p,\gamma),(q,\eta)}
 =E_{\Sigma_A}(S_\gamma^*x_{pq}S_\eta)(z)\qquad(z\in K(j)).
\]
The state \(\phi_j\) averages over \(K(j)\), and \(z\mapsto\omega z\)
carries the restriction of \(\mu\) to \(K(j)\) to a multiple of its
restriction to
\(V\), by \eqref{eq:prefix-measure}. So the compression of
\(\mathcal E_\mathcal I(X)\) is multiplication by the constant matrix
\[
 \overline A_V=\frac1{\mu(V)}\int_VA_V\,d\mu.
\]

Let \(Y\supseteq V\) be the source set of a retained part. By the
paragraph after \eqref{deltanatural}, \(\Delta_{Y,s}\) preserves the
functions constant on each cylinder of length \(1-k\). For \(x\in V\)
and \(y\in Y\setminus V\), the distance \(d(x,y)\) depends only on
\(y\). So \(\Delta_{Y,s}\) also preserves \(L^2_0(V,\mu)\), on which it
acts as \(\Delta_{V,s}+b\), where the potential \(b\) of
Lemma~\ref{lem:nested} for \(V\subseteq Y\) is constant. Let \(B_V\)
and \(U_V\) be the diagonal matrices, indexed by \(\mathcal I_j\), of
these constants and of the values \(\lambda^{2s(p+k)}\) of
\(\mathfrak U\). On \(L^2_0(V,\mu)\otimes\mathbb C^{\mathcal I_j}\),
the operators \(\Delta_{\natural,s}\) and \(\mathfrak U\) and the
compression of \(\mathcal E_\mathcal I(X)\) act as
\[
 \Delta_{V,s}\otimes1+1\otimes B_V,\qquad 1\otimes U_V,\qquad
 1\otimes\overline A_V,
\]
respectively. On the functions constant on each cylinder of length
\(1-k\), the forms \(\tau_\theta(X)\) and
\(\tau_\theta(\mathcal E_\mathcal I(X))\) agree, since
\(\langle Xf,g\rangle=\langle\mathcal E_\mathcal I(X)f,g\rangle\) for
any two such functions \(f\) and \(g\), by the definition of
\(\overline A_V\). So, at offset \(k\), the form
\(\tau_\theta(\mathcal E_\mathcal I(X))\) is the orthogonal sum of its
restriction to these functions, where it agrees with
\(\tau_\theta(X)\), and of the forms of the operators
\[
 1\otimes U_V^\theta[B_V,\overline A_V]U_V^{1-\theta}
\]
on the spaces \(L^2_0(V,\mu)\otimes\mathbb C^{\mathcal I_j}\).

On \(L^2_0(V,\mu)\otimes\mathbb C^{\mathcal I_j}\), the form
\(\tau_\theta(X)\) is the form \(\sigma\) of
Lemma~\ref{qgh:pointwise} for \(A_V\), \(B_V\), and \(U_V\). By that
lemma,
\(\|U_V^\theta[B_V,A_V(y)]U_V^{1-\theta}\|\leq\|\tau_\theta(X)\|\) for
every \(y\in V\). Averaging over \(y\in V\) and using the convexity of
the norm, we obtain the same bound for \(\overline A_V\), as required.
\end{proof}

For \(s>0\) and \(t\in[0,1]\), define the centred closed unit ball
\begin{equation}
\label{bsdef}
 \mathcal B_{s,t}=\{a\in O_A^{\mathrm{sa}}:\phi(a)=0,
                      \overline{\mathsf L}_{s,t}(a)\leq1\}.
\end{equation}
We write \(\operatorname{dist}_H\) for norm Hausdorff distance.

\begin{proposition}\label{qgh:laurent}
For every \(a\in C_c^\infty(G_A)\), there are bounded
operators \(B_j\) and real numbers \(e_j\) and \(e_j'\), independent of \(s\) and \(\theta\),
such that \(T_\theta(a)=\sum_j\lambda^{2s(e_j+\theta e_j')}B_j\) for all
\(s>0\) and \(\theta\in[0,1]\). Consequently,
\((s,t)\mapsto\mathsf L_{s,t}(a)\) is locally Lipschitz on
\((0,\infty)\times[0,1]\).
\end{proposition}

\begin{proof}
For a generator $S_i$, the block computation used for
Proposition~\ref{prop:domain} gives
\[
 T_\theta(S_i)=\lambda^{2s\theta}B_i^+
                +\lambda^{-2s(1-\theta)}B_i^-,
\]
with \(B_i^\pm\) independent of \(s\). The adjoint identity and the
twisted product rule \eqref{eq:product} show inductively that \(T_\theta(a)\) takes 
the form \(\sum_j\lambda^{2se_j}B_j\) for every polynomial $a$, at each
\(\theta\). Applying this with \(\theta=1/2\) to the gauge components
\(a_d\) of \(a\) and using \eqref{eq:degree-weights}, we obtain the form in the
proposition, with \(e_j'\) the gauge degree. The norm of a finite sum
of such terms is locally Lipschitz in \((s,\theta)\).
\end{proof}

\begin{theorem}\label{qgh:continuity}
For every \(s>0\) and \(t\in[0,1]\), \(\mathcal B_{s,t}\) from
\eqref{bsdef} is norm compact in $O_A$. Moreover, for every \(s_0>0\)
and \(t_0\in[0,1]\),
\[
 \operatorname{dist}_H(\mathcal B_{s,t},\mathcal B_{s_0,t_0})\longrightarrow0
 \qquad((s,t)\longrightarrow(s_0,t_0)).
\]
\end{theorem}

\begin{proof}
First, \(\mathsf L_{s,t}^{\max}(a)\) is jointly lower semicontinuous in
\((s,t,a)\): for fixed locally constant test vectors the form
\eqref{eq:qgh-tau} is jointly continuous and taking suprema preserves
lower semicontinuity. Next, on any compact interval
\(I \subseteq(0,\infty)\), the constants in
Corollary~\ref{prop:approximation} can be chosen uniformly. Since
\(\mathsf L_s\leq\mathsf L_{s,t}\), every centred unit ball element is
uniformly approximated by the finite-rank maps \(\Phi_{m,h}\), with
error bounded by
\(C(\lambda^{-s_1m}+\lambda^{-2s_1h})\), for $s_1:=\min I$. The union of these balls is
therefore totally bounded and each \(\mathcal B_{s,t}\) is closed and
compact.

If \((s_k,t_k)\to(s_0,t_0)\) and \(a_k\in\mathcal B_{s_k,t_k}\), total
boundedness provides a convergent subsequence. Joint lower
semicontinuity and Theorem~\ref{qgh:closure} put its limit in
\(\mathcal B_{s_0,t_0}\), proving one Hausdorff inclusion. For the other, take a finite net in
\(\mathcal B_{s_0,t_0}\) consisting of centred self-adjoint polynomials
\(a\) with \(\mathsf L_{s_0,t_0}(a)\leq1\), which are dense in
\(\mathcal B_{s_0,t_0}\) by the definition of
\(\overline{\mathsf L}_{s_0,t_0}\), and rescale each such polynomial
\(a\) by \(\max\{1,\mathsf L_{s,t}(a)\}\). By
Proposition~\ref{qgh:laurent}, these rescaled polynomials in
\(\mathcal B_{s,t}\) converge to the net points as
\((s,t)\to(s_0,t_0)\). This proves the other inclusion.
\end{proof}

\begin{corollary}
\label{qgh:metrics}
Let \(d_{s,t}\) be the metric on \(S(O_A)\) defined by
\(\mathsf L_{s,t}\). Then
\[
 \sup_{\omega,\omega'\in S(O_A)}
 |d_{s,t}(\omega,\omega')-d_{s_0,t_0}(\omega,\omega')|
 \leq2\operatorname{dist}_H(\mathcal B_{s,t},\mathcal B_{s_0,t_0}).
\]
Moreover, the Rieffel quantum Gromov--Hausdorff distance between the
quantum metric spaces defined by \(\mathsf L_{s,t}\) and
\(\mathsf L_{s_0,t_0}\) is at most
\(\operatorname{dist}_H(\mathcal B_{s,t},\mathcal B_{s_0,t_0})\) and
hence both distances tend to zero as \((s,t)\to(s_0,t_0)\).
\end{corollary}

\begin{proof}
Because \(\omega-\omega'\) vanishes on scalars,
\(d_{s,t}(\omega,\omega')=\sup_{a\in\mathcal B_{s,t}}
|\omega(a)-\omega'(a)|\), which gives the first estimate. For the
second estimate, if \(\varepsilon>\operatorname{dist}_H(\mathcal B_{s,t},\mathcal B_{s_0,t_0})\), we
use the bridge (see \cite[Definition 5.1]{RieffelGH}) defined by \(N(a,b)=\varepsilon^{-1}\|a-b\|\) on pairs of
self-adjoint polynomials $a,b$. The Hausdorff bound gives the bridge estimates
in both directions; Rieffel's bridge theorem \cite[Theorem 5.2]{RieffelGH} then bounds the quantum
Gromov--Hausdorff distance \cite[Definition~4.2]{RieffelGH} by
\(\varepsilon\). Let \(\varepsilon\) decrease to the Hausdorff
distance.
\end{proof}

The metrics for distinct parameters are not Lipschitz equivalent. If
\(\omega_x(a)=E_{\Sigma_A}(a)(x)\) then for each fixed \(s>0\) the
distance \(d_{s,t}(\omega_x,\omega_y)\) lies between two positive
multiples of \(d(x,y)^{2s}\), with factors independent of \(x\) and
\(y\). The upper bound follows from the coefficient estimate
\eqref{eq:coefficient-holder}; the lower bound follows from the test with the
diagonal polynomials \(g_M\) below. Since \(\Sigma_A\) has no
isolated points, these estimates show that \(d_{s,t}\) and
\(d_{s',t}\) are not Lipschitz equivalent when \(s\ne s'\).

The scale also has a definite small-\(s\) behaviour. There are constants
\(c,C>0\), independent of \(s\in(0,1]\) and \(t\in[0,1]\), such that
\[
 \frac{c}{s}\leq\operatorname{diam}(S(O_A),d_{s,t})\leq\frac{C}{s}.
\]
Indeed, we obtain the radius estimate
\[
 \|a-\phi(a)1\|\leq C_1(1-\lambda^{-2s})^{-1}
                             \overline{\mathsf L}_{s,t}(a)
\]
from Lemmas~\ref{lem:essential-norm}--\ref{lem:compression} by treating
all word lengths at once. It is enough to prove it for
\(a\in C_c^\infty(G_A)^{\mathrm{sa}}\), with \(\mathsf L_s(a)\leq\mathsf L_{s,t}(a)\) on the right. The
terms of \eqref{eq:expansion} with \(\beta=\varnothing\neq\alpha\) are
then the adjoints of those with \(\alpha=\varnothing\neq\beta\). We
group the terms with \(\beta\neq\varnothing\) by the classes defined
before Lemma~\ref{lem:compression}, whose number depends only on \(N\).
Fix a class, let \(R\) and \(R'\) be the words \(\alpha\) and
\(\beta'\) of its pairs that occur in \(a\), and let \(F\) be as in
\eqref{eq:block}. The sum of the terms of the class is
\(\lambda^{sk}VMV'^*\), where \(M\) is multiplication by
\(z\mapsto F(\theta z)\) and
\[
 V(\xi_\alpha)_{\alpha\in R}=\sum_{\alpha\in R}\lambda^{-s|\alpha|}S_\alpha\xi_\alpha,
 \qquad
 V'(\xi_{\beta'})_{\beta'\in R'}
 =\sum_{\beta'\in R'}\lambda^{-s|\beta'|}S_{\beta'\theta}\xi_{\beta'}.
\]
Products \(S_\alpha\) with words of one length have orthogonal ranges,
so that \(\|V\|,\|V'\|\leq(1-\lambda^{-2s})^{-1/2}\) by the
Cauchy--Schwarz inequality. By Lemmas~\ref{lem:compression},
\ref{lem:essential-norm}, and \ref{lem:suffix}, the values of \(F\) have
norm at most \(b_0^{-1}\mathsf L_s(a)\), where \(b_0\) depends only on
\(A\). Since \(\lambda^{sk}\leq\lambda^{N+2}\) for \(s\leq1\), we obtain
the bound \(C(1-\lambda^{-2s})^{-1}\mathsf L_s(a)\) for each class. For
\(f_{\varnothing,\varnothing}-\phi(a)\), we obtain the same bound from
the proof of Lemma~\ref{lem:local-variation} with \(U=\Sigma_A\), since
the constant in \eqref{eq:sibling-averages} depends only on \(A\).
Summing these bounds gives \(C_1\), independent of \(s\in(0,1]\) and
\(t\in[0,1]\). Conversely, the diagonal polynomials
\(g_M=\sum_{k=1}^M\lambda^{-2sk}\mathbf1_{K(x|_k)}\) have
\(\mathsf L_{s,t}(M_{g_M})\leq C_2\), uniformly in \(M\), \(s\), and
\(t\). Indeed, \(\mathsf L_{s,t}(M_{g_M})=\mathsf L_s(M_{g_M})\) by
\eqref{eq:degree-weights} in degree zero and the
commutator matrix between nested cylinder differences has entries
bounded by \(C(m'-m)\rho(A)^{-(m'-m)/2}\), whose row sums are uniformly
bounded. Testing states supported at points with different first letters
and letting \(M\to\infty\) gives the matching lower bound.
More precisely, the same test gives, for all distinct \(x,y\),
\[
 d_{s,t}(\omega_x,\omega_y)\geq
 \frac{\lambda^{-2s}d(x,y)^{2s}}{C_2(1-\lambda^{-2s})}.
\]

\begin{theorem}\label{qgh:small-s}
Let \(s_k\to0\), \(c_k>0\), and \(t_k\in[0,1]\). The quantum
metric spaces \((S(O_A),\allowbreak c_k^{-1}d_{s_k,t_k})\) defined by
\(c_k\mathsf L_{s_k,t_k}\) converge to the one-point space if and only
if \(s_kc_k\to\infty\). If \((s_kc_k)_k\) is bounded, no subsequence of
them converges to a compact quantum metric space.
\end{theorem}

\begin{proof}
The quantum Gromov--Hausdorff distance to a point is half the diameter,
so, by the two-sided diameter estimate and
\cite[Proposition~5.5]{RieffelGH}, the spaces converge to the
one-point space if and only if \(s_kc_k\to\infty\). Now suppose that
\((s_kc_k)_k\) is bounded and choose one point in
each cylinder of length \(\lfloor1/s_k\rfloor\). Their number tends to
infinity, while the diagonal lower bound above makes the associated
states mutually \(\varepsilon\)-separated in the metric
\(c_k^{-1}d_{s_k,t_k}\), for a fixed \(\varepsilon>0\). By
\cite[Proposition~3.1 and Definition~4.2]{RieffelGH}, the
Gromov--Hausdorff distance between the state spaces is at most the
quantum Gromov--Hausdorff distance. A compact metric space has only
finitely many mutually \(\varepsilon/2\)-separated points, so no
subsequence can converge to a compact quantum metric space.
\end{proof}

\section{Quantum isometries}\label{sec:isometries}

In \cite{FreslonGerontogiannisSkalski}, Freslon, Gerontogiannis, and Skalski defined and computed the quantum isometry group \(\mathbb G_A^\infty\) of the logarithmic spectral
triple of \cite{GGMHeat}. In this section, we shall see that the quantum group given by
their relations acts by contractions for the seminorms
\(\mathsf L_{s,t}\), for every irreducible non-permutation matrix
\(A\). Write \(\mathbb G\) for the compact quantum group whose
coordinate algebra is generated by partial isometries \(w_{ij}\), with
range and source projections \(p_{ij}=w_{ij}w_{ij}^*\),
\(q_{ij}=w_{ij}^*w_{ij}\), subject to:
\begin{enumerate}[(I)]
\item \(p=(p_{ij})\) and \(q=(q_{ij})\) are magic unitaries;
\item \(Ap=qA\);
\item \(w_{\gamma,\gamma'}=w_{\gamma_1\gamma'_1}\cdots
 w_{\gamma_n\gamma'_n}\) is a partial isometry for admissible words
 \(\gamma,\gamma'\) of every length \(n\).
\end{enumerate}
The compact quantum group action is determined by
\begin{equation}\label{eq:qi-action}
 \mathfrak a(S_i)=\sum_jw_{ij}\otimes S_j.
\end{equation}
Freslon, Gerontogiannis, and Skalski assume that \(A\) is primitive,
but their proofs, and that of \cite[Theorem~6.3]{GGMHeat}, extend
unchanged to irreducible non-permutation matrices (see also the
paragraph before Proposition~\ref{prop:log-comparison}). So
\(\mathbb G=\mathbb G_A^\infty\) by Lemma~\ref{qi:perron} below.
Since \(\mathfrak a\) is a homomorphism,
\(\mathfrak a(S_\gamma)=\sum_{\gamma'}w_{\gamma,\gamma'}\otimes S_{\gamma'}\)
for every admissible word \(\gamma\), where the sum runs over the admissible
words \(\gamma'\) with \(|\gamma'|=|\gamma|\). We write
\(p_{\gamma,\gamma'}=w_{\gamma,\gamma'}w_{\gamma,\gamma'}^*\) for the range
projection of \(w_{\gamma,\gamma'}\).

\begin{lemma}\label{qi:perron}
The Perron--Frobenius relations \(pu=u1=qu\) and \(pv=v1=qv\) follow
from (I)--(II).
Moreover, if \(C=A\operatorname{diag}(u)A^T\) then
\[
 (C_{ab}-C_{cd})q_{ac}q_{bd}=0.
\]
\end{lemma}

\begin{proof}
Let \(F\subseteq\mathbb C^N\) consist of vectors $(f_i)_{i=1}^N$ 
such that $f_i=f_j$ whenever \(w_{ij}\ne0\). Since \(p_{ij}\) and \(q_{ij}\) are the range
and source projections of \(w_{ij}\), each of them vanishes if and only if
\(w_{ij}\) does. The entries in each row of a magic unitary are orthogonal
projections with sum \(1\). Hence, for \(f\in\mathbb C^N\), we have \(pf=f1\) if
and only if \(f\in F\); the same holds for \(q\). The relation \(Ap=qA\)
shows that \(F\) is invariant under \(A\). Transposing it and using
\(p^T=p^*=p^{-1}\) and \(q^T=q^{-1}\), we obtain \(A^Tq=pA^T\), so \(F\) is also
invariant under \(A^T\). It contains the constant vector, so the Ces\`aro
Perron--Frobenius limits put \(u,v\in F\) and hence \(pu=u1=qu\) and
\(pv=v1=qv\). Since \(F\) is
closed under coordinatewise products and invariant under \(A\), it also contains
\((u_iv_i)_i\) and \((A(u_iv_i))_i\). The relation \(pu=u1\) is equivalent to
\(p\operatorname{diag}(u)=\operatorname{diag}(u)p\): multiplying the \(i\)th entry
of \(pu=u1\) on the left by \(p_{ij}\) gives \(p_{ij}u_j=u_ip_{ij}\) and summing
these over \(j\) gives it back. Using this and \(A^Tq=pA^T\), we obtain
\[
 qC=Ap\operatorname{diag}(u)A^T=A\operatorname{diag}(u)pA^T
   =A\operatorname{diag}(u)A^Tq=Cq.
\]
Comparing matrix entries in \(qCq^*=C\) gives the displayed identity.
\end{proof}

\begin{remark}
In \cite{FreslonGerontogiannisSkalski}, condition (I) in the definition of $\mathbb G$ 
is that \(p=(p_{ij})\) and \(q=(q_{ij})\) are magic unitaries satisfying the Perron--Frobenius relation \(pu=u1=qu\). 
Lemma \ref{qi:perron} shows that under (II), it suffices to require that \(p=(p_{ij})\) and \(q=(q_{ij})\) are magic unitaries. 
This clarifies the problem posed in \cite[Remark 3.7]{FreslonGerontogiannisSkalski}.
\end{remark}

For a reduced pair \((\alpha,\beta)\) and an admissible word \(\eta\)
with \(\alpha\eta,\beta\eta\) admissible, put
\(e_{\alpha,\beta;\eta}=S_{\alpha\eta}S_{\beta\eta}^*\) and call
\(|\eta|\) its level. For \(g\in X_{\alpha,\beta}\) with source \(y\),
let \(\mu_0(g)=\mu(\mathsf s(X_{\alpha,\beta}))\) and, for \(k\geq1\),
let \(\mu_k(g)=\mu(K(y_1\cdots y_{|\beta|+k}))\). Let \(\Pi_k\) be
the projection onto the span of level-\(k\) functions and let \(M_{\mu_k}\)
be multiplication by \(\mu_k\). On the part \(X_{\alpha,\beta}\), with
\(\Lambda=\rho(A)\lambda^{2s}\), the Laplacian is
\begin{equation}\label{eq:qi-level-laplacian}
 \Delta_{\natural,s}
 =\Lambda^{|\beta|}M_{\mu_0}(1-\Pi_0)
  +\sum_{k\geq1}\Lambda^{|\beta|+k-1}(\Lambda-1)
                         M_{\mu_k}(1-\Pi_k).
\end{equation}
Only finitely many summands act nontrivially on any locally constant
function.

\begin{proposition}\label{qi:implementation}
The state \(\phi(a)=\int E_{\Sigma_A}(a)\,d\mu\) is invariant under the coaction
\(\mathfrak a\) defined in \eqref{eq:qi-action}. There is a unitary \(U\) on the GNS module
\(C(\mathbb G)\otimes L^2(G_A,\mu_{G_A})\) such that
\(\mathfrak a(a)=U(1\otimes a)U^*\). Both \(U\) and \(U^*\)
preserve the subspace \(C(\mathbb G)\odot C_c^\infty(G_A)\) and commute
there with
\(1\otimes\Delta_{\natural,s}\) and \(1\otimes\mathfrak U^\theta\).
\end{proposition}

\begin{proof}
Splitting words in \eqref{eq:qi-action} at the level \(|\eta|\) gives
\[
 \mathfrak a(e_{\alpha,\beta;\eta})
 =\sum_{\alpha',\beta',\eta'}
  w_{\alpha,\alpha'}p_{\eta,\eta'}w_{\beta,\beta'}^*
       \otimes e_{\alpha',\beta';\eta'}.
\]
Note that only reduced pairs \((\alpha',\beta')\) occur. If \(\alpha\) and
\(\beta\) end in letters \(b\neq b'\) and \(\alpha'\) and \(\beta'\) both end in
\(c\) then \(q_{bc}\) commutes with \(p_{\eta,\eta'}\) by (III), so the
coefficient equals \(w_{\alpha,\alpha'}p_{\eta,\eta'}q_{bc}q_{b'c}w_{\beta,\beta'}^*\).
This vanishes because \(q_{bc}\) and \(q_{b'c}\) are different entries in
column \(c\) of the magic unitary \(q\) and so are orthogonal.
In general, the same commutation gives the coefficient
\(w_{\alpha,\alpha'}p_{\eta,\eta'}q_{bc}q_{b'c'}w_{\beta,\beta'}^*\)
when \(\alpha'\) and \(\beta'\) end in \(c\) and \(c'\). By
\eqref{eq:measure}, the source set of \(X_{\alpha,\beta}\) has measure
\(\chi_{\beta_1}\rho(A)^{-|\beta|}C_{bb'}\), with \(C\) as in
Lemma~\ref{qi:perron}. So, by
Lemma~\ref{qi:perron}, every nonzero term has the same source-set mass
and the same values of \(\mu_k\) for \(k\leq|\eta|\); the case of an
empty word is similar. The magic-unitary relations also show that the action
intertwines each level projection \(\Pi_k\). Formula
\eqref{eq:qi-level-laplacian} therefore gives
\((1\otimes\Delta_{\natural,s})\mathfrak a(f)
=\mathfrak a(\Delta_{\natural,s}f)\) on locally constant functions;
\eqref{eq:qi-action} gives the corresponding identity for
\(\mathfrak U^\theta\). Invariance of \(\phi\) follows first on the
cylinder projections and then by density on the diagonal. For
\((\alpha,\beta)\neq(\varnothing,\varnothing)\), the pairs
\((\alpha',\beta')\) in \(\mathfrak a(e_{\alpha,\beta;\eta})\) have the
lengths of \((\alpha,\beta)\), so that \(\phi\) vanishes on
\(e_{\alpha,\beta;\eta}\) and on every \(e_{\alpha',\beta';\eta'}\) that
occurs. The GNS construction gives
\(U\); the intertwining identities imply the stated commutation and
invariance of the locally constant core.
\end{proof}

In this proof we use the kernel \(d(x,y)^{-\delta-2s}\) of
\(\Delta_{\natural,s}\) only through the fact that it depends on
\(|x\wedge y|\) alone. The kernel \(d(x,y)^{-\delta}\) of the
logarithmic Laplacian of \cite{GGMHeat} has the same property; this
is why the quantum isometry group of the logarithmic spectral triple
also respects the fractional Laplacians.

\begin{theorem}\label{qi:slices}
For every state \(\omega\) on \(C(\mathbb G)\), the slice
\(E_\omega=(\omega\otimes\mathrm{id})\mathfrak a\) is unital completely
positive, preserves \(C_c^\infty(G_A)\), and
\[
 \overline{\mathsf L}_{s,t}(E_\omega(a))
       \leq\overline{\mathsf L}_{s,t}(a)
	\qquad \forall a=a^*\in O_A.
\]
In particular, \(\psi\mapsto\psi\circ E_\omega\) does not increase
the distance \(d_{s,t}\) on \(S(O_A)\).
\end{theorem}

\begin{proof}
For a polynomial \(a\), implementation of $\mathfrak a$ by the unitary $U$ 
from Proposition \ref{qi:implementation} gives
\[
 (1\otimes\mathfrak U^\theta)
 [1\otimes\Delta_{\natural,s},\mathfrak a(a)]
 (1\otimes\mathfrak U^{1-\theta})
 =U(1\otimes T_\theta(a))U^*.
\]
Applying \(\omega\) to the first tensor factor is contractive on operator
norms, so \(\|T_\theta(E_\omega(a))\|\leq\|T_\theta(a)\|\).
Taking \(\theta=t,1-t\), we obtain the polynomial inequality. The map
\(E_\omega\) is norm continuous and preserves adjoints; hence it carries
the norm closure of the polynomial unit ball into itself. By
homogeneity, we obtain the inequality for
\(\overline{\mathsf L}_{s,t}\). Since
\(E_\omega\) is unital and positive, \(\psi\circ E_\omega\) is a state
for every state \(\psi\) and, by the polynomial inequality,
\(d_{s,t}(\psi\circ E_\omega,\psi'\circ E_\omega)\leq
d_{s,t}(\psi,\psi')\).
\end{proof}

Let \(\operatorname{Aut}(A)\) be the permutations \(\sigma\) with
\(A_{\sigma(i)\sigma(j)}=A_{ij}\), that is, the automorphisms of the
graph of \(A\). For \(z\in\mathbb T^N\), define
\(\alpha_{z,\sigma}(S_i)=z_iS_{\sigma(i)}\). These automorphisms form
the group \(\mathbb T^N\rtimes\operatorname{Aut}(A)\), which is the
isometry group of the spectral triple of
\cite[Theorem~6.3]{GGMHeat}.

\begin{corollary}\label{qi:classical}
Every \(\alpha_{z,\sigma}\in \mathbb T^N\rtimes\operatorname{Aut}(A)\) preserves \(\mathsf L_{s,t}\) on
\(C_c^\infty(G_A)\) and \(\overline{\mathsf L}_{s,t}\) on
\(O_A^{\mathrm{sa}}\). Consequently,
\(\omega\mapsto\omega\circ\alpha_{z,\sigma}\) is an isometry of
\((S(O_A),d_{s,t})\).
\end{corollary}

\begin{proof}
The scalars \(z_i\delta_{\sigma(i),j}\) define a character of
\(C(\mathbb G)\) and the corresponding slice of \(\mathfrak a\) is
\(\alpha_{z,\sigma}\). Theorem~\ref{qi:slices} gives contraction for
this automorphism and its inverse, hence equality. The state-space
isometry follows from the definition of \(d_{s,t}\).
\end{proof}

\begin{remark}\label{qi:converse}
An automorphism of \(O_A\) can preserve every \(\mathsf L_{s,t}\) without
being a slice of \(\mathfrak a\). Let \(A\) be the adjacency matrix of the
graph with vertices \(1,\ldots,5\) and edges \(1\to1\), \(1\to2\to4\to1\),
and \(1\to3\to5\to1\), which is primitive. Since \(1\) is the only
successor of both \(4\) and \(5\), exchanging a first letter \(4\) with
\(5\) defines an involution \(h\) of \(\Sigma_A\). It preserves the metric
\(d\). It also preserves the measure \(\mu\) because the graph automorphism
\((2\,3)(4\,5)\) gives \(u_4=u_5\) and \(v_4=v_5\). The map \(H\) defined
by \(H(x,n,y)=(hx,n,hy)\) is an automorphism of \(G_A\) that preserves the
cocycle \(c\), satisfies \(\mathsf s\circ H=h\circ\mathsf s\), and maps each
\(\natural\)-part onto a \(\natural\)-part; for instance, it maps
\(X_{2,\varnothing}\) onto \(X_{24,5}\). Since the \(\natural\)-part
Laplacians depend only on the source sets with their metric and measure,
the unitary \(\xi\mapsto\xi\circ H\) on \(L^2(G_A,\mu_{G_A})\) commutes with
\(\Delta_{\natural,s}\) and \(\mathfrak U\). It implements the automorphism
\(\operatorname{Ad}W\) of \(O_A\), where
\[
 W=S_1S_1^*+S_2S_2^*+S_3S_3^*+S_4S_5^*+S_5S_4^*
\]
is a self-adjoint unitary. So \(\operatorname{Ad}W\) preserves
\(\mathsf L_{s,t}\) on \(C_c^\infty(G_A)\) and \(\overline{\mathsf L}_{s,t}\)
on \(O_A^{\mathrm{sa}}\) for all \(s>0\) and \(t\in[0,1]\). It induces the
isometry \(\omega\mapsto\omega\circ\operatorname{Ad}W\) of
\((S(O_A),d_{s,t})\). However, \(WS_2W^*=S_2S_4S_5^*\) is not in the linear
span of \(S_1,\ldots,S_5\), whereas every slice \(E_\omega\) maps each
\(S_i\) into this span by \eqref{eq:qi-action}.
\end{remark}

\appendix
\section{Three partitions and their logarithmic Laplacians}
\label{app:partitions}

A crucial feature in the construction of spectral triples on Cuntz--Krieger algebras 
is the partition of the Deaconu--Renault groupoid $G_A$ into appropriate clopen bisections. 
As discussed in the introduction, we introduced a new partition to construct a 
compact quantum metric space of $O_A$. We now give a detailed comparison with the partitions of
\cite{GGMHeat,GG26,GMSpectral}.

The reduced expression
\(g=(\alpha z,|\alpha|-|\beta|,\beta z)\) in
\eqref{eq:reduced} determines two finite words and an infinite tail
uniquely. We compare three partitions according to which of these
data are retained. The partition \(\flat\) records \(\alpha\)
and \(|\beta|\); the partition \(\natural\) records \(\alpha\)
and \(\beta\); and the partition \(\sharp\) also records the first
letter of \(z\). In more precise terms, the partitions are induced from the 
following equivalence relations: for two arrows \(g=(\alpha z,|\alpha|-|\beta|,\beta z)\) and
$h=(\alpha'w,|\alpha'|-|\beta'|,\beta'w)$ in reduced
form, we define
\[
 \begin{aligned}
 g\sim_\flat h
 &\quad\Longleftrightarrow\quad
  \alpha=\alpha'\ \text{and}\ |\beta|=|\beta'|,\\
 g\sim_\natural h
 &\quad\Longleftrightarrow\quad
  \alpha=\alpha'\ \text{and}\ \beta=\beta',\\
 g\sim_\sharp h
 &\quad\Longleftrightarrow\quad
  \alpha=\alpha'\ \text{and}\ \beta z_1=\beta'w_1.
 \end{aligned}
\]
That is, two arrows lie in the same part if and only if their
respective labels
\[
 (\alpha,|\beta|),\qquad (\alpha,\beta),\qquad (\alpha,\beta z_1)
\]
agree.

Write \(X^\natural_{\alpha,\beta}=X_{\alpha,\beta}\) for the parts
defined in \eqref{eq:parts}. For every reduced pair
\((\alpha,\beta)\) and every \(j\in J(\alpha,\beta)\), let
\begin{equation}\label{eq:sharp-parts}
 X^\sharp_{\alpha,\beta j}
 =\{(\alpha z,|\alpha|-|\beta|,\beta z):z\in K(j)\}.
\end{equation}
For \(\alpha\in V_A\) and \(m\geq0\), let \(X^\flat_{\alpha,m}\) be the
union of the parts \(X^\natural_{\alpha,\beta}\) with \(|\beta|=m\).
Hence we have
\begin{equation}\label{eq:partition-refinement}
 X^\natural_{\alpha,\beta}
 =\bigsqcup_{j\in J(\alpha,\beta)}X^\sharp_{\alpha,\beta j},
 \qquad
 X^\flat_{\alpha,m}
 =\bigsqcup_{\substack{|\beta|=m\\(\alpha,\beta)\text{ reduced}}}
    X^\natural_{\alpha,\beta}.
\end{equation}
We omit empty sets from each partition. A \(\sharp\)-part is the
intersection of a \(\natural\)-part with the preimage of a cylinder
under the source map and a \(\flat\)-part is a finite union of
\(\natural\)-parts. Hence every part is compact and open. The
source map restricts to a homeomorphism from each part onto its
image and these images are
\begin{align*}
 \mathsf s(X^\sharp_{\alpha,\beta j})&=K(\beta j),\\
 \mathsf s(X^\natural_{\alpha,\beta})
 &=\bigsqcup_{j\in J(\alpha,\beta)}K(\beta j),\\
 \mathsf s(X^\flat_{\alpha,m})
 &=\bigsqcup_{\substack{|\beta|=m\\(\alpha,\beta)\text{ reduced}}}
    \ \bigsqcup_{j\in J(\alpha,\beta)}K(\beta j).
\end{align*}
For a \(\flat\)-part, the source map is injective because the source
\(\beta z\) of an arrow \((\alpha z,|\alpha|-|\beta|,\beta z)\) in
\(X^\flat_{\alpha,m}\) determines \(\beta\) as its prefix of length
\(m\) and hence determines the arrow. Unlike the other two kinds
of parts, a \(\flat\)-part need not be a bisection, since the range
map need not be injective on it.

In the notation of \cite[Definition~2.6]{GGMHeat}, for an arrow
\(g=(x,n,y)\) with reduced expression \eqref{eq:reduced}, the least
shift depth is \(\kappa(g)=|\beta|\) and the discretisation map has
coordinates
\[
 \ell_r(g)=x_1\cdots x_{n+\kappa(g)}=\alpha,
 \qquad
 \ell_s(g)=y_1\cdots y_{\kappa(g)+1}=\beta z_1.
\]
Hence the nonempty fibres of the discretisation map are the
\(\sharp\)-parts. On the unit space, the three partitions are
\[
 G_A^{(0)}=X^\flat_{\varnothing,0}
 =X^\natural_{\varnothing,\varnothing}
 =\bigsqcup_{j=1}^N X^\sharp_{\varnothing,j},
 \qquad
 X^\sharp_{\varnothing,j}=\{(z,0,z):z\in K(j)\}.
\]

For \(\varepsilon\in\{\flat,\natural,\sharp\}\), we equip \(G_A\)
with the extended metric
\begin{equation}\label{eq:partition-metrics}
 d_\varepsilon(g,h)=
 \begin{cases}
 d(\mathsf s(g),\mathsf s(h)),&g,h\text{ lie in the same }\varepsilon\text{-part},\\
 \infty,&\text{otherwise},
 \end{cases}
\end{equation}
and with the measure \(\mu_{G_A}\). On each part, the source map
carries the restriction of \(\mu_{G_A}\) to the restriction of
\(\mu\) to the source set displayed above.

\begin{remark}\label{rem:empty-labels}
Let \(\nu=\eta pj\) be an admissible word of length at least two,
where \(\eta\in V_A\) and \(p\) and \(j\) are letters. By
\eqref{eq:parts} and \eqref{eq:sharp-parts}, we have
\[
 X^\sharp_{\alpha,\eta pj}\ne\varnothing
 \quad\Longleftrightarrow\quad
 \alpha=\varnothing\ \text{or}\
 \bigl(\alpha j\in V_A\ \text{and}\ \alpha_{|\alpha|}\ne p\bigr).
\]
The condition on the last letter of \(\alpha\) is absent from the
index set in \cite[Definition~2.6]{GGMHeat}. If \(\alpha\) ends in
\(p\) then \(\alpha\) and \(\eta p\) have the same last letter, so
that the label \((\alpha,\eta pj)\) does not come from a reduced
expression. Hence the index set in that definition includes empty
fibres. This affects the identification of \(K\)-homology classes
for second labels of length at least two in
\cite[Proposition~5.4]{GGMHeat}, which we correct in
Proposition~\ref{prop:longer-word-classes} below.
\end{remark}

For a clopen set \(Y\subseteq\Sigma_A\), let \(\Delta_Y\) be the
positive self-adjoint operator on \(L^2(Y,\mu)\) associated with the
logarithmic Dirichlet form of Gerontogiannis and Mesland
\cite[Definition~2.4]{GMLogarithmic} on \(Y\). On locally constant
functions, it acts by
\[
 (\Delta_Y f)(x)=\int_Y\frac{f(x)-f(y)}{d(x,y)^\delta}\,d\mu(y).
\]
For \(\varepsilon\in\{\flat,\natural,\sharp\}\), let
\(\Delta_\varepsilon\) and \(\Delta_{\varepsilon,s}\) be the direct
sums of the operators \(\Delta_Y\) and \(\Delta_{Y,s}\),
respectively, over the source sets \(Y\) of the
\(\varepsilon\)-parts, where \(\Delta_{Y,s}\) is defined before
\eqref{deltanatural}.

For an arrow in reduced form, set
\begin{equation}\label{eq:reduced-length}
 L(\alpha z,|\alpha|-|\beta|,\beta z)=|\alpha|+|\beta|
\end{equation}
and let \(M_L\) be multiplication by \(L\). The function \(L\) is
constant on the parts of all three partitions and, in the notation
of \cite[Equation~(4.4)]{GGMHeat}, we have
\(|\ell_r|+|\ell_s|=L+1\). On \(X^\natural_{\alpha,\beta}\), we have
\(L-c=2|\beta|\) so \(\lambda^{-s(M_L-M_c)}\) acts there as the
scalar \(\lambda^{-2s|\beta|}\). In particular,
\(\lambda^{-s(M_L-M_c)}\) commutes with \(\Delta_{\natural,s}\) and
we define their product below by the joint functional calculus.

\begin{proposition}\label{prop:logarithmic-dampening}
Let \(s>0\). There are constants \(c_s,C_s>0\) such that, for
every admissible word \(\beta\) and every nonempty union \(Y\) of
cylinders \(K(\beta j)\) with \(j\) a letter, we have
\begin{equation}\label{eq:regional-logarithmic-comparison}
 c_s\Delta_Y
 \leq\log\left(1+\lambda^{-2s|\beta|}\Delta_{Y,s}\right)
 \leq C_s\Delta_Y
\end{equation}
as positive operators. By \eqref{eq:source-set}, the source set of
every \(\natural\)-part is of this form. Hence
\begin{equation}\label{eq:logarithmic-dampening}
 c_s\Delta_\natural
 \leq\log\left(1+\lambda^{-s(M_L-M_c)}\Delta_{\natural,s}\right)
 \leq C_s\Delta_\natural.
\end{equation}
In both comparisons, the two operators have the same domain and
equivalent graph norms.
\end{proposition}

\begin{proof}
Let \(m=|\beta|\). In this proof, \(c\) and \(C\) denote positive
constants that depend only on \(A\), \(\lambda\), and \(s\); their
values may change from one occurrence to the next. The space
\(L^2(Y,\mu)\) is the orthogonal direct sum of the constants, the
space \(W_\beta\) of functions with integral zero that are constant on
each cylinder \(K(\beta j)\subseteq Y\), and, for every cylinder
\(K(\beta\nu)\subseteq Y\) with \(\nu\neq\varnothing\), the space
\(W_{\beta\nu}\) of functions supported in \(K(\beta\nu)\) with
integral zero that are constant on each cylinder
\(K(\beta\nu k)\). Both \(\Delta_Y\) and \(\Delta_{Y,s}\) vanish on
the constants and act as scalars on the other subspaces.

On \(W_\beta\), the operators \(\Delta_Y\) and
\(\lambda^{-2sm}\Delta_{Y,s}\) both act by \(\rho(A)^m\mu(Y)\). Let
\(\ell=|\nu|\geq1\). Splitting
the integral in \eqref{eq:regional} according to the length of the
common prefix of \(x\) and \(y\), we find
that \(\Delta_Y\) and \(\lambda^{-2sm}\Delta_{Y,s}\) act on
\(W_{\beta\nu}\) by
\[
 \begin{aligned}
 &\rho(A)^m\mu(Y)
  +(\rho(A)-1)\sum_{i=1}^{\ell}\rho(A)^{m+i-1}\mu(K(\beta\nu_1\cdots\nu_i)),\\
 &\rho(A)^m\mu(Y)
  +(\rho(A)\lambda^{2s}-1)
    \sum_{i=1}^{\ell}\lambda^{2s(i-1)}\rho(A)^{m+i-1}\mu(K(\beta\nu_1\cdots\nu_i)),
 \end{aligned}
\]
respectively.
For details, see \cite[proof of Theorem 3.1]{ActisAimar}.

Since \(K(\beta j)\subseteq Y\subseteq K(\beta)\) for some letter
\(j\), the numbers \(\rho(A)^m\mu(Y)\) lie between \(c\) and \(C\),
by \eqref{eq:cylinders}, and so do the numbers
\(\rho(A)^{m+i-1}\mu(K(\beta\nu_1\cdots\nu_i))\) in these formulas.
Hence, with \(\ell=0\) for \(W_\beta\), the
eigenvalue of \(\Delta_Y\) on \(W_\beta\) or \(W_{\beta\nu}\) lies
between \(c(\ell+1)\) and \(C(\ell+1)\) and that of
\(\lambda^{-2sm}\Delta_{Y,s}\) lies between \(c\lambda^{2s\ell}\) and
\(C\lambda^{2s\ell}\). So the eigenvalue of
\(\log(1+\lambda^{-2sm}\Delta_{Y,s})\) also lies between \(c(\ell+1)\)
and \(C(\ell+1)\). Since the two operators have common eigenspaces,
we obtain \eqref{eq:regional-logarithmic-comparison} and the
statement about domains and graph norms for \(Y\). As the constants
are uniform over the parts, we obtain these conclusions for the
direct sums as well, that is, \eqref{eq:logarithmic-dampening}, as required.
\end{proof}

\begin{remark}\label{rem:logarithmic-dampening}
The inequalities in Proposition~\ref{prop:logarithmic-dampening}
do not in general imply that a multiple of \(\Delta_Y\) differs from
\(\log(1+\lambda^{-2s|\beta|}\Delta_{Y,s})\) by a bounded operator.
On the unit space of the full \(N\)-shift, they do: the difference
\[
 \Delta_{\Sigma_A}
 -\frac{N-1}{2sN\log\lambda}\log(1+\Delta_{\Sigma_A,s})
\]
is bounded. Indeed, let \(A\) be the matrix all of whose entries
are \(1\), so that \(\mu\) is the uniform Bernoulli measure. By the
proof of
Proposition~\ref{prop:logarithmic-dampening} with
\(\beta=\varnothing\) and \(Y=\Sigma_A\), the two Laplacians act on \(W_\nu\),
where \(\ell=|\nu|\geq0\), by
\[
 1+(1-N^{-1})\ell
 \quad\text{and}\quad
 \lambda^{2s\ell}
 +(1-N^{-1})\sum_{j=0}^{\ell-1}\lambda^{2sj},
\]
respectively, with an empty sum when \(\ell=0\).
The logarithm of one plus the second eigenvalue is
\(2s\ell\log\lambda+O(1)\) uniformly in \(\ell\). Both operators
vanish on the constants.

On the unit space of the full shift, we can also compare
\(\Delta_{\Sigma_A,s}\) with the Dirac operator of Hawkins's twisted
spectral triples, for the parameter of
Remark~\ref{rem:twisted-commutators}. In terms of the conditional
expectations \(\mathbb E_k\) defined before \eqref{eq:averaging}, which
act on \(L^2(\Sigma_A,\mu)\) as orthogonal projections, the operator
of \cite[Proposition~6.3.1]{Hawkins} is
\[
 D_{\mathrm H}
 =\sum_{k\geq1}\lambda^{2sk}(\mathbb E_k-\mathbb E_{k-1}).
\]
It acts on \(W_\nu\) by \(\lambda^{2s(\ell+1)}\). Comparing with the
eigenvalues of \(\Delta_{\Sigma_A,s}\) above, we obtain
\[
 D_{\mathrm H}
 =\frac{N\lambda^{2s}(\lambda^{2s}-1)}{N\lambda^{2s}-1}
   \Delta_{\Sigma_A,s}
 +\frac{\lambda^{2s}(N-1)}{N\lambda^{2s}-1}
   (1-\mathbb E_0).
\]
For a general Cuntz--Krieger shift, the eigenvalues of the
fractional Laplacian depend on the measures of the cylinders, not
only on their lengths. Further, the invariant measure used in
\cite[Section 6.3]{Hawkins} need not be \(\mu\). So the
displayed identity does not extend directly to that setting.

For a counterexample on the unit space, let
\(A=\left(\begin{smallmatrix}1&1\\1&0\end{smallmatrix}\right)\)
and choose \(u=(\rho(A),1)\). The cylinders with prefixes
\(1^{2k+1}\) and \((12)^k1\) have the same length. Each of them
supports nonzero functions with integral zero that are constant on
the cylinders of length \(2k+2\). By the formula in the proof of
Proposition~\ref{prop:logarithmic-dampening} with
\(\beta=\varnothing\) and by \eqref{eq:measure}, the eigenvalues of
\(\Delta_{\Sigma_A}\) on these functions differ by
\(k\chi_1(\rho(A)-1)^2\). The corresponding
eigenvalues of \(\Delta_{\Sigma_A,s}\) lie between positive multiples
of \(\lambda^{2s(2k+1)}\), with factors independent of \(k\). So the
logarithms of one plus these eigenvalues differ by a bounded amount.
Hence \(\Delta_{\Sigma_A}-\tau\log(1+\Delta_{\Sigma_A,s})\) is unbounded
for every \(\tau\in\mathbb R\).

The factor \(\lambda^{-2s|\beta|}\) in
\eqref{eq:regional-logarithmic-comparison} cannot be omitted. For
the full shift and a word \(\beta\), the source set of
\(X^\natural_{\varnothing,\beta}\) is \(K(\beta)\). On the functions
on \(K(\beta)\) with integral zero that are constant on each cylinder
\(K(\beta j)\), the operators \(\Delta_{K(\beta)}\) and
\(\Delta_{K(\beta),s}\) act by \(1\) and \(\lambda^{2s|\beta|}\),
respectively. Hence \(\log(1+\Delta_{\natural,s})\) is not bounded
above by a multiple of \(\Delta_\natural\) and does not differ from
any positive multiple of \(\Delta_\natural\) by a bounded operator.
\end{remark}

We will use below several results from \cite{GGMHeat}, which were
stated there under the standing assumption that \(A\) is primitive.
The arguments used in the results cited here extend unchanged to
irreducible non-permutation matrices. Indeed, the relevant
Perron--Frobenius estimates require only irreducibility, while the
uniform branching estimate follows from strong connectivity and the
non-permutation hypothesis, as in Lemma~\ref{lem:suffix}.
In particular, the proofs of
\cite[Propositions~4.6, 4.11, 5.1--5.3, and~5.5]{GGMHeat}, and of the
one-letter case of \cite[Proposition~5.4]{GGMHeat}, remain valid in
the present setting, also for the conformal measure: apart from the
eigenvalue bounds in \cite[Proposition~4.6]{GGMHeat}, which also
follow from the proof of
Proposition~\ref{prop:logarithmic-dampening}, they use the measure
only through \eqref{eq:cylinders}.

\begin{proposition}\label{prop:log-comparison}
The difference \(\Delta_\natural-\Delta_\sharp\), initially on
\(C_c^\infty(G_A)\), extends to a bounded positive operator.
In contrast, neither \(\Delta_\flat-\Delta_\natural\) nor
\(\Delta_\flat-\Delta_\sharp\) extends to a bounded operator.
\end{proposition}

\begin{proof}
Let \((\alpha,\beta)\) be a reduced pair, let \(m=|\beta|\), and let
\(Y=\mathsf s(X^\natural_{\alpha,\beta})
=\bigsqcup_{j\in J(\alpha,\beta)}K(\beta j)\). If \(x\in K(\beta j)\)
and \(y\in Y\setminus K(\beta j)\) then \(d(x,y)^{-\delta}=\rho(A)^m\).
So, for \(x\in K(\beta j)\), every locally constant function \(f\) on
\(Y\) satisfies
\[
 ((\Delta_\natural-\Delta_\sharp)f)(x)
 =\rho(A)^m\sum_{\substack{k\in J(\alpha,\beta)\\k\ne j}}
    \int_{K(\beta k)}(f(x)-f(y))\,d\mu(y).
\]
The quadratic form of this operator is
\[
 f\mapsto\frac{\rho(A)^m}2
 \sum_{\substack{j,k\in J(\alpha,\beta)\\j\ne k}}
 \int_{K(\beta j)}\int_{K(\beta k)}|f(x)-f(y)|^2\,d\mu(y)\,d\mu(x)
 \geq0.
\]
Its norm is at most \(2\rho(A)^m\mu(Y)\), which is bounded
independently of \((\alpha,\beta)\) by \eqref{eq:cylinders}. Taking
the direct sum over the \(\natural\)-parts, we find that
\(\Delta_\natural-\Delta_\sharp\) extends to a bounded positive
operator. Since the quadratic forms of \(\Delta_\natural\) and
\(\Delta_\sharp\) differ by the form of this bounded operator,
\(\Delta_\natural\) and \(\Delta_\sharp\) have the same domain.

By \eqref{eq:partition-refinement}, a \(\flat\)-part
\(X^\flat_{\alpha,m}\) is the union of the \(\sharp\)-parts
\(X^\sharp_{\alpha,\nu}\) with \(|\nu|=m+1\). Hence \(\Delta_\flat\)
is the operator denoted \(\Delta'\) in
\cite[Remark~4.13]{GGMHeat}. The argument there shows that
\([\Delta_\flat,S_i]\) is unbounded whenever the cyclic class of \(A\)
containing \(i\) has at least two letters. Such letters exist since
\(A\) is not a permutation matrix. By
\cite[Proposition~4.11]{GGMHeat}, the commutators of
\(\Delta_\sharp\) with the generators are bounded and hence, by the
first part of the proof, so are those of \(\Delta_\natural\). If
\(\Delta_\flat-\Delta_\natural\) or \(\Delta_\flat-\Delta_\sharp\)
were bounded then the commutators of \(\Delta_\flat\) with the
generators would be bounded. Since they are not, neither
difference is bounded, as required.
\end{proof}

Hence, of the three partitions, \(\natural\) is the only one that
keeps the unit space in a single part and whose logarithmic
Laplacian has bounded commutators with the generators.

\begin{remark}
For the fractional Laplacians, the formula in the proof of
Proposition~\ref{prop:log-comparison} holds with \(\rho(A)^m\)
replaced by \((\rho(A)\lambda^{2s})^m\). By irreducibility and the non-permutation hypothesis, there are
arbitrarily long admissible words \(\beta\) ending at a branching
vertex. Choose such a \(\beta\), take \(\alpha=\varnothing\), and
let \(j\neq k\) be two letters that can follow \(\beta\). Applying
the formula to the normalised indicator function of \(K(\beta j)\)
and using \eqref{eq:cylinders} for \(K(\beta k)\), we find that the
norm of \(\Delta_{\natural,s}-\Delta_{\sharp,s}\) on
\(L^2(X^\natural_{\varnothing,\beta})\) is at least
\(c\lambda^{2s|\beta|}\), where \(c>0\) depends only on \(A\).
Hence the bounded comparison of
Proposition~\ref{prop:log-comparison} does not extend to the
fractional Laplacians.
\end{remark}

\section{Spectral triples from the \texorpdfstring{\(\natural\)}{♮}-partition}\label{app:spectral-triples}

We adapt the construction of \cite[Section 5]{GGMHeat} to construct a spectral triple from 
\(\Delta_\natural\), using constants on $\natural$-parts to
define the phase. We then identify the \(K\)-homology classes of
these spectral triples (Proposition~\ref{prop:natural-k-homology})
and correct the identification of classes in
\cite[Proposition~5.4]{GGMHeat} for second labels of length at
least two (Proposition~\ref{prop:longer-word-classes}).

For \(\alpha\in V_A\), the pair \((\alpha,\varnothing)\) is reduced and
we write
\begin{equation}\label{eq:component-constants}
 \xi_\alpha
 =\mu_{G_A}(X^\natural_{\alpha,\varnothing})^{-1/2}
    \mathbf1_{X^\natural_{\alpha,\varnothing}}.
\end{equation}
For \(\beta\in V_A\), let \(R_\beta\) be the orthogonal projection
with range
\begin{equation}\label{eq:suffix-projection}
 \operatorname{ran}R_\beta
 =\overline{\operatorname{span}}
  \{\xi_{\gamma\beta}:\gamma\in V_A,\ \gamma\beta\in V_A\}.
\end{equation}
In other words, the range of \(R_\beta\) consists of the functions
that are constant on each part \(X^\natural_{\alpha,\varnothing}\)
with \(\alpha\) ending in \(\beta\) and vanish on all other parts.
In particular, for \(R_\varnothing\) these are the parts
\(X^\natural_{\alpha,\varnothing}\) for all \(\alpha\in V_A\). Since
\(\Delta_\natural\) vanishes on the functions that are constant on
each part and \(M_L\) is constant on each part, we have
\[
 R_\beta\Delta_\natural=\Delta_\natural R_\beta=0,
 \qquad [R_\beta,M_L]=0.
\]
Define
\begin{equation}\label{eq:natural-dirac}
 \begin{aligned}
 D_{\natural,\beta}
 &=(2R_\beta-1)(\Delta_\natural+M_L)
  =(2R_\beta-1)M_L-\Delta_\natural,\\
 \dom D_{\natural,\beta}
 &=\dom\Delta_\natural\cap\dom M_L,
 \end{aligned}
\end{equation}
and put \(D_\natural=D_{\natural,\varnothing}\). The second
expression for \(D_{\natural,\beta}\) holds because
\(R_\beta\Delta_\natural=0\).

\begin{proposition}\label{prop:natural-spectral-triples}
For every \(\beta\in V_A\), the operator \(D_{\natural,\beta}\)
defines an odd spectral triple
\[
 \bigl(C_c^\infty(G_A),L^2(G_A,\mu_{G_A}),D_{\natural,\beta}\bigr).
\]
The subspace \(C_c^\infty(G_A)\) is a core and
\[
 |D_{\natural,\beta}|=\Delta_\natural+M_L,
 \qquad \ker D_{\natural,\beta}=\mathbb C\xi_\varnothing.
\]
Its sign agrees with \(2R_\beta-1\) on the orthogonal complement
of this kernel, so its \(K\)-homology class is represented by the
odd Fredholm module with phase \(2R_\beta-1\).
\end{proposition}

\begin{proof}
We follow the proof of \cite[Proposition~5.5]{GGMHeat}, with the
changes needed for the Laplacian and the phase. By
Proposition~\ref{prop:log-comparison}, the positive operator
\(\Delta_\natural+M_L\) is a bounded perturbation of
\(\Delta_\sharp+M_{L+1}\), the absolute value of the operator of
\cite[Proposition~5.5]{GGMHeat}. Hence it is self-adjoint with compact resolvent
and has \(C_c^\infty(G_A)\) as a core. The involution \(2R_\beta-1\)
commutes with \(\Delta_\natural+M_L\) and preserves
\(C_c^\infty(G_A)\). So \(D_{\natural,\beta}\) is self-adjoint with
compact resolvent, \(C_c^\infty(G_A)\) is a core for it, and
\(|D_{\natural,\beta}|=\Delta_\natural+M_L\). The length \(L\)
vanishes only on the unit part and the kernel of the logarithmic
Laplacian on that part consists of the constants, since its
quadratic form vanishes only on constant functions. Hence
\(\ker D_{\natural,\beta}=\mathbb C\xi_\varnothing\) and the sign of
\(D_{\natural,\beta}\) agrees with \(2R_\beta-1\) on the orthogonal
complement of this kernel.

By the description of the blocks of \(S_i\) in the proof of
Proposition~\ref{prop:domain}, \(S_i\) maps each part into a part on
which \(L\) is larger or smaller by one. Hence
\(\|[M_L,S_i]\|\leq1\). By this description, \(S_i\) maps
\(\xi_\alpha\) to \(\xi_{i\alpha}\) if \(\alpha\neq\varnothing\) and
\(i\alpha\) is admissible, to zero if \(\alpha\ne\varnothing\) and
\(i\alpha\) is not admissible, and \(\xi_\varnothing\) to a multiple
of \(\xi_i\). So \(S_i\) maps \(\operatorname{ran}R_\beta\) into
itself and \([R_\beta,S_i]=R_\beta S_i(1-R_\beta)\). Further,
\(S_i\) maps the functions with integral zero on
\(X^\natural_{\alpha,\varnothing}\), for \(\alpha\neq\varnothing\), to
functions with integral zero on \(X^\natural_{i\alpha,\varnothing}\).
If \(\alpha\neq\varnothing\) does not end in \(\beta\) but \(i\alpha\)
does then \(i\alpha=\beta\) and so \(|\alpha|<|\beta|\). Finally,
\(S_i\) maps the \(L^2\)-spaces of the parts with nonempty second word
into the direct sum of the \(L^2\)-spaces of such parts, except for
\(L^2(X^\natural_{\varnothing,i})\), which it maps into
\(L^2(X^\natural_{\varnothing,\varnothing})\). Hence
\([R_\beta,S_i]\) vanishes on the orthogonal complement of the
direct sum of the \(L^2\)-spaces of the following parts:
\[
 X^\natural_{\varnothing,i},\qquad
 X^\natural_{\varnothing,\varnothing},\qquad
 X^\natural_{\alpha,\varnothing}
    \quad(0<|\alpha|<|\beta|).
\]
On each of these finitely many spaces, the range of \(R_\beta S_i\)
lies in the span of a single vector \(\xi_{\alpha'}\). Hence the
commutator has rank at most one there. Since \(L\) is bounded on these
parts, \([R_\beta,S_i]M_L\) is bounded. The commutator
\([\Delta_\natural,S_i]\) is bounded by
Proposition~\ref{prop:log-comparison} and
\cite[Proposition~4.11]{GGMHeat}. Hence
\[
 [D_{\natural,\beta},S_i]
 =(2R_\beta-1)[M_L,S_i]
 +2[R_\beta,S_i]M_L-[\Delta_\natural,S_i]
\]
is bounded. Taking adjoints and using the Leibniz rule, as in the
proof of \cite[Proposition~5.5]{GGMHeat}, we obtain bounded
commutators with every polynomial, as required.
\end{proof}

\begin{remark}\label{rem:natural-isometries}
The quantum group \(\mathbb G\) of Freslon, Gerontogiannis, and Skalski
\cite{FreslonGerontogiannisSkalski} (defined by (I)--(III) in Section~\ref{sec:isometries}) acts on the spectral triple
of \(D_\natural\) as it does on the spectral triple of \cite{GGMHeat}. Its action preserves \(\phi\) and
the unitary \(U\) of Proposition~\ref{qi:implementation} commutes with
\(1\otimes\Delta_\natural\), by the proof of that proposition. Since
\(U\) also preserves the sum of the spaces
\(L^2(X^\natural_{\alpha,\beta})\) with given \(|\alpha|\) and
\(|\beta|\), it commutes with \(1\otimes M_L\) and
\(1\otimes R_\varnothing\).
One can show that, as in \cite[Theorem~4.5]{FreslonGerontogiannisSkalski}, every \(D_\natural\)-isometric action of a compact
quantum group \(\mathbb H\) on \(O_A\) factors uniquely through the coaction
\(\mathfrak a\) (for \( \mu \) the conformal measure).
The spectral triple given by \(D_{\natural,\beta}\) with
\(\beta\neq\varnothing\) typically has less symmetry. For instance, for the full \(2\)-shift, the element of
\(\mathbb T^2\rtimes\operatorname{Aut}(A)\) which exchanges \(S_1\) and
\(S_2\) takes \(R_1\) to \(R_2\).
\end{remark}

We now identify the \(K\)-homology classes of these spectral triples
by comparing the projections \(R_j\), for letters \(j\), with the
projections of \cite[Section 5.1]{GGMHeat}; no new index computation
is needed. We write \([D_{\natural,\beta}]\in K^1(O_A)\) for the
class of the spectral triple of
Proposition~\ref{prop:natural-spectral-triples}.

\begin{proposition}\label{prop:natural-k-homology}
Under the \(KK\)-duality isomorphism
\(K_0(O_{A^T})\to K^1(O_A)\), the class
\([D_{\natural,j}]\), for \(1\leq j\leq N\), is the image of
\([S_j^{A^T}(S_j^{A^T})^*]\). These classes generate
\(K^1(O_A)\). Further,
\[
 [D_{\natural,\beta}]=[D_{\natural,\beta_1}]
    \quad(\beta\ne\varnothing),
 \qquad
 [D_\natural]=\sum_{j=1}^N[D_{\natural,j}],
\]
so \([D_\natural]\) is the image of the unit class
\([1]\in K_0(O_{A^T})\).
\end{proposition}

\begin{proof}
Let \(P_{A,j}\) be the projection of \cite[Section 5.1]{GGMHeat}
onto the functions that are constant on each part
\(X^\sharp_{\alpha,j}\) and vanish on all other parts. The unitary
from \(\operatorname{ran}P_{A,j}\) onto \(\operatorname{ran}R_j\) that
sends
\(\mu_{G_A}(X^\sharp_{\alpha,j})^{-1/2}\mathbf1_{X^\sharp_{\alpha,j}}\)
to \(\xi_{\alpha j}\), for every \(\alpha\) such that \(\alpha j\) is
admissible, intertwines the compressions of the generators: on
either side, the compression of \(S_i\) sends the vector labelled by
\(\alpha\) to the vector labelled by \(i\alpha\) if \(i\alpha j\) is
admissible, and to zero otherwise. Since \(P_{A,j}\) and \(R_j\)
commute with \(O_A\) modulo compact operators, the compressions
\(a\mapsto P_{A,j}aP_{A,j}\) and \(a\mapsto R_jaR_j\) are
\(*\)-homomorphisms modulo compact operators. The unitary intertwines
them on the generators and their adjoints. Modulo compact operators, it
then intertwines them on all of \(O_A\). Hence the odd Fredholm modules
with phases \(2P_{A,j}-1\) and \(2R_j-1\) have the same class. By the one-letter case of \cite[Proposition~5.4]{GGMHeat},
this class is the image of \([S_j^{A^T}(S_j^{A^T})^*]\) under
\(KK\)-duality. By the paragraph following that proposition, these
classes generate \(K_0(O_{A^T})\) and so the classes
\([D_{\natural,j}]\) generate \(K^1(O_A)\).

Let \(\beta\) be nonempty. Since, for every word \(\gamma\),
\(\gamma\beta\) is admissible if and only if \(\gamma\beta_1\) is, the
map \(\xi_{\gamma\beta}\mapsto\xi_{\gamma\beta_1}\) defines a unitary
from \(\operatorname{ran}R_\beta\) onto
\(\operatorname{ran}R_{\beta_1}\). It intertwines the compressions
of the generators as before. Hence
\([D_{\natural,\beta}]=[D_{\natural,\beta_1}]\). Finally, we have the
orthogonal decomposition
\[
 R_\varnothing
 =\operatorname{proj}_{\mathbb C\xi_\varnothing}
  +\sum_{j=1}^N R_j,
\]
whose rank-one summand does not change the class. By additivity
and since the projections \(S_j^{A^T}(S_j^{A^T})^*\) sum to \(1\), we
obtain
\([D_\natural]=\sum_j[D_{\natural,j}]\) and that \([D_\natural]\) is
the image of \([1]\), as required.
\end{proof}

Hence every class in \(K^1(O_A)\) is represented by a finite direct
sum of the spectral triples of
Proposition~\ref{prop:natural-spectral-triples} with \(\beta\) a
letter, some of them with the sign of the operator reversed. Such a
sum has nonzero class if and only if the corresponding combination
of the classes \([S_j^{A^T}(S_j^{A^T})^*]\) in \(K_0(O_{A^T})\) is
nonzero; this group may itself vanish.

\begin{remark}\label{rem:phase-comparison}
Let us compare \(D_\natural\) with operators built from
\(\Delta_\sharp\). Since both \(\Delta_\natural\) and
\(\Delta_\sharp\) vanish on \(\operatorname{ran}R_\varnothing\), we
have
\[
 D_\natural-(2R_\varnothing-1)(\Delta_\sharp+M_L)
 =-(\Delta_\natural-\Delta_\sharp),
\]
which is bounded by Proposition~\ref{prop:log-comparison}. So the
operator \((2R_\varnothing-1)(\Delta_\sharp+M_L)\) defines a spectral
triple with the same \(K\)-homology class as \(D_\natural\).

The operator of \cite[Proposition~5.5]{GGMHeat} is, in the present
notation,
\[
 D_\sharp^{\mathrm{GGM}}=(2P_A-1)(\Delta_\sharp+M_{L+1}),
 \qquad P_A=\sum_{j=1}^NP_{A,j}.
\]
The range of \(P_A\) consists of the functions that are constant on
each part \(X^\sharp_{\alpha,j}\) and vanish on the parts whose
second label has length at least two, whereas \(\operatorname{ran}R_\varnothing\)
consists of the functions in \(\operatorname{ran}P_A\) that are
constant on each union
\(X^\natural_{\alpha,\varnothing}=\bigsqcup_jX^\sharp_{\alpha,j}\). So \(R_\varnothing\leq P_A\), with ranks
\(1\) and \(|J(\alpha,\varnothing)|\) on
\(L^2(X^\natural_{\alpha,\varnothing})\). Since \(\Delta_\sharp\)
vanishes on \(\operatorname{ran}P_A\) and \(\Delta_\natural\) on
\(\operatorname{ran}R_\varnothing\), we have
\[
 D_\sharp^{\mathrm{GGM}}-D_\natural
 =2(P_A-R_\varnothing)M_L+(2P_A-1)
    +(\Delta_\natural-\Delta_\sharp).
\]
The last two terms are bounded. The first is not: there are
arbitrarily long admissible words \(\alpha\) ending at a letter with
at least two successors and, on
\(L^2(X^\natural_{\alpha,\varnothing})\) for such \(\alpha\), the
operator \((P_A-R_\varnothing)M_L\) has norm \(|\alpha|\).
Nevertheless, the two spectral triples have the same class, the
image of \([1]\), by Proposition~\ref{prop:natural-k-homology}
and \cite[Proposition~5.3]{GGMHeat}.
\end{remark}

\begin{remark}\label{rem:gm-comparison}
For the full \(N\)-shift, the partition \(\flat\) is the one used
by the first-named author and Mesland \cite[Definition~2]{GMSpectral}.
By \cite[Proposition~5]{GMSpectral}, their Fock projection is
\(R_\varnothing\). The operator proposed in
\cite[Definition~1 and Theorem~1]{GMSpectral} is, in our notation,
\[
 (2R_\varnothing-1)M_{|c|}-(1-N^{-1})^{-1}\Delta_\flat,
\]
where \(M_{|c|}\) is multiplication by \(|c|\). So it uses the
projection \(R_\varnothing\) of \(D_\natural\) but a different
partition, a different normalisation of the logarithmic Laplacian,
and a different length function. The length term does not cancel
the unbounded commutators found in \cite[Remark~4.13]{GGMHeat}. On
the blocks from \(L^2(X^\flat_{\varnothing,m})\) to
\(L^2(X^\flat_{\varnothing,m-1})\), with \(m\geq2\), the norms of the
commutators of \(\Delta_\flat\) with the generators grow linearly in
\(m\), while those of the signed length term are at most one.
Hence the proposed operator does not have bounded commutators with
the generators.
\end{remark}

Let \(\nu=\eta pj\) be an admissible word of length at least two.
By Remark~\ref{rem:empty-labels}, the nonempty parts
\(X^\sharp_{\alpha,\nu}\) are those with \(\alpha=\varnothing\) or with
\(\alpha j\) admissible and \(\alpha\) not ending in \(p\). Compared
with the one-letter label \(j\), the words \(\alpha\) ending in \(p\)
are missing. This changes the identification of the class in
\cite[Proposition~5.4]{GGMHeat} for the label \(\nu\) as follows.

\begin{proposition}\label{prop:longer-word-classes}
Let \(\nu=\eta pj\in V_A\) have length at least two, and let
\(P_{A,\nu}\) be the orthogonal projection onto the constants on
the nonempty parts \(X^\sharp_{\alpha,\nu}\), as in
\cite[Section 5.1]{GGMHeat}. The odd Fredholm module with phase
\(2P_{A,\nu}-1\) has class
\[
 [D_{\natural,j}]-[D_{\natural,p}].
\]
This is also the class of the spectral triple with operator
\[
 \bigl(2(R_j-R_{pj})-1\bigr)(\Delta_\natural+M_L)
\]
on \(\dom\Delta_\natural\cap\dom M_L\).
\end{proposition}

The class \([D_{\natural,p}]\) of the omitted projection \(R_{pj}\)
may be nonzero. For one-letter labels, the identification in
\cite[Proposition~5.4]{GGMHeat} and the fact that the resulting
classes generate \(K^1(O_A)\) are unaffected.

\begin{proof}
Since every word ending in \(pj\) ends in \(j\), the projection
\(R_{pj}\) is a subprojection of \(R_j\) and
\(\operatorname{ran}(R_j-R_{pj})\) is spanned by the vectors
\(\xi_{\gamma j}\) with \(\gamma\) not ending in \(p\). By
Remark~\ref{rem:empty-labels}, the map
\[
 \mu_{G_A}(X^\sharp_{\alpha,\nu})^{-1/2}
    \mathbf1_{X^\sharp_{\alpha,\nu}}
 \longmapsto\xi_{\alpha j}
\]
on the nonempty parts \(X^\sharp_{\alpha,\nu}\) defines a unitary from
\(\operatorname{ran}P_{A,\nu}\) onto
\(\operatorname{ran}(R_j-R_{pj})\). It intertwines the compressions
of the generators: on either side, the compression of \(S_i\) sends
the vector labelled by \(\alpha\) to the vector labelled by
\(i\alpha\) if \(i\alpha j\) is admissible and either
\(\alpha\neq\varnothing\) or \(i\neq p\); in all other cases, it
sends the vector to zero. As in the proof of
Proposition~\ref{prop:natural-k-homology}, the odd Fredholm modules
with phases \(2P_{A,\nu}-1\) and \(2(R_j-R_{pj})-1\) then have the
same class.

The projection \(R_j-R_{pj}\) commutes with \(M_L\) and its range
lies in the kernel of \(\Delta_\natural\). Its commutators with the
generators have finite rank and vanish outside finitely many parts,
since those of \(R_j\) and \(R_{pj}\) do. So, arguing as in the
proof of Proposition~\ref{prop:natural-spectral-triples}, we obtain
the stated spectral triple. Finally, by additivity for the
orthogonal sum \(R_j=(R_j-R_{pj})+R_{pj}\) and since
\([D_{\natural,pj}]=[D_{\natural,p}]\) by
Proposition~\ref{prop:natural-k-homology}, its class is
\([D_{\natural,j}]-[D_{\natural,p}]\), as required.
\end{proof}

\section{Obstructions to quantum metrics}
\label{app:obstructions}

We show here that neither of our two changes to the construction of
\cite{GGMHeat}, the \(\natural\)-partition and the fractional
Laplacians, can be omitted. With the \(\sharp\)-partition, the
projections onto the cylinders \(K(j)\) commute with the fractional
Laplacians and with the Dirac operator of \cite{GGMHeat}
(Proposition~\ref{prop:partition-obstruction}). With the
\(\natural\)-partition but the logarithmic Laplacian, the unit ball
of the commutator seminorm is not totally bounded modulo the
scalars, whether or not the signed length term of \(D_\natural\) is
included (Propositions~\ref{prop:log-obstruction}
and~\ref{prop:natural-negative}).

\begin{proposition}\label{prop:partition-obstruction}
Let \(s>0\). Every projection \(S_jS_j^*\) commutes with
\(\Delta_{\sharp,s}\) and with the operator
\(D_\sharp^{\mathrm{GGM}}\) of \cite[Proposition~5.5]{GGMHeat},
written out in Remark~\ref{rem:phase-comparison}. Hence the
seminorms \(a\mapsto\|[\Delta_{\sharp,s},a]\|\) and
\(a\mapsto\|[D_\sharp^{\mathrm{GGM}},a]\|\) are not Lip-norms on
\(C_c^\infty(G_A)^{\mathrm{sa}}\). Nor are the seminorms obtained by
weighting \([\Delta_{\sharp,s},a]\) on either side, as in
\eqref{eq:main-seminorm}.
\end{proposition}

\begin{proof}
The first letter of the range of an arrow is constant on each
\(\sharp\)-part: on \(X^\sharp_{\alpha,\beta k}\), it is \(\alpha_1\)
if \(\alpha\neq\varnothing\) and \(k\) if \(\alpha=\varnothing\).
Hence \(S_jS_j^*\), which is multiplication by
\(\mathbf1_{K(j)}\circ\mathsf r\), acts on each \(\sharp\)-part as zero
or as the identity. So it commutes with each of \(\Delta_{\sharp,s}\),
\(\Delta_\sharp\), \(M_{L+1}\), \(P_A\), and the functions of \(M_c\).
Hence it commutes with \(D_\sharp^{\mathrm{GGM}}\). Since \(N\geq2\),
\(S_jS_j^*\) is not a scalar but all the seminorms in the statement
vanish on it, as required.
\end{proof}

We now turn to the \(\natural\)-partition with the logarithmic
Laplacian. Here the projections onto a decreasing sequence of
cylinders have uniformly bounded commutators with \(\Delta_\natural\)
but any two of them are at distance \(\frac{1}{2}\) modulo the scalars.

\begin{proposition}\label{prop:log-obstruction}
The seminorm \(a\mapsto\|[\Delta_\natural,a]\|\) on
\(C_c^\infty(G_A)\) is not a Lip-norm.
\end{proposition}

\begin{proof}
Let us first show that there is a constant \(C_1\) such that
\(\|[\Delta_\natural,M_{\mathbf1_{K(\eta)}}]\|\leq C_1\) for every
\(\eta\in V_A\). Since both operators preserve the decomposition
\eqref{eq:hilbert-decomposition}, it suffices to bound the
commutator on each part. Let \((\alpha,\beta)\) be a reduced pair,
let \(m=|\beta|\), and let \(Y=\mathsf s(X^\natural_{\alpha,\beta})\).
On \(L^2(X^\natural_{\alpha,\beta})\), identified with \(L^2(Y)\), the
operator \(M_{\mathbf1_{K(\eta)}}\) is multiplication by a constant
function, unless \(\eta=\alpha w\) with \(w\neq\varnothing\). In that
case, it is multiplication by the indicator function of
\(V=Y\cap K(\beta w)\). The commutator \([\Delta_Y,M_{\mathbf1_V}]\)
is the integral operator with kernel
\((\mathbf1_V(x)-\mathbf1_V(y))d(x,y)^{-\delta}\) and so its squared
Hilbert--Schmidt norm is
\[
 2\int_V\int_{Y\setminus V}d(x,y)^{-2\delta}\,d\mu(y)\,d\mu(x).
\]
If \(x\in V\) and \(y\in Y\setminus V\subseteq K(\beta)\setminus
K(\beta w)\) then \(y\in K(\beta w_1\cdots w_i)\setminus K(\beta
w_1\cdots w_{i+1})\) for some \(0\leq i<|w|\) and
\(d(x,y)^{-2\delta}=\rho(A)^{2(m+i)}\). Hence, by
\eqref{eq:cylinders}, the squared Hilbert--Schmidt norm is at most
\[
 2\mu(K(\beta w))\sum_{i=0}^{|w|-1}
   \rho(A)^{2(m+i)}\mu(K(\beta w_1\cdots w_i))
 \leq 2C^2\sum_{i=0}^{|w|-1}\rho(A)^{i-|w|}
 \leq\frac{2C^2}{\rho(A)-1},
\]
where \(C\) is the constant in \eqref{eq:cylinders}. We thereby obtain
the uniform bound.

Choose \(\omega\in\Sigma_A\). Since \(\Sigma_A\) has no isolated
points, the cylinders \(K(\omega_1\cdots\omega_n)\), \(n\geq1\), have a
strictly decreasing subsequence \(K_1\supsetneq K_2\supsetneq\cdots\).
Let \(p_j=M_{\mathbf1_{K_j}}\), a self-adjoint polynomial. For
\(j<k\), the element \(p_j-p_k\) is multiplication by the indicator
function of the nonempty proper clopen set \(K_j\setminus K_k\) and so
its distance from the scalars is \(\frac{1}{2}\). Hence the elements
\(C_1^{-1}p_j\) lie in the unit ball of the seminorm
\(a\mapsto\|[\Delta_\natural,a]\|\) and their classes in
\(O_A/\mathbb C1\) are at distance \((2C_1)^{-1}\) from each other.
So the image of this unit ball in \(O_A/\mathbb C1\) is not totally
bounded and the seminorm is not a Lip-norm, by
\cite[Theorem~2.1]{KaadExternal}, as required.
\end{proof}

Including the signed length term of \(D_\natural\) would not help the situation. In
this case we use averages of the projections onto the cylinders
\(K(\omega_1\cdots\omega_r)\), \(1\leq r\leq m\): their commutators with
\(D_\natural\) stay bounded but they converge pointwise to a
discontinuous function.

\begin{proposition}\label{prop:natural-negative}
The commutator seminorm \(a\mapsto\|[D_\natural,a]\|\) on
\(C_c^\infty(G_A)\) is not a Lip-norm.
\end{proposition}

\begin{proof}
Fix \(\omega\in\Sigma_A\) and let \(\omega|_r=\omega_1\cdots\omega_r\)
denote its prefix of length \(r\). For \(m\geq1\), let
\begin{equation}\label{eq:cylinder-averages}
 h_m=\frac1m\sum_{r=1}^m\mathbf1_{K(\omega|_r)}.
\end{equation}
Since \(h_m\) is an average of indicator functions of cylinders, we
have \(\|[\Delta_\natural,M_{h_m}]\|\leq C_1\) for every \(m\) by the
bound in the proof of Proposition~\ref{prop:log-obstruction}. Since
\(M_L\) commutes with \(M_{h_m}\), by \eqref{eq:natural-dirac} we have
\[
 [D_\natural,M_{h_m}]
 =2[R_\varnothing,M_{h_m}]M_L-[\Delta_\natural,M_{h_m}].
\]
On a part with nonempty second word, \(R_\varnothing\) vanishes and
so does the first term. Let \(\alpha\in V_A\), let \(p=|\alpha|\),
and let \(Y=\mathsf s(X^\natural_{\alpha,\varnothing})\). On
\(L^2(X^\natural_{\alpha,\varnothing})\), identified with \(L^2(Y)\),
the operator \(M_L\) is the scalar \(p\), \(R_\varnothing\) is the
projection onto the constants, and \(M_{h_m}\) is multiplication by
\(z\mapsto h_m(\alpha z)\). This function is constant unless
\(\alpha=\omega|_p\) and \(p<m\), in which case
\[
 h_m(\alpha z)-\frac pm
 =\frac1m\sum_{t=1}^{m-p}
    \mathbf1_{K(\omega_{p+1}\cdots\omega_{p+t})}(z).
\]
For a real function \(g\) on \(Y\), the norm of the commutator of
\(M_g\) with the projection onto the constants is the standard
deviation of \(g\) with respect to the normalised restriction of
\(\mu\) to \(Y\). We write \(\|\cdot\|_2\) for the \(L^2\)-norm with
respect to this normalised measure. The source
sets \(\mathsf s(X^\natural_{\alpha,\varnothing})\) take only finitely many distinct values, 
so \(\mu(Y)\) is bounded below independently of \(\alpha\) and, by
\eqref{eq:cylinders}, we have
\[
 \left\|h_m(\alpha\,\cdot)-\frac pm\right\|_2
 \leq\frac Cm\sum_{t=1}^{m-p}\rho(A)^{-t/2}
\]
for a constant \(C\) independent of \(\alpha\) and \(m\). Since
\(p<m\), the norm of \(2[R_\varnothing,M_{h_m}]M_L\) on
\(L^2(X^\natural_{\alpha,\varnothing})\) is at most
\[
 \frac{2Cp}{m}\sum_{t=1}^{m-p}\rho(A)^{-t/2}
 \leq\frac{2C}{\rho(A)^{1/2}-1}.
\]
Taking the supremum over the parts, we obtain
\(\|[D_\natural,M_{h_m}]\|\leq C_2\) for every \(m\), where
\(C_2=C_1+2C(\rho(A)^{1/2}-1)^{-1}\).

Choose \(x_0\notin K(\omega_1)\). Since \(h_m(x_0)=0\) for every
\(m\), we have \(|\zeta|\leq\|h_m-h_k-\zeta\|_\infty\) for every scalar
\(\zeta\) and hence
\[
 \|h_m-h_k\|_\infty
 \leq2\|[M_{h_m}-M_{h_k}]\|_{O_A/\mathbb C1}.
\]
The elements \(C_2^{-1}M_{h_m}\) lie in the unit ball of the seminorm
\(a\mapsto\|[D_\natural,a]\|\). If this seminorm were a Lip-norm
then, by \cite[Theorem~2.1]{KaadExternal}, a subsequence of their
classes would converge in \(O_A/\mathbb C1\) and, by the last
inequality, a subsequence of \((h_m)\) would converge uniformly to a
continuous function. But \((h_m)\) converges pointwise to
\(\mathbf1_{\{\omega\}}\), which is discontinuous because \(\Sigma_A\)
has no isolated points. Hence the seminorm is not a Lip-norm, as
required.
\end{proof}

\bibliographystyle{amsalphaprime}
\bibliography{critical_fractional_quantum_metrics}

@article{RieffelGH,
	archiveprefix = {arXiv},
	author = {Rieffel, Marc A.},
	doi = {10.1090/memo/0796},
	eprint = {math/0011063},
	journal = {Memoirs of the American Mathematical Society},
	number = {796},
	pages = {1--65},
	primaryclass = {math.OA},
	title = {Gromov--Hausdorff distance for quantum metric spaces},
	volume = {168},
	year = {2004}}

@article{FreslonGerontogiannisSkalski,
	author = {Freslon, Amaury and Gerontogiannis, Dimitris M. and Skalski, Adam},
	doi = {10.1007/s00220-026-05756-5},
	journal = {Communications in Mathematical Physics},
	number = {12},
	pages = {248},
	title = {Quantum isometry groups of log-{Laplacians} on {Cuntz--Krieger} algebras},
	volume = {407},
	year = {2026}}

@article{ActisAimar,
	author = {Actis, Marcelo and Aimar, Hugo},
	journal = {Fractional Calculus and Applied Analysis},
	number = {3},
	pages = {762--788},
	title = {Dyadic nonlocal diffusions in metric measure spaces},
	volume = {18},
	year = {2015}}

@article{BhowmickVoigtZacharias,
	author = {Bhowmick, Jyotishman and Voigt, Christian and Zacharias, Joachim},
	journal = {Journal of Noncommutative Geometry},
	number = {4},
	pages = {1175--1200},
	title = {Compact quantum metric spaces from quantum groups of rapid decay},
	volume = {9},
	year = {2015}}

@article{connesobstr,
	author = {Connes, Alain},
	journal = {Ergodic Theory and Dynamical Systems},
	number = {2},
	pages = {207--220},
	title = {Compact metric spaces, {F}redholm modules, and hyperfiniteness},
	volume = {9},
	year = {1989}}

@article{LacaNesh,
	author = {Laca, Marcelo and Neshveyev, Sergey},
	journal = {Journal of Functional Analysis},
	number = {2},
	pages = {457--482},
	title = {K{MS} states of quasi-free dynamics on {P}imsner algebras},
	volume = {211},
	year = {2004}}

@article{ChakrabortyPalSUq2,
	author = {Chakraborty, Partha Sarathi and Pal, Arupkumar},
	journal = {K-Theory},
	number = {2},
	pages = {107--126},
	title = {Equivariant spectral triples on the quantum {SU(2)} group},
	volume = {28},
	year = {2003}}

@article{DabrowskiEtAlSUq2,
	author = {Dabrowski, Ludwik and Landi, Giovanni and Sitarz, Andrzej and van Suijlekom, Walter D. and V{\'a}rilly, Joseph C.},
	journal = {Communications in Mathematical Physics},
	number = {3},
	pages = {729--759},
	title = {The {Dirac} operator on {$SU_q(2)$}},
	volume = {259},
	year = {2005}}

@article{JulienPutnam,
	author = {Julien, Antoine and Putnam, Ian F.},
	journal = {Journal of Functional Analysis},
	number = {3},
	pages = {1031--1063},
	title = {Spectral triples for subshifts},
	volume = {270},
	year = {2016}}

@book{bigredbook,
	address = {San Diego, CA},
	author = {Connes, Alain},
	publisher = {Academic Press},
	title = {Noncommutative Geometry},
	year = {1994}}

@article{GoffengMesland,
	author = {Goffeng, Magnus and Mesland, Bram},
	journal = {Documenta Mathematica},
	pages = {89--170},
	title = {Spectral triples and finite summability on {Cuntz--Krieger} algebras},
	volume = {20},
	year = {2015}}

@article{GoffengRennieUsachev,
	author = {Goffeng, Magnus and Rennie, Adam and Usachev, Alexander},
	journal = {Journal of Geometry and Physics},
	pages = {107--149},
	title = {Constructing {KMS} states from infinite-dimensional spectral triples},
	volume = {143},
	year = {2019}}

@misc{GG26,
	archiveprefix = {arXiv},
	author = {Gerontogiannis, Dimitris M. and Goffeng, Magnus},
	eprint = {2605.31390},
	primaryclass = {math.OA},
	title = {Five shades of {KMS}: Statistical properties in the spectral geometry of {Cuntz--Krieger} algebras},
	year = {2026}}

@article{KaminkerPutnam,
	author = {Kaminker, Jerome and Putnam, Ian F.},
	journal = {Communications in Mathematical Physics},
	number = {3},
	pages = {509--522},
	title = {{$K$}-theoretic duality for shifts of finite type},
	volume = {187},
	year = {1997}}

@article{CuntzKrieger,
	author = {Cuntz, Joachim and Krieger, Wolfgang},
	journal = {Inventiones Mathematicae},
	number = {3},
	pages = {251--268},
	title = {A class of {$C^*$}-algebras and topological {Markov} chains},
	volume = {56},
	year = {1980}}

@misc{GMFractional,
	archiveprefix = {arXiv},
	author = {Gerontogiannis, Dimitris M. and Mesland, Bram},
	eprint = {2502.04187},
	primaryclass = {math.OA},
	title = {Ideal quantum metrics from fractional {Laplacians}},
	year = {2025}}

@article{GGMHeat,
	author = {Gerontogiannis, Dimitris M. and Goffeng, Magnus and Mesland, Bram},
	journal = {International Mathematics Research Notices},
	number = {6},
	pages = {rnaf054},
	title = {Heat operators and isometry groups of {Cuntz--Krieger} algebras},
	volume = {2025},
	year = {2025}}

@inproceedings{GMSpectral,
	address = {Cham},
	author = {Goffeng, Magnus and Mesland, Bram},
	booktitle = {2016 {MATRIX} Annals},
	pages = {183--201},
	publisher = {Springer},
	series = {MATRIX Book Series},
	title = {Spectral triples on {$O_N$}},
	volume = {1},
	year = {2018}}

@article{GMLogarithmic,
	author = {Gerontogiannis, Dimitris M. and Mesland, Bram},
	journal = {Transactions of the American Mathematical Society},
	number = {1},
	pages = {651--678},
	title = {The logarithmic {Dirichlet Laplacian} on {Ahlfors} regular spaces},
	volume = {378},
	year = {2025}}

@article{KaadExternal,
	author = {Kaad, Jens},
	journal = {Pure and Applied Functional Analysis},
	number = {5},
	pages = {1175--1211},
	title = {External products of spectral metric spaces},
	volume = {9},
	year = {2024}}

@article{RieffelStateSpaces,
	author = {Rieffel, Marc A.},
	journal = {Documenta Mathematica},
	pages = {559--600},
	title = {Metrics on state spaces},
	volume = {4},
	year = {1999}}

@article{PearsonBellissard,
	author = {Pearson, John and Bellissard, Jean},
	journal = {Journal of Noncommutative Geometry},
	number = {3},
	pages = {447--480},
	title = {Noncommutative {Riemannian} geometry and diffusion on ultrametric {Cantor} sets},
	volume = {3},
	year = {2009}}

@article{ChristensenIvan,
	author = {Christensen, Erik and Ivan, Cristina},
	journal = {Journal of Operator Theory},
	number = {1},
	pages = {17--46},
	title = {Spectral triples for {AF} {$C^*$}-algebras and metrics on the {Cantor} set},
	volume = {56},
	year = {2006}}

@article{KaadKyedDynamics,
	author = {Kaad, Jens and Kyed, David},
	journal = {Ergodic Theory and Dynamical Systems},
	number = {7},
	pages = {2069--2109},
	title = {Dynamics of compact quantum metric spaces},
	volume = {41},
	year = {2021}}

@article{KaadCircleBundles,
	author = {Kaad, Jens},
	journal = {Communications in Mathematical Physics},
	number = {8},
	pages = {183},
	title = {Noncommutative metric geometry of quantum circle bundles},
	volume = {406},
	year = {2025}}

@article{KaadKyedSU2,
	author = {Kaad, Jens and Kyed, David},
	doi = {10.4171/MEMS/18},
	journal = {Memoirs of the European Mathematical Society},
	title = {The quantum metric structure of quantum {SU(2)}},
	volume = {18},
	year = {2025}}

@incollection{ConnesMoscovici,
	address = {Wiesbaden},
	author = {Connes, Alain and Moscovici, Henri},
	booktitle = {Traces in Number Theory, Geometry and Quantum Fields},
	pages = {57--71},
	publisher = {Friedr. Vieweg},
	series = {Aspects of Mathematics},
	title = {Type {III} and spectral triples},
	volume = {E38},
	year = {2008}}

@article{GoffengMeslandRennie,
	author = {Goffeng, Magnus and Mesland, Bram and Rennie, Adam},
	journal = {International Journal of Mathematics},
	number = {14},
	pages = {1950076},
	title = {Untwisting twisted spectral triples},
	volume = {30},
	year = {2019}}

@misc{MastersRennie,
	archiveprefix = {arXiv},
	author = {Masters, Ada and Rennie, Adam},
	eprint = {2412.17220},
	primaryclass = {math.OA},
	title = {Conformal transformations and equivariance in unbounded {KK}-theory},
	year = {2026}}

@article{LiTheta,
	author = {Li, Hanfeng},
	journal = {Communications in Mathematical Physics},
	number = {1},
	pages = {213--238},
	title = {{$\theta$}-deformations as compact quantum metric spaces},
	volume = {256},
	year = {2005}}

@phdthesis{Hawkins,
	author = {Hawkins, Andrew},
	school = {University of Nottingham},
	title = {Constructions of spectral triples on {$C^*$}-algebras},
	year = {2013}}

@article{LatremoliereCompactness,
	archiveprefix = {arXiv},
	author = {Latr{\'e}moli{\`e}re, Fr{\'e}d{\'e}ric},
	doi = {10.1512/iumj.2017.66.6151},
	eprint = {1501.06121},
	journal = {Indiana University Mathematics Journal},
	number = {5},
	pages = {1707--1753},
	primaryclass = {math.OA},
	title = {A compactness theorem for the dual {G}romov--{H}ausdorff propinquity},
	volume = {66},
	year = {2017}}

@article{KumjianPaskRaeburnRenault,
	author = {Kumjian, Alex and Pask, David and Raeburn, Iain and Renault, Jean},
	doi = {10.1006/jfan.1996.3001},
	journal = {Journal of Functional Analysis},
	number = {2},
	pages = {505--541},
	title = {Graphs, groupoids, and {Cuntz--Krieger} algebras},
	volume = {144},
	year = {1997}}

\end{document}